\documentclass[11pt,reqno]{amsart}
\usepackage[margin=1.05in]{geometry}
\usepackage{amsmath,amssymb,amsthm}
\usepackage{graphicx}
\usepackage{booktabs}
\usepackage{float}
\usepackage{array}
\usepackage{microtype}
\usepackage{xcolor}
\definecolor{ink}{HTML}{174E67}
\usepackage[colorlinks=true,linkcolor=ink,citecolor=ink,urlcolor=ink]{hyperref}
\usepackage{enumitem}
\newif\ifbook \bookfalse
\renewcommand{\l}{\lambda}
\newcommand{\hv}{h^{\vee}}
\newcommand{\Fund}{F}
\newcommand{\fg}{\mathfrak g}
\newcommand{\Sym}{\operatorname{Sym}}
\newcommand{\be}{\begin{eqnarray}}
\newcommand{\ee}{\end{eqnarray}}
\newcommand{\nn}{\nonumber}

\newcommand{\tr}{\operatorname{tr}}

\newcommand{\ZZ}{\mathbb Z}
\newcommand{\QQ}{\mathbb Q}

\newcommand{\HH}{\mathbb H}
\newcommand{\Ehalf}{E_{7\frac12}}
\newcommand{\LY}{{\rm LY}}
\newcommand{\lsw}{[LSW1]}
\renewcommand{\arraystretch}{1.12}
\allowdisplaybreaks
\newtheorem{theorem}{Theorem}[section]
\newtheorem{proposition}[theorem]{Proposition}
\newtheorem{lemma}[theorem]{Lemma}
\newtheorem{corollary}[theorem]{Corollary}
\numberwithin{equation}{section}

\newtheoremstyle{record}{6pt plus 2pt}{4pt}{\normalfont}{}{\bfseries\color{ink}}{.}{.45em}
  {\thmname{#1}\thmnumber{ #2}}
\theoremstyle{record}

\newtheorem{stheorem}{Theorem}[section]
\newtheorem{sproposition}[stheorem]{Proposition}
\newtheorem{slemma}[stheorem]{Lemma}
\newtheorem{scorollary}[stheorem]{Corollary}

\newtheorem{sremark}[stheorem]{Remark}
\newcommand{\localpage}[1]{\hyperref[#1]{\pageref*{#1}}}
\theoremstyle{plain}
\hypersetup{bookmarksnumbered=true,bookmarksopen=true,bookmarksopenlevel=1}

\title[Highest-weight shifts in the exceptional series]{Highest-weight shifts in the fundamental\\ characters of the exceptional series}
\hypersetup{pdftitle={Highest-weight shifts in the fundamental characters of the exceptional series, with supplementary material},pdfauthor={Kimyeong Lee}}
\author{Kimyeong Lee}
\address{Beijing Institute of Mathematical Sciences and Applications, Beijing, China}
\email{kimyeong@gmail.com}
\date{14 December 2026}

\begin{document}

\begin{abstract}
We compare the fundamental affine characters of the seven members
of the Cvitanovi\'c--Deligne series with a nontrivial level-one sector.
Let $1\le k<\ell$ be integer levels and $\theta$ the highest root.
For $0\le j<J_k$, the grade $\ell+j$ coefficient of the normalized
Weyl--Kac numerator at level $\ell$ is obtained from the grade $k+j$
coefficient at level $k$ by adding $(\ell-k)\theta$ to each highest
weight. The sharp endpoint depends only on the lower level and grows
linearly with $k$. For $D_4,F_4,E_6,E_7$ it is $J_k=k+2+h^\vee/3$.
Each coroot-lattice translation $\gamma$ advances by $\|\gamma\|^2/2$
grades per level. The first translation of squared length greater
than two accounts for the discrepancy at $J_k$, a single signed
irreducible character. We establish the sharp shift range for
arbitrary integrable ground weights at all eight ordinary members
and give dimension formulas for the first fundamental null multiplet.
The supplement relates the grade-four numerator coefficient at
level one to the common remainder of two mixed tensor products.
\end{abstract}
\pdfbookmark[0]{Main paper}{cmp.main}
\maketitle
\vspace{-10pt}
\begingroup\centering\footnotesize
\hyperref[supp-begin]{Supplement, p.~\pageref*{supp-begin}}
\quad$\cdot$\quad
\hyperref[reader:routes]{Guide to the results, p.~\pageref*{reader:routes}}
\quad$\cdot$\quad
\hyperref[guide:companion]{Corresponding formulas and tables, p.~\pageref*{guide:companion}}\par
\endgroup

\section{The question}\label{main:sec:intro}

Deligne's formula gives the dimension of the adjoint representation
in terms of the dual Coxeter number $H=h^\vee$. With $\mathfrak n=H/6$ it reads
\begin{equation}\label{main:eq:D}
 D=\dim\fg=\frac{2(6\mathfrak n+1)(5\mathfrak n-1)}{\mathfrak n+1}.
\end{equation}
The corresponding Wess--Zumino--Witten model has $D$ currents.
Their modes build the descendants of a ground multiplet $\Fund=V(\Lambda)$.
How do the relations among these descendants change with the level?

At level one the nontrivial ground multiplet is unique up to diagram
automorphisms for the first seven members. We use Bourbaki numbering
and normalize long roots to have squared length two.
\begin{equation}\label{main:eq:members}
\begin{array}{c|rrrrrrr}
 \fg&A_1&A_2&G_2&D_4&F_4&E_6&E_7\\ \hline
 H&2&3&4&6&9&12&18\\
 \Lambda&\omega_1&\omega_1&\omega_1&\omega_1&\omega_4&\omega_1&\omega_7\\
 \dim\Fund&2&3&7&8&26&27&56
\end{array}
\end{equation}
At level one $E_8$ has only the vacuum. We fix $\Lambda$ in \eqref{main:eq:members} and compare levels $k<\ell$.

Our starting point was the two-character equation of Mathur, Mukhi and
Sen \cite{MMS,MMS2}. Dividing the level-one non-vacuum character by its
leading term gives coefficients rational in $H$. At grade one we find
\begin{equation}\label{main:eq:b11}
 b_1^{(1)}
 =\frac{2(7\mathfrak n+1)(4\mathfrak n-1)}
        {(\mathfrak n+1)(2\mathfrak n+1)} .
\end{equation}
For $G_2$ this gives $34/7$. At grade one the currents give
$\mathbf7\otimes\mathbf{14}=\mathbf7\oplus\mathbf{27}\oplus\mathbf{64}$.
The $\mathbf{64}$ is null, leaving $7+27=34$ states. At level two
all three summands survive at grade one. The first null is now the
$\mathbf{286}$ at grade two. Its highest weight is that of the
$\mathbf{64}$ plus the highest root $\theta$.

Affine integrability explains this first shift. How far does the same
rule extend to the relations among descendants of the null multiplet?

\subsection{The numerator}

Write $L_k(\Lambda)_m$ for the grade-$m$ space, with the ground
multiplet at grade zero. A current mode $J^x_{-n}$ contributes an
adjoint at grade $n$. By the Poincar\'e--Birkhoff--Witt theorem the
free oscillator factor in the finite representation ring is
\[
 P(q)=\prod_{n\ge1}\left(\sum_{a\ge0}q^{na}\,
                   \Sym^a\fg\right).
\]
Removing this common factor isolates the normalized Weyl--Kac numerator
\begin{equation}\label{main:eq:fundnumerator}
 \sum_{m\ge0}[L_k(\Lambda)_m]q^m=P(q)\mathcal N_k(q),\qquad
 \mathcal N_k(q)=\Fund+\sum_{j\ge0}(-1)^{j+1}\mathcal F_{k+j}^{(k)}q^{k+j}.
\end{equation}
The superscript denotes the level, the subscript the grade. We measure the
\emph{offset} $j=m-k$ from the first null $\mathcal F_k^{(k)}=V(\Lambda+k\theta)$.
At $G_2$,
\[
 \mathcal N_1(q)=\mathbf7-q\,\mathbf{64}
       +q^2\,\mathbf{182}+0\,q^3-q^4\,\mathbf{714}+O(q^5).
\]
The $\mathbf{182}$ counts relations among descendants of the $\mathbf{64}$.

\subsection{The geometry of the shift}

In the plane of level $k$ and grade $m$, each coroot-lattice
translation $\gamma$ in the affine Weyl sum traces a straight line.
Its slope is half the squared length of $\gamma$. The point
$\Lambda+\rho+(H+k)\gamma$, with $\rho$ the Weyl vector, stays in
one Weyl chamber as $k$ increases. The same Weyl element therefore
makes it dominant at every level. By \eqref{main:eq:transport} the sign
is fixed and the grade and highest weight change by the rule
\[
 (m,\mu)\ \longmapsto\
 \bigl(m+\tfrac12\|\gamma\|^2,\,\mu+\delta_\gamma\bigr)
 \qquad (k\longmapsto k+1),
\]
where $\delta_\gamma$ is the dominant representative of $\gamma$.
The shortest nonzero vectors, the long roots, form a single Weyl orbit
with dominant representative $\theta$. Their lines are parallel to
$m=k$. Thus $(j,\mu)$ changes to $(j,\mu+\theta)$. For signed sums write
\begin{equation}\label{main:eq:shift}
 R=\sum_\mu c_\mu V(\mu),\qquad
 R^{\langle s\rangle}=\sum_\mu c_\mu V(\mu+s\theta)
 \quad(s\in\ZZ_{\ge0}).
\end{equation}
\begin{theorem}\label{main:thm:range}
For the pairs in \eqref{main:eq:members} and integers $1\le k<\ell$, set
\[
 \begin{array}{c|ccccccc}
 \fg&A_1&A_2&G_2&D_4&F_4&E_6&E_7\\ \hline
 J_k&3k+4&2k+4&2k+5&k+4&k+5&k+6&k+8
 \end{array}
\]
For every integer $0\le j<J_k$,
\begin{equation}\label{main:eq:numeratorshift}
 \boxed{\displaystyle
 \mathcal F_{\ell+j}^{(\ell)}
   =\bigl(\mathcal F_{k+j}^{(k)}\bigr)^{\langle\ell-k\rangle}.}
\end{equation}
At $j=J_k$ the two sides differ by a single signed irreducible
character. For $D_4,F_4,E_6,E_7$ we have $J_k=k+2+H/3$.
\end{theorem}

\subsection{Stabilization}
For comparisons starting at level one the endpoint is always $J_1$.
The first translation of squared length greater than two traces a
line of slope $d_*>1$ and gains $d_*-1$ in offset per level.
Thus $J_k=J_1+(k-1)(d_*-1)$, independently of how far apart the
levels are. In particular, the range for consecutive levels grows
without bound (Corollary~\ref{main:cor:stabilization}).

At $D_4$ the translation $-2\omega_1$ gives the line $m=2k+4$.
Its first three terms are
\[
 q^6 V(7\omega_1)\quad\longrightarrow\quad
 q^8 V(9\omega_1)\quad\longrightarrow\quad
 q^{10} V(11\omega_1).
\]
The offsets are $5,6,7$. Since $J_1=5$ and $J_2=6$, the shift at
offset five fails from level one to level two but holds from level
two to every higher level.

\subsection{Uniform shift for integrable ground weights}
\enlargethispage{2\baselineskip}
At each of the eight ordinary members, let $\mu$ be dominant integral,
with $s=(\mu,\theta)$, and take positive integer levels $s\le k<\ell$.
The signed numerator coefficients at equal offsets $j$ from grades
$k+1-s$ and $\ell+1-s$ obey the shift $\langle\ell-k\rangle$
for $0\le j<J_{\mu,k}$ and first differ from this rule at $J_{\mu,k}$:
\[
 J_{\mu,k}=(d_*-1)k+Hd_*+s-1
            -\max_{\eta\in\mathcal S_*}(\mu+\rho,\eta),
\]
Here $\mathcal S_*$ is the set of dominant coroots of smallest squared
norm $2d_*>2$. The proof is in Appendix~\ref{app:uniform-shells}.

\subsection{Relation to earlier work}
Cvitanovi\'c studied the series through invariant tensors \cite{Cv77,Cv81}.
Deligne, Deligne--de Man and Cohen--de Man organized the low tensor
powers of the adjoint \cite{De,DdM,CdM}. Westbury extended the calculation
to the fifth power \cite{We26}. Here the currents act on a fundamental
multiplet. We use the Weyl--Kac formula \cite{Kac,KP}, whose terms
admit the homological interpretation of Garland and Lepowsky \cite{GL}.
Our dimension formulas for $V(\Lambda+k\theta)$ parallel those of
Landsberg and Manivel for the Cartan powers $V(k\theta)$ \cite{LM3}.

The \hyperref[sec:intro]{supplement} relates the fourth correction to
two mixed tensor products and gives dimension formulas for
\hyperref[reader:routes]{$V(\Lambda+t\eta)$} along the first longer translation.

\section{How a translation changes with the level}\label{main:sec:transport}

Let $Q^\vee$ be the coroot lattice, $W$ the finite Weyl group, and
$\rho$ the Weyl vector. Put
\[
 \nu=\Lambda+\rho,\qquad \kappa_k=H+k,\qquad
 d(\gamma)=\tfrac12(\gamma,\gamma)\quad(\gamma\in Q^\vee).
\]
Since $(\rho,\theta)=H-1$ and $(\Lambda,\theta)=1$, we have
$(\nu,\theta)=H$. In particular $\nu$ lies in the open fundamental
alcove of $W\ltimes\kappa_k Q^\vee$ for all $k\ge1$.

\subsection{A rule valid in every grade}

For a regular integral weight $y$ let
$\mathcal A(y)=\det(w)V(wy-\rho)$, where $wy$ is dominant.
Grouping the affine Weyl sum by translations and dividing by the
finite Weyl denominator gives
\begin{equation}\label{main:eq:affinegradeWK}
 \mathcal N_k(q)=\sum_{\gamma\in Q^\vee}
      q^{e_k(\gamma)}\,\mathcal A(\nu+\kappa_k\gamma),\qquad
 e_k(\gamma)=\kappa_k d(\gamma)+(\nu,\gamma).
\end{equation}
Indeed, the change of squared norm of $\nu$ under translation,
divided by $2\kappa_k$, is $e_k(\gamma)$. The finite alternant
gives $\mathcal A$, and the remaining denominator gives $P(q)$.
The term at the origin is $\Fund$. This argument and the
level dependence below apply to any fixed integrable ground weight
once the level is at least $(\Lambda,\theta)$, since then
$(\nu,\theta)<\kappa_k$. The special features
of \eqref{main:eq:members} enter when we determine the shortest vectors
and their grades.

Fix $\gamma$ and consider a positive root $\alpha$. Then
\[
 (\nu+\kappa_k\gamma,\alpha)
   =(\nu,\alpha)+(H+k)(\gamma,\alpha),\qquad
 0<(\nu,\alpha)\le H<\kappa_k,\quad (\gamma,\alpha)\in\ZZ .
\]
The sign is positive for $(\gamma,\alpha)\ge0$ and negative otherwise.
Thus the same Weyl element $w_\gamma$ brings the weight into the
dominant chamber at every level. In the limit of large $k$ we see
that $\delta_\gamma=w_\gamma\gamma$ is dominant.

Write $\mu_\gamma(k)=w_\gamma(\nu+\kappa_k\gamma)-\rho$ and
$\epsilon_\gamma=\det w_\gamma$. At any higher level $\ell$, the
contribution of the same translation is
\begin{equation}\label{main:eq:transport}
 \epsilon_\gamma\,
 q^{e_k(\gamma)+(\ell-k)d(\gamma)}
 V\bigl(\mu_\gamma(k)+(\ell-k)\delta_\gamma\bigr).
\end{equation}
The slope in grade is half the squared length of $\gamma$.
The increment in highest weight per level is its dominant representative.

The finite highest weight at level $k$ determines the translation.
Indeed, the expression
\[
 \mu_\gamma(k)+\rho=w_\gamma\nu+(H+k)\delta_\gamma,
 \qquad w_\gamma\in W,\quad\delta_\gamma\in Q^\vee
\]
is unique because $\nu$ has trivial stabilizer in
$W\ltimes(H+k)Q^\vee$. We recover $\gamma=w_\gamma^{-1}\delta_\gamma$.
Thus distinct translations cannot cancel one another as finite characters.

\subsection{The long roots}

Simple coroots have even squared lengths and integral mutual
pairings, so the coroot lattice is even. Its vectors of squared length two at the
seven members are exactly the long roots, as the computation below
also shows. For any such vector, $d(\gamma)=1$ and
$\delta_\gamma=\theta$. Consequently its offset $j=e_k(\gamma)-k$
is independent of $k$. Writing $\gamma=-r$, we obtain
\begin{equation}\label{main:eq:rootcondition}
 j=H-(\nu,r),\qquad
 \mu_\gamma(k)=w_\gamma\nu+(H+k)\theta-\rho .
\end{equation}
Here $r$ runs over \emph{all} long roots. Only $r=\theta$ has $j=0$.
For that term $w_\gamma$ is the reflection in $\theta$, which gives
$-q^k V(\Lambda+k\theta)$ in \eqref{main:eq:affinegradeWK}.

For later use, take $C_2(\mu)=(\mu,\mu+2\rho)$. Every long-root
term with offset $j$ has
\begin{equation}\label{main:eq:casimir}
 C_2(\mu)-C_2(\Fund)=2(k+j)(H+k),\qquad
 (\mu,\theta)=2k+j+1 .
\end{equation}
The first equality follows by taking norms in \eqref{main:eq:affinegradeWK}.
For the second, $(w_\gamma\nu,\theta)=(\nu,\gamma)=j-H$.
In particular a Casimir calculation alone loses the signed
multiplicities when several roots have the same height.

\subsection{The first longer translation}

For $\gamma\ne0$ and $1\le k<\ell$ the offset satisfies
\begin{equation}\label{main:eq:offset}
 e_\ell(\gamma)-\ell=e_k(\gamma)-k+(\ell-k)(d(\gamma)-1).
\end{equation}
We must find the least $e_1(\gamma)$ among vectors with $d(\gamma)>1$.
Since $\nu$ is strictly dominant, the minimum in each Weyl orbit
occurs at the negative of its dominant representative.

\begin{lemma}\label{main:lem:min}
The minimizing vector is unique. Write it as $-\eta$, and set
$d_*=d(\eta)$ and $b=e_1(-\eta)$. The values are as follows.
\[
\begin{array}{c|c|r|r|r|r}
 \fg & \eta & d_* & (\nu,\eta) & \|\nu\|^2 & b\\ \hline
 A_1&4\omega_1&4&4&2&8\\
 A_2&3\omega_1&3&5&14/3&7\\
 G_2&3\omega_1&3&7&26/3&8\\
 D_4&2\omega_1&2&8&21&6\\
 F_4&2\omega_4&2&13&51&7\\
 E_6&\omega_1+\omega_6&2&18&286/3&8\\
 E_7&\omega_6&2&28&228&10
\end{array}
\]
At level $k$ the first longer translation is again $-\eta$, at grade
$b+(k-1)d_*$.
\end{lemma}

\begin{proof}
Here are details of the small lattice calculation. Let
$G=((\alpha_i,\alpha_j))$ and $d_i=(\alpha_i,\alpha_i)/2$ for
the simple roots. A dominant coroot-lattice vector $\lambda$ is
specified by $x_i=(\alpha_i,\lambda)\in\ZZ_{\ge0}$. Its simple-root
coordinates are $G^{-1}x$, so the tests for membership and length are
\[
 d_i(G^{-1}x)_i\in\ZZ\quad\hbox{for every }i,\qquad
 \|\lambda\|^2=x^tG^{-1}x .
\]
For $\Lambda=\omega_{i_0}$ the corresponding vector for $\nu$ has
entries $v_i=d_i(1+\delta_{i i_0})$, giving
$(\nu,\lambda)=v^tG^{-1}x$. All entries of $G^{-1}$ are positive. To find the vectors of length
squared at most $2d_*$ it suffices to take
$0\le x_i\le\lfloor\sqrt{2d_*/(G^{-1})_{ii}}\rfloor$.
For clarity, the diagonal entries in node order are
\[
\begin{array}{c|l@{\qquad}c|l}
 A_1&1/2&D_4&1,2,1,1\\
 A_2&2/3,2/3&F_4&2,6,12,4\\
 G_2&6,2&E_6&4/3,2,10/3,6,10/3,4/3\\
 &&E_7&2,7/2,6,12,15/2,4,3/2
\end{array}
\]
The tests leave $0,\theta,\eta$ in each case, with the additional
vectors $3\omega_2$ at $A_2$ and $2\omega_3,2\omega_4$ at $D_4$.
Their pairings with $\nu$ are $4$ and $7,7$, respectively. Thus
$\eta$ gives the unique maximum at squared length $2d_*$.
For example at $G_2$ the quadratic form is
$6x_1^2+6x_1x_2+2x_2^2$, leaving $(0,0),(0,1),(1,0)$.

For $d=d(\gamma)\ge d_*+1$, Cauchy--Schwarz gives
\[
 e_1(\gamma)\ge d(H+1)-\sqrt{2d}\,\|\nu\|>b .
\]
For the last inequality one can square at $d=d_*+1$ using the
table. The lower bound increases thereafter, since its derivative
is $H+1-\|\nu\|/\sqrt{2d}>0$. Increasing the level adds
$(k-1)d$ to the grade, so the same minimizing vector works at every
level.
\end{proof}

\begin{proof}[Proof of Theorem~\ref{main:thm:range}]
By Lemma~\ref{main:lem:min} the first offset of a longer translation at
level $k$ is
\[
 J_k=b+(k-1)d_*-k=(b-1)+(k-1)(d_*-1).
\]
Substitution gives the stated table. By \eqref{main:eq:offset},
$J_\ell-J_k=(\ell-k)(d_*-1)>0$. Below $J_k$ only long roots
contribute at either level. They occur at the same offsets with
the same Weyl signs. Equation~\eqref{main:eq:transport} adds
$(\ell-k)\theta$ to each highest weight, and the factor
$(-1)^{j+1}$ in \eqref{main:eq:fundnumerator} is unchanged.

At $j=J_k$ all long-root terms still match. Level $k$ has one extra
term, from $-\eta$, which at level $\ell$ has moved to $J_\ell$.
Shifting its highest weight gives the single signed irreducible
by which the two sides of \eqref{main:eq:numeratorshift} differ.
\end{proof}

\enlargethispage{2\baselineskip}
\begin{corollary}\label{main:cor:stabilization}
For each fixed $j\ge0$, \eqref{main:eq:numeratorshift} holds for all
sufficiently large $k$ and every $\ell>k$. For $0\le j<J_k$,
$\mathcal F_{k+j}^{(k)}\ne0$ if and only if $j\in S_\Lambda$,
where $S_\Lambda=\{H-(\Lambda+\rho,r): r\in\Delta_{\mathrm{long}}\}$.
This set lies in $[0,2H]$, is symmetric about $H$ and omits $H$.
\end{corollary}

\begin{proof}
We have $J_k\to\infty$. Below $J_k$, \eqref{main:eq:rootcondition}
gives precisely the long-root offsets. Distinct translations give
distinct highest weights by Section~\ref{main:sec:transport}, so
their signed characters cannot cancel. The bound
$|(\nu,r)|\le H$ gives the interval. Replacing $r$ by $-r$ gives
the symmetry, and strict dominance of $\nu$ rules out $(\nu,r)=0$.
\end{proof}

At $A_1$ the roots $\pm\theta$ give $S_\Lambda=\{0,4\}$. The first
longer translation has grade $4k+4$, so $J_k=3k+4$ and all other
offsets below $J_k$ vanish.

\subsection{The term that moves faster}

For $D_4,F_4,E_6,E_7$, the values in Lemma~\ref{main:lem:min} read
$d_*=2$ and $(\nu,\eta)=10\mathfrak n-2$. At all four members
the term of $\mathcal N_k$ corresponding to $-\eta$ is
\begin{equation}\label{main:eq:secondshift}
 (-1)^{18\mathfrak n-12} q^{2k+2\mathfrak n+2}
 V\bigl(\Lambda+(k+\mathfrak n+1)\eta\bigr).
\end{equation}
Thus this term moves by $\eta$ in highest weight and by two in
grade. Its offset is $J_k=k+2\mathfrak n+2$, with
$J_1=2\mathfrak n+3$.

Here is a direct check of the weight and sign. Starting with
$y=\nu-(H+1)\eta$, reflect at any negative Dynkin label until
all labels are positive. A reflection at node $i$ replaces the
labels $y_a$ by $y_a-y_i\langle\alpha_i,\alpha_a^\vee\rangle$.
For the four rows of the lemma in order the numbers of
reflections are $6,15,24,42$, and the final vectors are
$\nu+3\eta,\nu+\tfrac72\eta,\nu+4\eta,\nu+5\eta$.
Since $-\eta$ has dominant representative $\eta$ in each of
these four systems, \eqref{main:eq:transport} gives \eqref{main:eq:secondshift}.
The same check for $A_1,A_2,G_2$ takes $1,2,5$ reflections.
The resulting signed contributions to $\mathcal N_k$ are, respectively,
\[
 -q^{4k+4}V((4k+5)\omega_1),\qquad
  q^{3k+4}V((3k+5)\omega_2),\qquad
 -q^{3k+5}V((3k+6)\omega_1).
\]

\subsection{The first failure at \texorpdfstring{$D_4$}{D4}}

In orthonormal coordinates take $\Lambda=e_1$,
$\rho=(3,2,1,0)$, $\theta=e_1+e_2$ and $\eta=2e_1$.
The translated vector is
\[
 \nu-(6+k)\eta=(-2k-8,2,1,0).
\]
Changing the signs of the first and fourth coordinates is an even
signed permutation of determinant one. Subtracting $\rho$ now gives
$(2k+5)\omega_1$. Thus the term in $\mathcal N_k$ is
\[
 q^{2k+4}V\bigl((2k+5)\omega_1\bigr).
\]
At level one this is the traceless symmetric tensor of rank seven,
of dimension $\binom{14}{7}-\binom{12}{5}=2640$. The level-two term
is the traceless tensor of rank nine at grade eight. This accounts
for the missing summand at grade seven in the comparison from level one.

\section{The first two corrections}\label{main:sec:null}

The theorem describes the finite multiplets before taking dimensions.
We now evaluate the first two corrections and identify the map of
current descendants responsible for the second one.

\subsection{The first null multiplet}

Let $M$ be the level-$k$ module induced from $\Fund$, with highest
vector $v_\Lambda$. The additional integrability relation at the
affine node is generated by
\[
 u_k=(J^\theta_{-1})^k v_\Lambda .
\]
Indeed, the affine Dynkin label is $k-(\Lambda,\theta)=k-1$.
The simple lowering operator at that node is $J^\theta_{-1}$, so
its $k$th power generates the singular vector \cite[Chapter~12]{Kac}.
The finite raising operators commute with $J^\theta_{-1}$.
The first null space is consequently
$U_k=V(\Lambda+k\theta)$, the highest-weight summand of
$\Fund\otimes\fg^{\otimes k}$. In particular
$\mathcal F_k^{(k)}=U_k$.

The dimension has a uniform expression. Put
$(x)_k=\prod_{i=0}^{k-1}(x+i)$, and use the quantum integer
$[x]_v=(v^x-v^{-x})/(v-v^{-1})$ at a generic parameter $v$.
Write $[x]_{v,k}=\prod_{i=0}^{k-1}[x+i]_v$.
This parameter is independent of the character variable $q$.

\begin{proposition}\label{main:prop:dim}
For $k\ge0$, with $U_0=\Fund$,
\begin{align}
 W(k):=\frac{\dim U_k}{\dim\Fund}
  &=\frac{(6\mathfrak n)_k(5\mathfrak n)_k(4\mathfrak n)_k}
    {k!\,(\mathfrak n+1)_k(2\mathfrak n+1)_k},\label{main:eq:Fktheta}\\
 \frac{\dim_v U_k}{\dim_v\Fund}
  &=\frac{[6\mathfrak n+2k]_v[3\mathfrak n]_v}
          {[6\mathfrak n]_v[3\mathfrak n+k]_v}
   \frac{[6\mathfrak n]_{v,k}[5\mathfrak n]_{v,k}[4\mathfrak n]_{v,k}}
        {[1]_{v,k}[\mathfrak n+1]_{v,k}[2\mathfrak n+1]_{v,k}} .
 \label{main:eq:qFk}
\end{align}
\end{proposition}

\begin{proof}
In the Weyl dimension formula for $V(\Lambda+k\theta)$ divided by
that for $V(\Lambda)$, every factor with $(\theta,\alpha)=0$
cancels. The root $\theta$ contributes $(H+2k)/H$. For every
remaining positive root, $(\theta,\alpha)$ is a positive integer
strictly less than two, hence one. Set
\[
 X=\{(\nu,\alpha):\alpha>0,\ (\theta,\alpha)=1\}
\]
with multiplicities. The remaining product is $\prod_{x\in X}(x+k)/x$.
The quantum Weyl formula replaces each argument by its quantum integer.
In particular, the heights in $X$ use roots in the long-root
normalization, also at $G_2$ and $F_4$.

Here are the height lists. A bracket $[a,b]$ in this display is
a unit-step interval. Multiset subtraction removes one occurrence.
\[
\begin{array}{c|l}
 \fg& X\\ \hline
 A_1&\varnothing\\
 A_2&\{1,2\}\\
 G_2&\{1,5/3,7/3,3\}\\
 D_4&[1,5]\sqcup[2,4]\\
 F_4&[1,8]\sqcup\{5/2,7/2,11/2,13/2\}\sqcup\{4,5\}\\
 E_6&([1,11]\sqcup[3,9]\sqcup[5,7])\setminus\{6\}\\
 E_7&([1,17]\sqcup[4,14]\sqcup[7,11])\setminus\{9\}
\end{array}
\]
For a direct enumeration start with the simple roots and close the
list under the reflections $a\mapsto a-\langle a,\alpha_i^\vee\rangle
\alpha_i$. For $a=\sum_i a_i\alpha_i>0$, retain it if
$\sum_i a_i(\theta,\alpha_i)=1$ and enter
$\sum_i a_i d_i(1+\delta_{i i_0})$ for $\Lambda=\omega_{i_0}$.
For example, at $G_2$ the retained roots are $\alpha_2+i\alpha_1$,
$0\le i\le3$, with heights $1+2i/3$.

To pass from $k$ to $k+1$, a height $x$ contributes
$(k+x+1)/(k+x)$. Cancelling adjacent heights in each row gives
\begin{equation}\label{main:eq:endpoints}
 \prod_{x\in X}\frac{u+x+1}{u+x}
 =\frac{(u+6\mathfrak n)(u+5\mathfrak n)(u+4\mathfrak n)(u+3\mathfrak n)}
 {(u+1)(u+\mathfrak n+1)(u+2\mathfrak n+1)(u+3\mathfrak n+1)} .
\end{equation}
Multiplying at $u=0,\ldots,k-1$ gives a factor
$3\mathfrak n/(3\mathfrak n+k)$ which cancels $(H+2k)/H$.
This proves \eqref{main:eq:Fktheta}. The endpoint cancellations apply
also to the quantum integers. The last two factors then give the
prefactor in \eqref{main:eq:qFk}.
\end{proof}

At level one there are $D$ current modes per ground state before
the null subtraction. Thus $b_1^{(1)}=D-W(1)$, giving
\eqref{main:eq:b11} directly. At $G_2$, the first two values of
$7W(k)$ are $64$ and $286$.

\subsection{Relations among the null descendants}

The descendants one grade above $U_k$ are the image of
\begin{equation}\label{main:eq:kernel}
 \Phi_k:\fg\otimes U_k\longrightarrow M_{k+1},
 \qquad x\otimes w\longmapsto J^x_{-1}w .
\end{equation}
Write $R_k=\ker\Phi_k$. The affine integrability relation generates
the full null submodule. Its component at grade $k+1$ is therefore
$\operatorname{im}\Phi_k$. Comparing the coefficients at this grade
in \eqref{main:eq:fundnumerator} gives $\mathcal F_{k+1}^{(k)}=[R_k]$.

\begin{proposition}\label{main:prop:nullrelations}
At $A_1$ the kernel is zero. At each other member there is a unique
simple root $\beta$ satisfying $(\theta,\beta)=1$ and
$(\Lambda,\beta)=0$, and
\[
 R_k=V\bigl(\Lambda+(k+1)\theta-\beta\bigr).
\]
For all seven members,
\begin{equation}\label{main:eq:nullratio}
 \xi_k:=\frac{\dim R_k}{\dim U_k}
 =\frac{(3\mathfrak n-1)(4\mathfrak n-1)}{\mathfrak n}
 \frac{k(k+5\mathfrak n)(k+6\mathfrak n+1)}
 {(k+1)(k+2\mathfrak n+1)(k+3\mathfrak n+1)}
 \frac{2k+6\mathfrak n+1}{2k+6\mathfrak n}.
\end{equation}
\end{proposition}

\begin{proof}
By \eqref{main:eq:rootcondition}, we need the long roots $r$ with
$(\nu,\theta-r)=1$. For a positive long root $r\ne\theta$, the
difference of coroots $\theta^\vee-r^\vee$ is a nonzero sum of
simple coroots with nonnegative integral coefficients. Each simple
coroot pairs with $\nu$ to give either one or two. The difference
must therefore be a single simple coroot perpendicular to $\Lambda$.
Writing $r=\theta-\beta^\vee$ and using $\|r\|^2=2$ gives
$(\theta,\beta)=1$. Conversely, for any such simple root perpendicular
to $\Lambda$, $s_\beta\theta=\theta-\beta^\vee$ is a long root
of the required height. In our list the qualifying simple roots are long.
Their indices in the order $A_2,G_2,D_4,F_4,E_6,E_7$ are
$2,2,2,1,2,1$. At $A_1$ there is no such root.
Thus there is precisely one term at this grade in each of the six
cases.

One can see the relation itself in the current algebra. Set
$\gamma=\theta-\beta$ and $e_\gamma=[f_\beta,e_\theta]$.
Since $f_\beta v_\Lambda=0$ and $\theta+\gamma$ is outside the root
system,
\[
 u'_k=k^{-1}J^{-\beta}_0u_k
      =J^\gamma_{-1}(J^\theta_{-1})^{k-1}v_\Lambda,\qquad
 e_\theta\otimes u'_k-e_\gamma\otimes u_k\in\ker\Phi_k .
\]
The two terms have the same image under $\Phi_k$ because the modes
commute. Applying $e_\beta$ to either term gives
$e_\theta\otimes u_k$, and the other simple raising operators
annihilate each term. Their difference is a highest vector of
weight $\Lambda+(k+1)\theta-\beta$. The single term just counted
exhausts the kernel.

For the dimension ratio put $s=(\theta,\alpha)$ and $x=(\nu,\alpha)$.
The Weyl factor for a positive root $\alpha$ is
$(sk+x+(\gamma,\alpha))/(sk+x)$. Using the root enumeration of
Proposition~\ref{main:prop:dim}, the offsets after cancelling common
entries in each row are
\[
\begin{array}{c|c|c}
s& x+(\gamma,\alpha)&x\\\hline
0&3\mathfrak n-1,\ 4\mathfrak n-1&1,\ \mathfrak n\\
1&0,\ 5\mathfrak n,\ 6\mathfrak n+1&1,\ 2\mathfrak n+1,\ 3\mathfrak n+1\\
2&6\mathfrak n+1&6\mathfrak n
\end{array}
\]
where further coincidences are cancelled at specialization.
Multiplication gives \eqref{main:eq:nullratio}, including zero at
$\mathfrak n=1/3$.
\end{proof}

At $G_2$, $\theta=\omega_2$ and $\beta=\alpha_2$. Thus
$\Lambda+2\theta-\beta=4\omega_1$ and the Weyl dimension formula
gives $\dim R_1=182$. The $14\cdot64$ possible descendants of
the first null multiplet span a space of dimension $896-182=714$.
There are $14+\dim\Sym^2\mathbf{14}=119$ oscillator states per
ground state at grade two. The irreducible module consequently has
\[
 \dim L_1(\omega_1)_2=7\cdot119-14\cdot64+182=119 .
\]
The finite multiplet $\mathbf{64}$ occurs again here. Indeed
$J^\theta_{-2}v_\Lambda$ is a highest vector for the finite algebra,
and $J^{-\theta}_2J^\theta_{-2}v_\Lambda=
(2k-(\Lambda,\theta))v_\Lambda=v_\Lambda$ at $k=1$.

\section{From the shift to character coefficients}\label{main:sec:coefficients}

Let $b_m^{(k)}=\dim L_k(\Lambda)_m/\dim\Fund$. Evaluating $P(q)$ at
the identity gives the oscillator counts
\[
 \sum_{m\ge0}p_m(D)q^m=\prod_{n\ge1}(1-q^n)^{-D}
   =1+Dq+\frac{D(D+3)}2q^2+\frac{D(D+1)(D+8)}6q^3+\cdots .
\]
Write $p_m=p_m(D)$. Before the first null grade,
$b_m^{(k)}=p_m$. The same endpoint $J_k$ as in
Theorem~\ref{main:thm:range} controls the expansion using only long roots.

\begin{corollary}\label{main:cor:counts}
For $k\ge1$ and $0\le i<J_k$, the following formulas hold with $0\le j\le i$.
\begin{align}
 b_{k+i}^{(k)}
 &=p_{k+i}+\sum_{j=0}^i(-1)^{j+1}p_{i-j}T_j(k),\label{main:eq:counts}\\
 T_j(k)&=\frac{\dim\mathcal F_{k+j}^{(k)}}{\dim\Fund}
 =(-1)^{j+1}\!\!
 \sum_{\substack{r\ \mathrm{long\ root}\\(\nu,r)=H-j}}
 \ \prod_{\alpha>0}\left(1-\frac{(H+k)(r,\alpha)}{(\nu,\alpha)}\right).
 \label{main:eq:rootproduct}
\end{align}
\end{corollary}

\begin{proof}
By Lemma~\ref{main:lem:min} only long roots contribute at offsets
$0\le j\le i<J_k$. The signed dimension of $\mathcal A(y)$ is
$\prod_{\alpha>0}(y,\alpha)/(\rho,\alpha)$, since the product in
the numerator is Weyl anti-invariant. Substitute $y=\nu-(H+k)r$
from \eqref{main:eq:rootcondition}, divide by $\dim\Fund$, and extract
the sign in \eqref{main:eq:fundnumerator}. Multiplication by the oscillator
series gives \eqref{main:eq:counts}. At $i=J_k$ the long-root sum first
misses the term $\epsilon_{-\eta}\dim V(\mu_{-\eta}(k))/\dim\Fund$,
since $p_0=1$.
\end{proof}

The first two functions are $T_0(k)=W(k)$ and $T_1(k)=W(k)\xi_k$.
Since $J_1\ge5$ throughout the series, the next three corrections
at every level follow from the level-one entries below by adding
$(k-1)\theta$ to each highest weight. We use Dynkin labels
$[a_1\ldots a_r]$ and the signs of \eqref{main:eq:fundnumerator}.
\begin{equation}\label{main:eq:seeds}
\begin{array}{c|lll}
 \fg&\mathcal F_3^{(1)}&\mathcal F_4^{(1)}&\mathcal F_5^{(1)}\\ \hline
 A_1&0&0&-[7]\\
 A_2&-[05]&0&[16]\\
 G_2&0&-[60]&0\\
 D_4&[3002]+[3020]&[4011]-[0033]&[5100]-[1024]-[1042]\\
 F_4&[0021]&[0022]&[0104]\\
 E_6&[101010]&[200020]+[102001]&[201011]+[103000]\\
 E_7&[0001001]&[0100101]&[0000201]+[0200011]
\end{array}
\end{equation}
To obtain the three columns, take $j=2,3,4$ in turn and use
the list of roots generated in Proposition~\ref{main:prop:dim}. Keep
the long roots of height $(\nu,r)=H-j$. Form the Dynkin labels
of $\nu-(H+1)r$. Whenever the $i$th label is negative, subtract
that label times the $i$th column of the Cartan matrix
$A_{ab}=\langle\alpha_b,\alpha_a^\vee\rangle$. Once all labels are
positive, subtract one from each. For $s$ reflections the sign in the
table is $(-1)^{s+j+1}$.

For instance, the positive long roots at $G_2$ have heights $4,3,1$.
There is no root at height $2$. At height $1$ the root is $\alpha_2$
and reflection in $\alpha_2$ sends the labels $(17,-9)$ of
$\nu-5\alpha_2$ to $(-10,9)$.
The next two reflections, in $\alpha_1$ and then $\alpha_2$,
give $(10,-1)$ and $(7,1)$. Subtracting $\rho$ gives $6\omega_1$,
and the three reflections give the entry $-[60]$. At $j=4$ a
root of height zero would be required, so this entry vanishes.

\subsection{The third correction}

The column at $j=2$ gives a common rational formula
\begin{equation}\label{main:eq:thirdmult}
 \begin{split}
 T_2(k)&=W(k)\xi_k\zeta_k,\\
 \zeta_k&=2(3\mathfrak n-2)
 \frac{(k+1)(k+4\mathfrak n)(k+5\mathfrak n+1)(k+6\mathfrak n+2)}
 {(k+2)(k+2\mathfrak n)(k+3\mathfrak n+2)(k+4\mathfrak n+2)}
 \frac{2k+6\mathfrak n+2}{2k+6\mathfrak n+1}.
 \end{split}
\end{equation}
To verify it, take a summand $V(\mu)$ of the first column of
\eqref{main:eq:seeds} and let $\lambda$ be the highest weight of
$R_1$. Shift both by $(k-1)\theta$. In their Weyl quotient each
factor has the form
\[
 \frac{sk+(\rho+\mu,\alpha)-s}{sk+(\rho+\lambda,\alpha)-s},
 \qquad s=(\theta,\alpha).
\]
For $s>0$, pairing the displayed weights with the positive roots
and cancelling common offsets gives
\[
\begin{array}{c|c|c}
 s&\text{numerator offsets}&\text{denominator offsets}\\ \hline
 1&1,\ 4\mathfrak n,\ 5\mathfrak n+1,\ 6\mathfrak n+2&
   2,\ 2\mathfrak n,\ 3\mathfrak n+2,\ 4\mathfrak n+2\\
 2&6\mathfrak n+2&6\mathfrak n+1
\end{array}
\]
with further cancellations at specialization. The products for
$s=0$, summed with signs, are $-1,2,5,8,14$ at $A_2,D_4,F_4,E_6,E_7$,
respectively. These give $2(3\mathfrak n-2)$. At $G_2$ this factor
vanishes, and at $A_1$ the factor $\xi_k$ vanishes.
Combining the three ratios with the two remaining columns gives
\begin{align*}
 b_{k+2}^{(k)}&=p_{k+2}-W(k)\bigl[p_2-\xi_k(D-\zeta_k)\bigr],\\
 b_{k+3}^{(k)}&=p_{k+3}-W(k)\bigl[p_3-\xi_k(p_2-D\zeta_k)\bigr]+T_3(k),\\
 b_{k+4}^{(k)}&=p_{k+4}-W(k)\bigl[p_4-\xi_k(p_3-\zeta_k p_2)\bigr]
                    +D T_3(k)-T_4(k).
\end{align*}

\subsection{Two summands at the same Casimir}\label{main:signedpair}

At $D_4$ the fourth correction is a difference of two characters.
The two highest weights in the middle column of \eqref{main:eq:seeds}
move by $(k-1)\omega_2$, since $\theta=\omega_2$. They have the
same Casimir by \eqref{main:eq:casimir}. The two terms nevertheless have
different dimensions. With $X=k(k+9)$ and
$B=k(k+4)(k+\tfrac92)(k+5)(k+9)$ the Weyl formula gives
\begin{align*}
 T_3(k)
 &=\frac{\dim[4,k-1,1,1]-\dim[0,k-1,3,3]}{8}\\
 &= B\left(\frac{(X+14)^2}{864}
             -\frac{(X+8)(X+20)}{1080}\right)
  =\frac{B}{4320}\bigl(X^2+28X+340\bigr).
\end{align*}
Here commas separate Dynkin labels. At level one the dimensions are
$8800$ and $6600$, so the net correction is $2200/8=275$.
Each Weyl product factors into linear terms in $k$. Their difference
has an irreducible quartic factor. Indeed, modulo seven the quartic
becomes $((k+1)^2-1)^2+4$. A root would satisfy
$(k+1)^2=1\pm\sqrt{-4}$. Since $-4$ is a nonsquare in $\mathbb F_7$,
the right-hand sides lie in $\mathbb F_{49}$ and have norm $5$,
a nonsquare in $\mathbb F_7$.
Thus a root has degree four over $\mathbb F_7$.

At $G_2$ the third correction vanishes at every level, while the
fourth survives. At level one \eqref{main:eq:counts} gives
\[
 \dim L_1(\omega_1)_4
 =7\cdot4165-64\cdot770+182\cdot119-714=819 .
\]
From level one to two we shift the three nonzero corrections by $\omega_2$.
Including the signs in \eqref{main:eq:fundnumerator} gives
\[
 \mathcal N_2^{G_2}(q)=[10]-q^2[12]+q^3[41]-q^5[61]+O(q^7).
\]

\section{Concluding remark}

At level one the fourth numerator coefficient illustrates what survives
when we pass from characters to dimensions. By \eqref{main:eq:casimir} all
its constituents have $C_2-C_2(\Fund)=8(H+1)=48\mathfrak n+8$.
At $D_4$ their net dimension $2200$ conceals the difference
$8800-6600$. The \hyperref[sec:intro]{opening calculation of the
supplement} recovers the sign directly. Tensoring the preceding
correction with the adjoint gives two copies of $[4011]$ on this
Casimir line. The known terms in the tensor formula
contribute $[4011]+[0033]$, leaving $[4011]-[0033]$. The modular equation sees only the net
dimension.

The first failure of the highest-root shift leads to higher
powers of the fundamental representations. At $A_2$, starting with
$\mathbf3$, the first longer translation contributes
$q^{3k+4}\Sym^{3k+5}\overline{\mathbf3}$. At $D_4$ it gives the
traceless symmetric tensors of rank $2k+5$ on $\mathbf8_v$.
In both cases the same translation determines the endpoint for
comparison with every higher level. At $D_4$ the vector $\eta=2\omega_1$
also gives a second direction for the
\hyperref[prop:jointshifts]{mixed family $V(\Lambda+s\theta+t\eta)$}
of the supplement.

Appendix~\ref{app:uniform-shells} extends the sharp range to every
integrable ground weight, including at $E_8$. The first longer
coroot shell always determines the endpoint. The ground weight
selects the contributing translations by a linear pairing and can
produce ties. This raises the question of which of the resulting
signed characters can also be recovered from finite tensor products.

\subsection*{Acknowledgements}
The author thanks Kaiwen Sun for helpful discussions.
The author is also grateful to Sunil Mukhi for sharing his perspective on the exceptional series.
The author is supported in part by the BIMSA start-up fund and the Beijing
Natural Science Foundation International Scientist Project No.~IS25024.

Claude assisted the initial computations and preparation of the source notes.
Codex assisted with computational checks, proof reconstruction, manuscript
revision and preparation of the supplement.

\makeatletter
\@setaddresses\label{main-end}
\let\addresses\@empty
\makeatother

\newgeometry{margin=0.94in,headheight=13pt,headsep=18pt}
\makeatletter
\def\@mainsize{10}\def\@ptsize{0}
\def\@typesizes{%
  \or{5}{6}\or{6}{7}\or{7}{8}\or{8}{10}\or{9}{11}%
  \or{10}{12}\or{\@xipt}{13}\or{\@xiipt}{14}\or{\@xivpt}{17}%
  \or{\@xviipt}{20}\or{\@xxpt}{24}}
\normalsize \linespacing=\baselineskip
\makeatother
\setcounter{section}{0}
\renewcommand*{\theHsection}{supp.\arabic{section}}
\renewcommand*{\theHsubsection}{\theHsection.\arabic{subsection}}
\renewcommand*{\theHequation}{\theHsection.\arabic{equation}}
\providecommand*{\theHstheorem}{}
\renewcommand*{\theHstheorem}{\theHsection.\arabic{stheorem}}
\numberwithin{table}{section}
\renewcommand{\theequation}{S\thesection.\arabic{equation}}
\setlist{leftmargin=*,itemsep=2pt,topsep=3pt}

\renewcommand{\arraystretch}{1.1}

\allowdisplaybreaks
\raggedbottom
\setlength{\emergencystretch}{1.5em}
\setlength{\textfloatsep}{10pt plus 1pt minus 2pt}
\setlength{\intextsep}{9pt plus 1pt minus 2pt}
\setlength{\tabcolsep}{4pt}

\markboth{KIMYEONG LEE}{SUPPLEMENTARY RESULTS FOR THE EXCEPTIONAL SERIES}
\pdfbookmark[0]{Supplementary material}{cmp.supp}
\phantomsection\label{supp-begin}
\begin{center}
{\large\bfseries\color{ink}Supplementary material\par}
\smallskip
{\small\hyperref[main:sec:intro]{Main paper, pp.~1--\pageref*{main-end}}
\quad$\cdot$\quad
\hyperref[reader:routes]{Guide to the results, p.~\pageref*{reader:routes}}}
\end{center}
\section{One coefficient in three calculations}\label{sec:intro}

In \hyperref[main:signedpair]{Section~\ref*{main:signedpair} of the main paper}
two $D_4$ characters enter with opposite signs. Where does the minus sign
come from? We compare the affine numerator, a finite tensor product and
the modular equation, keeping the full characters until the last step.

\smallskip
\noindent{\bfseries\color{ink}The affine numerator.}
Put $A=[q^4]\mathcal N_1=\mathcal F_4^{(1)}$ and $x=\mathfrak n=H/6$.
By \eqref{main:eq:casimir} each constituent has relative Casimir
$C_2-C_2(F)=8(H+1)=48x+8$. The label $F_{48,8}$ records this
line. Since $3<J_1$ at every member,
\hyperref[main:thm:range]{Theorem~\ref*{main:thm:range}} gives
\[
 \mathcal F_{k+3}^{(k)}=A^{\langle k-1\rangle},\qquad
 A\big|_{D_4}=[4011]-[0033],\qquad
 \mathcal F_{k+3}^{(k)}\big|_{D_4}=[4,k-1,1,1]-[0,k-1,3,3].
\]
Thus determining one signed character fixes a correction at every level.

\smallskip
\noindent{\bfseries\color{ink}The tensor product.}
Write $\Pi_c$ for the operation of retaining all terms of relative
Casimir $c$ in a signed sum. Start with the preceding entry
$\mathcal F_3^{(1)}=-[q^3]\mathcal N_1=F_{36,6}$ of \eqref{main:eq:seeds}.
Let $L$ be the \hyperref[sum:known]{sum of known terms} specified
just before Corollary~\ref{cor:shared-quartic-remainder}. At $D_4$,
$F_{36,6}=[3002]+[3020]$ and $c=56$. The adjoint weights give
\[
 \Pi_{56}(F_{36,6}\otimes\mathfrak g)=2[4011],
 \qquad \Pi_{56}L=F_{44,12}+F'_{44,12}=[0033]+[4011].
\]
To see the multiplicity two, write the two input weights as $\mu_\pm$
with $\mu_\pm+\rho=(7,3,2,\pm1)$ in orthonormal coordinates.
Each has relative Casimir $42$. Adding a root $\alpha$ in the Weyl
alternant changes this value by $2(\mu_\pm+\rho,\alpha)+2$, even if
one must reflect back to the dominant chamber. To reach $56$ we need
$(\mu_\pm+\rho,\alpha)=6$. Among the roots $\pm e_i\pm e_j$, $i<j$,
only $e_1\mp e_4$ works in the respective cases. Both sums give the
dominant weight $[4011]$. In $L$ we need only the terms with $a+b=56$,
since $x=1$ at $D_4$. These are precisely the two terms displayed
above. The negative copy of $[0033]$ comes entirely from subtracting $L$.
At all seven members one obtains
\[
 A=\Pi_{8(H+1)}(F_{36,6}\otimes\mathfrak g-L).
\]
At $G_2$, for example, $F_{36,6}=0$ and $\Pi_{40}L=F_{42,12}=[60]$,
giving the entry $-[60]$ in \eqref{main:eq:seeds}.

The same signed character occurs in the quantum dimension problem.
Of the thirty products in Section~\ref{sec:quantum}, two remain after
the reconstruction, $F_{36,6}\otimes\mathfrak g$ and $F\otimes X_4$.
By Corollary~\ref{cor:shared-quartic-remainder} their normalized remainders
agree modulo the rational linear span of the $63$ known ratios.
At the seven members a representative $U$ of this class satisfies
$U(v^x,v)=\dim_v A/\dim_v F$, with $v$ the quantum parameter.

\smallskip
\noindent{\bfseries\color{ink}The modular equation.}
Write $b_i=b_i^{(1)}$, $b_0=1$, $\alpha=(7H+6)/(12(H+6))$,
$h=H/(H+6)$ and $\sigma_s(r)=\sum_{d\mid r}d^s$. Comparing powers
of $q^{\alpha+i}$ in the Mathur--Mukhi--Sen equation \eqref{eq:mmseq}
gives, for $i\ge1$,
\[
 i(i+h)b_i=\sum_{r=1}^i
 \bigl[240\alpha(\alpha-\tfrac16)\sigma_3(r)
      -4(\alpha+i-r)\sigma_1(r)\bigr] b_{i-r}.
\]
Remove the oscillators as in \eqref{main:eq:fundnumerator} by setting
$\sum c_mq^m=(\sum b_iq^i)\prod_{r\ge1}(1-q^r)^D$. At $D_4$,
\[
 \frac{1+8q+36q^2+128q^3+394q^4+\cdots}
 {1+28q+434q^2+4872q^3+44051q^4+\cdots}
 =1-20q+162q^2-600q^3+275q^4+\cdots .
\]
The grade-four space has dimension $8\cdot394=3152$. The numerator
contributes $8\cdot275=2200=8800-6600$. At each member the same
recursion reproduces the signed Weyl dimension in \eqref{main:eq:seeds}.

\smallskip
\noindent\begin{tabular*}{\linewidth}{@{}l@{\extracolsep{\fill}}rrrrrrr@{}}
\toprule
 & $A_1$ & $A_2$ & $G_2$ & $D_4$ & $F_4$ & $E_6$ & $E_7$\\
\midrule
$(\dim F)c_4$ & $0$ & $0$ & $-714$ & $2200$ & $1\,341\,522$ & $12\,301\,200$ & $339\,066\,000$\\
\bottomrule
\end{tabular*}

\smallskip
With $p_0=c_0=1$, logarithmic differentiation gives
$m p_m=D\sum_{r=1}^m\sigma_1(r)p_{m-r}$ and division gives
$c_m=b_m-\sum_{r=1}^m p_r c_{m-r}$. Substituting $H=6x$ and
\eqref{main:eq:D} through $m=4$ yields $c_4=U_{\rm cl}(x)$ in
$\QQ(x)$ as in \eqref{eq:classicalshared}. This recovers the net dimension from the modular equation. Separating
the two $D_4$ terms required their highest weights. A uniform splitting
of $U$ remains open.

\clearpage
\phantomsection\label{reader:routes}\label{sec:status}
\pdfbookmark[1]{The two directions in the weight lattice}{map.directions}
\begin{center}{\large\bfseries\color{ink}The two directions in the weight lattice}\end{center}

\noindent{\bfseries\color{ink}Inside the range of the shift.}
Theorem~\ref{main:thm:range} of the main paper compares levels
$k<\ell$ at fixed offset $j$. The allowed range $0\le j<J_k$
depends only on $k$. At grade $m=k+j$ each long-root contribution
has relative Casimir
\[
 C_2-C_2(F)=2m(H+k)=12m\mathfrak n+2mk .
\]
In the tensor tables $F_{a,b}$ refers to the Casimir line
$a\mathfrak n+b$, whereas $\mathcal F_m^{(k)}$ records a signed
numerator coefficient with the alternating sign in
\eqref{main:eq:fundnumerator} removed. For $1\le k\le m\le4$,
Proposition~\ref{prop:fundnumerator} identifies
$\mathcal F_m^{(k)}=F_{12m,2mk}$ by comparing highest weights.
At $G_2$, the diagonal $m=k$ begins with $F_{12,2}=\mathbf{64}$
and $F_{24,8}=\mathbf{286}$. The off-diagonal term
$F_{24,4}=\mathbf{182}$ counts relations at level one.

\medskip
\noindent{\bfseries\color{ink}At the first failure.}
For $D_4,F_4,E_6,E_7$ the longer vector of Lemma~\ref{main:lem:min}
has squared length four. Its line $m=2k+2\mathfrak n+2$ has offset
$J_k=k+2\mathfrak n+2$. At this offset the shift from level $k$
fails for every $\ell>k$. The highest weight in
\eqref{main:eq:secondshift} is $\Lambda+(k+\mathfrak n+1)\eta$.
Increasing the level by one adds $\eta$ to this weight and two to
its grade. In these four cases $\eta-\theta$ is a long
root orthogonal to $\theta$. Propositions~\ref{prop:ystar}
and~\ref{prop:jointshifts} give the classical and quantum dimensions
along $\eta$ and in the two directions together. At $F_4$ the
half-integral value of $k+\mathfrak n+1$ is treated after
\eqref{eq:ystarcorr}.

\medskip
\noindent{\bfseries\color{ink}From coefficients to characters.}
The oscillator factor in \eqref{main:eq:fundnumerator} restores the
graded dimensions. Sections~\ref{sec:level1}--\ref{sec:level3} ask which
modular equations and pairings realize these data. Their modular and
categorical assertions require independent arguments. In particular,
the shift theorem concerns the seven pairs in \eqref{main:eq:members}.
It does not extend the list of integrable modules to an intermediate point.

\medskip
\noindent{\bfseries\color{ink} Guide to the results}\par
\smallskip
\noindent\begin{tabular*}{\linewidth}{@{}l@{\extracolsep{\fill}}lr@{}}
\toprule
Section & Subject & Page\\\midrule
2 & Adjoint pieces, reflection and $X_5$ & \localpage{sec:line0}\\
3 & Fundamental weights and Dynkin indices & \localpage{sec:fund}\\
4 & Tensor products and the first four affine grades & \localpage{sec:decomp}\\
5 & Shifts by $\theta$ and $\eta$, null multiplets and relations & \localpage{sec:ktheta}\\
6 & Winding traces, the common remainder and mixed braids & \localpage{sec:quantum}\\
7 & The level-one modular matrix & \localpage{sec:level1}\\
8 & The $E_8$ pairing and characters with a fugacity & \localpage{sec:e8}\\
9 & The level-two equation and its Hecke solutions & \localpage{sec:level2}\\
10 & Level three, the holomorphy obstruction and the $c=32$ extension & \localpage{sec:level3}\\
11 & Integral series, the involutions and negative level & \localpage{sec:line}\\
12 & The intermediate point and the proposed trefoil & \localpage{sec:e7half}\\
A & Dimensions, indices, highest weights and quantum products & \localpage{app:tables}\\
B, C & Ramond characters and the rational vacuum list & \localpage{app:ramond-span}, \localpage{app:arithmetic}\\
D & Sharp shift for arbitrary integrable ground weights & \localpage{app:uniform-shells}\\
\bottomrule
\end{tabular*}

\medskip
\noindent{\bfseries\color{ink} Numbering and scope.}
The main paper is self-contained. The supplement records further
results without their full proofs. Signed character identities hold
in the representation ring at the stated Lie algebras. Rational
identities in $\mathfrak n$ or $(Q,q)$ alone do not furnish a tensor
category at generic parameters. Its sections, statements and tables
retain the numbering of the longer working manuscript identified at the
\hyperref[sec:credits]{end of the supplement}. Supplementary equations
carry the prefix S. The \hyperref[guide:companion]{guide on
p.~\pageref*{guide:companion}} links corresponding results in the two parts.

\clearpage
\section{The exceptional line and its adjoint pieces}\label{sec:line0}

Set $H=\hv$, $\mathfrak n=H/6$ and $\l=-6/H=-1/\mathfrak n$.
We normalize the highest root by $(\theta,\theta)=2$ and put
$\rho=\frac12\sum_{\alpha>0}\alpha$. Then
$C_2(\mu)=(\mu,\mu+2\rho)$, $C_2(\fg)=12\mathfrak n$, and
$\rho^2=H\dim\fg/12$ by the Freudenthal--de Vries formula.
We use $\mathfrak n$ for dimensions, Casimirs and index ratios,
$H$ for conformal weights, and $\l$ for the involutions and the
level-one modular equation. In the representation tables $n$ denotes the
$\theta$-level. The Landsberg--Manivel parameter $a=H/3-2$ takes the
values $1,2,4,8$ at $F_4,E_6,E_7,E_8$, respectively. In Vogel's plane the
exceptional line is $(\l:1-\l:2)$, represented by
$(\alpha,\beta,\gamma)=(-2,H/3+2,2H/3)$ with $t=H$. The reflection
$\l\mapsto1-\l$ exchanges $\alpha$ and $\beta$.
\be
\begin{gathered}
\text{\small Level one with $H=h^\vee$, $\lambda=-6/H$, $c=2(5H-6)/(H+6)$ and $h_\Fund=H/(H+6)$.}\\[3pt]
\begin{array}{c|cccccccccc|ccc}
 & {\rm LY} & A_1 & A_2 & G_2 & D_4 & F_4 & E_6 & E_7 & E_{7\frac12} & E_8 & {\rm LY}' & \mathrm{triv.} & E_8' \\ \hline
 H & \tfrac{3}{2} & 2 & 3 & 4 & 6 & 9 & 12 & 18 & 24 & 30 & -1 & \tfrac{6}{5} & -36 \\
 c & \tfrac25 & 1 & 2 & \tfrac{14}5 & 4 & \tfrac{26}5 & 6 & 7 & \tfrac{38}5 & 8 & -\tfrac{22}5 & 0 & \tfrac{62}5 \\
 h_\Fund & \tfrac15 & \tfrac14 & \tfrac13 & \tfrac25 & \tfrac12 & \tfrac35 & \tfrac23 & \tfrac34 & \tfrac45 & \tfrac56 & -\tfrac15 & \tfrac16 & \tfrac65 \\
 \dim\fg & 1 & 3 & 8 & 14 & 28 & 52 & 78 & 133 & 190 & 248 & 0 & 0 & -434 \\
 \Fund & 1 & 2 & 3 & 7 & 8 & 26 & 27 & 56 & 57 & 0 & 1 & 0 & 682 \\
 N & 1 & 1 & 2 & 1 & 3 & 1 & 2 & 1 & 1 & - & 1 & - & 1
\end{array}
\end{gathered}
\label{eq:series}
\ee

Write $\Lambda$ for the highest weight of $\Fund$. The Sugawara
weight at level $k$ is $h_\mu=C_2(\mu)/[2(H+k)]$. At level one,
\begin{equation}\label{eq:chF}
\begin{aligned}
 c&=\frac{\dim\fg}{H+1}=\frac{2(5H-6)}{H+6},\qquad
 h_\Fund=\frac{C_2(\Fund)}{2(H+1)}=\frac{H}{H+6},\\
 C_2(\Fund)&=\frac{2\mathfrak n(6\mathfrak n+1)}{\mathfrak n+1}.
\end{aligned}
\end{equation}
The $\LY'$ column uses the genuine Lee--Yang vacuum. At $H=-1$
evaluate $c$ and $h_\Fund$ using the reduced rational expressions in
\eqref{eq:chF}. The $\LY$ column uses the lowest-weight sector
$h=-1/5$ for the effective vacuum exponent.

Under $\l\mapsto1/\l$ the paired parameters satisfy
$H\widetilde H=36$, $c+\widetilde c=8$ and
$h_\Fund+\widetilde h_\Fund=1$ (Sections~\ref{sec:e8} and~\ref{sec:invol}).
The $\Fund$ row records the fundamental dimensions, and $N$ counts
the level-one weights of that dimension. In the quantum formulas
$Q,q$ are independent and specialize to $Q=q^{\mathfrak n}$ at a Lie
member (Section~\ref{sec:quantum}). In the modular sections
$q=e^{2\pi i\tau}$ denotes the Fourier variable. The scope of the
identities is specified in Section~\ref{sec:status}.

The seven members with a nonzero level-one fundamental are
$A_1,A_2,G_2,D_4,F_4,E_6,E_7$. We call these the seven members.
Including $E_8$ gives the eight ordinary Lie members.
Here and below, the term fermionic refers to the sector obtained by
tensoring $F$ with adjoints. It carries no assumption on statistics.

\subsection{The adjoint pieces}\label{sec:bos}

The universal decompositions through cubic order are [De, CdM]
\be
\fg\otimes\fg &=& 1+\fg+X_2+Y_2+Y_2^*,\qquad \Sym^2\fg=1+Y_2+Y_2^*,\quad \Lambda^2\fg=\fg+X_2,\nn\\
\Sym^3\fg &=& \fg+X_2+A+Y_3+Y_3^*,\qquad \Lambda^3\fg=1+X_2+Y_2+Y_2^*+X_3,\nn\\
\fg\otimes X_2 &=& \fg+X_2+Y_2+Y_2^*+A+C+C^*+X_3,\nn\\
\fg\otimes Y_2 &=& \fg+X_2+Y_2+A+C+Y_3,\qquad \fg\otimes Y_2^*=\fg+X_2+Y_2^*+A+C^*+Y_3^*,
\label{eq:bosdec}
\ee
with $Y_k=V(k\theta)$ and, in Bourbaki labelling at $E_7$, $X_2=\omega_3$, $Y_2^*=\omega_6$,
$A=\omega_1+\omega_6$, $C=\omega_1+\omega_3$, $C^*=\omega_2+\omega_7$, $X_3=\omega_4$,
$Y_3^*=2\omega_7$.  Their dimensions are
\be
 \dim \mathfrak g &=& \frac{2 (5 \mathfrak n - 1) (6 \mathfrak n + 1)}{\mathfrak n + 1} ,\nn\\
 \dim X_2 &=& \frac{5 (3 \mathfrak n - 1) (4 \mathfrak n + 1) (5 \mathfrak n - 1) (6 \mathfrak n + 1)}{(\mathfrak n + 1)^{2}} ,\nn\\
 \dim Y_2 &=& \frac{90 \mathfrak n^{2} (4 \mathfrak n + 1) (5 \mathfrak n - 1)}{(\mathfrak n + 1) (\mathfrak n + 2)} ,\nn\\
 \dim Y_2^* &=& \frac{90 \mathfrak n^{2} (3 \mathfrak n - 1) (6 \mathfrak n + 1)}{(\mathfrak n + 1)^{2} (\mathfrak n + 2)} ,\nn\\
 \dim A &=& \frac{27 (3 \mathfrak n - 1) (4 \mathfrak n - 1) (4 \mathfrak n + 1) (5 \mathfrak n - 1) (5 \mathfrak n + 1) (6 \mathfrak n + 1)}{(\mathfrak n + 1)^{2} (\mathfrak n + 3) (2 \mathfrak n + 3)} ,\nn\\
 \dim C &=& \frac{640 \mathfrak n^{2} (3 \mathfrak n - 1) (3 \mathfrak n + 1) (5 \mathfrak n - 1) (5 \mathfrak n + 1)}{(\mathfrak n + 1) (\mathfrak n + 2) (2 \mathfrak n + 3)} ,\nn\\
 \dim C^* &=& \frac{640 \mathfrak n^{2} (2 \mathfrak n - 1) (4 \mathfrak n - 1) (4 \mathfrak n + 1) (6 \mathfrak n + 1)}{(\mathfrak n + 1)^{3} (\mathfrak n + 2) (\mathfrak n + 3)} ,\nn\\
 \dim X_3 &=& \frac{10 (2 \mathfrak n - 1) (3 \mathfrak n + 1) (4 \mathfrak n - 1) (5 \mathfrak n - 1) (5 \mathfrak n + 1) (6 \mathfrak n + 1)}{(\mathfrak n + 1)^{3}} ,\nn\\
 \dim Y_3 &=& \frac{10 \mathfrak n^{2} (4 \mathfrak n + 1) (5 \mathfrak n - 1) (5 \mathfrak n + 1) (6 \mathfrak n + 1) (6 \mathfrak n + 5)}{(\mathfrak n + 1)^{2} (\mathfrak n + 2) (\mathfrak n + 3)} ,\nn\\
 \dim Y_3^* &=& - \frac{10 \mathfrak n^{2} (\mathfrak n - 5) (3 \mathfrak n - 1) (4 \mathfrak n - 1) (5 \mathfrak n - 1) (6 \mathfrak n + 1)}{(\mathfrak n + 1)^{3} (\mathfrak n + 2) (2 \mathfrak n + 3)} .
\label{eq:bosdims}
\ee

The reflection $\l\mapsto1-\l$ sends
$\mathfrak n\mapsto-\mathfrak n/(1+\mathfrak n)$. With
$\kappa_X=C_2(X)/C_2(\fg)$, \eqref{eq:bosdims} and Table~\ref{tab:bos} give
\[
 \dim X^*(\l)=\dim X(1-\l),\qquad
 \kappa_{X^*}(\l)=\kappa_X(1-\l),\qquad X=Y_2,Y_3,C.
\]
Multiplying the second identity by $C_2(\fg)=12\mathfrak n$ gives the
Casimir line transformation $a\mathfrak n+b\mapsto(a-b)\mathfrak n-b$.
The sign conventions are fixed by $\dim C(E_8)=4096000$,
$\dim C^*(E_8)=147250$, and $\dim Y_3^*(E_7)=+1463$.
Appendix~\ref{app:adjoint-indices} gives the corresponding indices
and the data for the fifteen degree-four pieces of Cohen--de Man.

At specialization, a weight $\mu$ with singular $\mu+\rho$ contributes
zero. Otherwise its signed character is
$\det(w)\chi_{w(\mu+\rho)-\rho}$ with $w(\mu+\rho)$ dominant.
Equal dominant weights are collected after this operation.

\begin{table}[!htbp]
\caption{Adjoint-generated universal pieces: Casimir and dimension.  LY$'$ is the genuine
Lee--Yang point $\hv=-1$ ($\l=6$).}
\begin{center}\scriptsize
\begin{tabular}{|c|c||r|r|r|r|r|r|r|r|r|r|r|}\hline
 & $C_2$ & $\LY'$ & $LY$ & $A_1$ & $A_2$ & $G_2$ & $D_4$ & $F_4$ & $E_6$ & $E_7$ & $E_{7\frac12}$ & $E_8$ \\ \hline
$\mathfrak g$ & $12\mathfrak n$ & 0 & 1 & 3 & 8 & 14 & 28 & 52 & 78 & 133 & 190 & 248 \\
$X_2$ & $24\mathfrak n$ & 0 & -1 & 0 & 20 & 77 & 350 & 1274 & 2925 & 8645 & 17765 & 30380 \\
$Y_2$ & $24\mathfrak n+4$ & -1 & 1 & 5 & 27 & 77 & 300 & 1053 & 2430 & 7371 & 15504 & 27000 \\
$Y_2^*$ & $20\mathfrak n-4$ & 0 & -1 & 0 & 8 & 27 & 105 & 324 & 650 & 1539 & 2640 & 3875 \\
$A$ & $32\mathfrak n$ & 0 & 0 & 0 & 27 & 189 & 1701 & 10829 & 34749 & 152152 & 392445 & 779247 \\
$C$ & $36\mathfrak n+6$ & 1 & -1 & 0 & 70 & 448 & 4096 & 29172 & 105600 & 573440 & 1770496 & 4096000 \\
$C^*$ & $30\mathfrak n-6$ & 0 & 0 & -3 & 0 & 64 & 700 & 4096 & 11648 & 40755 & 87040 & 147250 \\
$X_3$ & $36\mathfrak n$ & 0 & 0 & -5 & 0 & 182 & 2520 & 19448 & 70070 & 365750 & 1089270 & 2450240 \\
$Y_3$ & $36\mathfrak n+12$ & 0 & 1 & 7 & 64 & 273 & 1925 & 12376 & 43758 & 238602 & 749360 & 1763125 \\
$Y_3^*$ & $24\mathfrak n-12$ & 0 & 0 & 0 & 1 & 7 & 56 & 273 & 650 & 1463 & 1520 & 0 \\
\hline
\end{tabular}
\end{center}
\label{tab:bos}
\end{table}

\subsection{The first nonlinear factor}\label{sec:dimfactorization}

Let $D=\dim\fg$ be the ordinary dimension of the adjoint representation.
Westbury's degree-five piece $X_5$ has the following dimension [We26, \S1.1.3].
\begin{equation}\label{eq:dimension-X5-boundary}
 \dim X_5=\frac{D(D-3)(D-6)(D^2-21D+8)}{120},\qquad
 D=\frac{2(6\mathfrak n+1)(5\mathfrak n-1)}{\mathfrak n+1}.
\end{equation}
This is minus the coefficient of $t^5$ in
$\prod_{m\ge1}(1-t^m)^D$. For $h^\vee\ge5$ this
counts the eigenspace in $\bigwedge^5\fg$ with Casimir
$5C_2(\fg)=60\mathfrak n$ [Kos, Theorem~4.23]. The negative values
at $A_2$ and $G_2$ are virtual dimensions.
Substituting Deligne's formula for $D$ gives
\be
\begin{aligned}
 \dim X_5={}&
 \frac{2(3\mathfrak n-1)(4\mathfrak n+1)(5\mathfrak n-1)(6\mathfrak n+1)}
      {(\mathfrak n+1)^5}\,(15\mathfrak n^2-2\mathfrak n-2)\\
 &\qquad{}\times(20\mathfrak n^2-13\mathfrak n-3)(30\mathfrak n^2+7\mathfrak n-3).
\end{aligned}
\label{eq:X5}\ee
The three quadratics have discriminants $124,409,409$ and are
irreducible over $\QQ$. None cancels against the denominator, so
the dimension admits no uniform product of rational linear factors
in $\mathfrak n$. Section~\ref{sec:deg4} gives the corresponding
examples with a fundamental factor.

In Bourbaki numbering, $X_5(E_7)=V(2\omega_5)\oplus
V(2\omega_2+\omega_6)$ and $X_5(E_8)=V(\omega_4)$
[We26, row $V_5(0,1,0)$]. At $E_7$ one has
$(\mu,\mu)=30$ and $(\mu,\rho)=75$ for both highest weights, so
each has $C_2(\mu)=180$.

At level one all three highest weights first occur among vacuum
descendants at grade $15$ [FK80]. For roots $\beta_i$ of the
associated abelian Borel ideal with sum $\mu$ [Kos],
\[
 J_{\beta_5,-5}J_{\beta_4,-4}J_{\beta_3,-3}
 J_{\beta_2,-2}J_{\beta_1,-1}|0\rangle\ \propto\ e^\mu
\]
\section{The fundamental representation and its index}\label{sec:fund}

Choose $\Fund$ with highest weight $\Lambda=\omega_1$ for $A_1,A_2,G_2,D_4,E_6$,
$\omega_4$ for $F_4$, and $\omega_7$ for $E_7$. At each of these seven members,
the $N$ non-vacuum level-one highest weights form one orbit under diagram
automorphisms. Each satisfies $\langle\Lambda,\theta^\vee\rangle=1$, where
$\theta^\vee=2\theta/(\theta,\theta)$ is the coroot of the highest root.
Their unflavoured characters coincide. The two indicial roots of the level-one
equation [MMS] give $h_\Fund=c/12+1/6$, hence the rational Casimir
$C_2(\Fund)=2(H+1)h_\Fund$ in \eqref{eq:chF}. Writing
$D^2=D_2D_0$ with $D_w=q\partial_q-wE_2/12$ and $q=e^{2\pi i\tau}$,
the vacuum and fundamental characters obey
\begin{equation}\label{eq:mmseq}
\begin{aligned}
\Bigl(D^2-\tfrac{(5H-6)(7H+6)}{144(H+6)^2}E_4\Bigr)\chi&=0,\\[2pt]
\chi_0&=q^{-\frac{5H-6}{12(H+6)}}\Bigl(1+\sum_{n\ge1}a_nq^n\Bigr),\\
\chi_\Fund&=(\dim\Fund)\,q^{\frac{7H+6}{12(H+6)}}\Bigl(1+\sum_{n\ge1}b_nq^n\Bigr),
\end{aligned}
\end{equation}
where $a_n,b_n$ are rational in $\l$ away from the respective resonances
[MMS, MMS2, MMS3, Na, KZ, CM]. Modular covariance of the reduced character vector with metric
$\operatorname{diag}(1,N)$ fixes the combination $N(\dim\Fund)^2$
through Naculich's formula [Na], quoted in [LS, eq.~(2.24)],
\be  N\,(\dim\Fund)^2 \;=\; 2^{16h_\Fund}\bigl(4\sin^2\pi h_\Fund-1\bigr)
   \left[\frac{\Gamma(1-2h_\Fund)\,\Gamma(\tfrac12+3h_\Fund)}
   {\Gamma(1+2h_\Fund)\,\Gamma(\tfrac12-h_\Fund)}\right]^2 ,
   \qquad h_\Fund=\frac{H}{H+6},
\label{eq:LS}
\ee

Here the $D_4$ value is obtained by taking the limit at $h_\Fund=1/2$
as in Section~\ref{sec:level1}. At $E_8$ the vanishing of
$N(\dim\Fund)^2$ reflects the single integrable sector of $(E_8)_1$.
For a dual pair the grade-one coefficient of the $E_8$ character
identity (Section~\ref{sec:e8}) gives
\be N\dim\Fund\dim\tilde\Fund=248-\dim\fg-\dim\tilde\fg=12(1+5\l)(1+5\l^{-1}).
\label{eq:pairdim}\ee

\subsection{Labels for the fermionic multiplets}\label{sec:fundlabels}

Starting from $\Fund=V(\Lambda)$, we tensor repeatedly with the adjoint.
For a resulting fermionic piece $f$ we use the label $F_{a,b}$ when
\[
 C_2(f)-C_2(\Fund)=a\mathfrak n+b,\qquad
 \mathfrak n=\frac{\hv}{6},\quad a\in 2\ZZ,\quad b\in\ZZ .
\]
The subscripts are the slope and intercept across the series. For example, by \eqref{eq:FgF},
\[
 \begin{array}{rclclcl}
 \Fund\otimes\fg&=&\Fund&+&F_{8,0}&+&F_{12,2}\\
 G_2:\quad\mathbf7\otimes\mathbf{14}&=&\mathbf7&+&\mathbf{27}&+&\mathbf{64}\\
 E_7:\quad\mathbf{56}\otimes\mathbf{133}&=&\mathbf{56}&+&\mathbf{912}&+&\mathbf{6480}.
 \end{array}
\]
At $G_2$, $\mathfrak n=2/3$ and $C_2(\mathbf7)=4$. Subtracting $4$
from $C_2(\mathbf{27})=28/3$ and $C_2(\mathbf{64})=14$ gives
$8\mathfrak n$ and $12\mathfrak n+2$, respectively.

A prime distinguishes the second piece on a repeated line. For instance,
$F_{36,0}$ and $F'_{36,0}$ have different quantum dimensions. The four
repeated lines are $(32,0),(36,0),(40,8),(44,12)$
(Tables~\ref{tab:deg4}--\ref{tab:deg4v}). The prime denotes
neither a diagram automorphism nor the reflection of Section~\ref{sec:invol}.

For a signed sum $f$, we write $f/\Fund=\dim f/\dim\Fund$ in dimension
formulas. At formal parameters we continue the dimension data.

The first tensor degree in Table~\ref{tab:values} counts adjoint factors.
The $\theta$-level $n=\langle\mu,\theta^\vee\rangle$ is the least affine
level admitting $\mu$. Thus $F_{12,-12}$ first occurs in degree three
but gives the trivial, vector and adjoint representations at $G_2,D_4,F_4$,
of levels $0,1,2$, respectively.

\subsection{The index}\label{sec:index}

In an orthonormal basis the index is defined by
$\tr_R(J^aJ^b)=2I(R)\delta^{ab}$. If the Casimir acts as a scalar on $R$,
then
\be I(R)=\frac{\dim R\;C_2(R)}{2\dim\fg},\qquad I(\fg)=6\mathfrak n,\quad I(\mathbf2\text{ of }A_1)=\tfrac12.
\label{eq:indexdef}\ee
In this normalization [LSW], $2I(R)\in\ZZ$ for finite-dimensional
representations. The index is additive under $\oplus$ and satisfies
$I(V\otimes W)=\dim V\,I(W)+\dim W\,I(V)$.

\begin{sproposition}\label{prop:index}
\emph{(i)} $C_2(\Fund)/\dim\fg=\mathfrak n/(5\mathfrak n-1)$, so that
\be \dim\Fund=\frac{2(5\mathfrak n-1)}{\mathfrak n}\,I_\Fund,\qquad
    I_\Fund=\tfrac12,\tfrac12,\ 1,1,\ 3,3,\ 6,6\quad\text{for }A_1,A_2,\ G_2,D_4,\ F_4,E_6,\ E_7,E_{7\frac12},
\label{eq:IF}
\ee

The additional values of $I_\Fund$ are $\tfrac12$ at $\LY$, $0$ at
$E_8$, and $66$ at $E_8'$. At the genuine Lee--Yang point $\LY'$,
\eqref{eq:IF} gives the formal value $I_\Fund=\tfrac1{22}$ by rational
continuation.
\emph{(ii)} For every dual pair with two nonzero fundamental characters,
$NI_\Fund\tilde I_\Fund=3$.
\emph{(iii)} Every fermionic piece has $I(f)=I_\Fund\,\iota(f)$ with a universal ratio
$\iota(f)=(f/\Fund)\,C_2(f)/C_2(\Fund)$, listed in Appendix~\ref{app:formulas},
eqs.~\eqref{eq:iota}--\eqref{eq:iota-rest}.
\end{sproposition}

The Lie pairs $(A_1,E_7),(A_2,E_6),(G_2,F_4),(D_4,D_4)$ sit in $E_8$.
The adjoint restricts as
\[
 \operatorname{ad}_{E_8}\big|_{\fg\oplus\tilde\fg}
  =(\fg,\mathbf1)\oplus(\mathbf1,\tilde\fg)
     \oplus\bigoplus_{j=1}^{N}(F_j,\widetilde F_j).
\]
The mixed summands for $(A_2,E_6)$ form a conjugate pair. For
$(D_4,D_4)$ they pair the three triality-related eight-dimensional
modules on the two sides.
For each inclusion $\phi$ of a simple factor the embedding index is
$j_\phi=(I(\mathfrak g)+N\dim\widetilde F\,I_F)/30=1$.
An ambient affine level $k$ thus restricts to level $k$.

\begin{stheorem}\label{thm:indexchar}
Let $\fg$ be simple, $k\ne-\hv$, and let
$\chi_M=q^{h_M-c/24}\sum_na_nq^n$ be the character of an ordinary
level-$k$ affine module with finite-dimensional graded pieces and the
Sugawara conformal vector. Let $I(M_n)$ be the index of its $\fg$-module
at grade $n$.
Then
\be \sum_n I(M_n)\,q^{n+h_M-\frac c{24}}&=&\frac kc\Bigl(q\partial_q+\frac c{24}E_2\Bigr)\chi_M,
\qquad\text{i.e.}\nn\\
I(M_n)&=&\frac kc\,(n+h_M)\,a_n-k\sum_{j=1}^n\sigma_1(j)\,a_{n-j}.
\label{eq:indexchar}
\ee

Here $k/c$ means $(k+\hv)/\dim\fg$, including at $k=c=0$.
\end{stheorem}

For a weight-zero character vector $\boldsymbol\chi$ of type $\rho$,
let $\boldsymbol J$ denote its vector of index series.
Equation~\eqref{eq:indexchar} identifies $\boldsymbol J-(k/24)E_2\boldsymbol\chi$
with the weight-two derivative $(k/c)q\partial_q\boldsymbol\chi$.
The $E_2$ term makes $\boldsymbol J$ quasimodular, with weight-two
completion $\widehat{\boldsymbol J}
=\boldsymbol J-k\boldsymbol\chi/(8\pi\operatorname{Im}\tau)$ of type $\rho$.

\section{Mixed tensor products and the level-one module}\label{sec:decomp}
\subsection{Casimir moments}\label{sec:method}

\begin{sproposition}\label{prop:sumrules}
Let $V\otimes W=\sum_kc_kZ_k$ in the representation ring of a simple Lie algebra.
Assume that all constituents of $V$ have the same Casimir $C_2(V)$,
and likewise for $W$ and for each $Z_k$. A signed piece uses the
eigenvalues of its underlying irreducibles. Then
\be \sum_k c_k\dim Z_k &=& \dim V\dim W,\nn\\
    \sum_k c_k\dim Z_k\,C_2(Z_k) &=& \dim V\dim W\,\bigl(C_2(V)+C_2(W)\bigr),\nn\\
    \sum_k c_k\dim Z_k\,C_2(Z_k)^2 &=& \dim V\dim W\Bigl[\bigl(C_2(V)+C_2(W)\bigr)^2
      +\frac{4\,C_2(V)C_2(W)}{\dim\fg}\Bigr],
\label{eq:moments}
\ee

In terms of the index these read
\be \sum_k c_k\dim Z_k &=& \dim V\dim W,\nn\\
    \sum_k c_k I(Z_k) &=& \dim V\,I(W)+\dim W\,I(V),\nn\\
    \sum_k c_k I(Z_k)\,C_2(Z_k) &=& \bigl(\dim V\,I(W)+\dim W\,I(V)\bigr)\bigl(C_2(V)+C_2(W)\bigr)\nn\\
    && +\,8\,I(V)I(W).
\label{eq:momentsI}
\ee

For inputs with several eigenvalues, apply the rules to the individual
Casimir eigenspaces and sum with their signed multiplicities.
For the $38$ complete universal products in the lists below, they also hold as
identities of rational functions of $\l$.
\end{sproposition}

When either symmetrized cubic trace vanishes the third Casimir moment is
\be \sum_kc_k\dim Z_k\,C_2(Z_k)^3=\dim V\dim W\Bigl[(C_V+C_W)^3
+\frac{12(C_V+C_W)C_VC_W}{\dim\fg}-\frac{24\mathfrak n C_VC_W}{\dim\fg}\Bigr],
\label{eq:moment3}\ee

In general its right-hand side has the additional term
$8\sum_{a,b,c}d_V^{abc}d_W^{abc}$, where
$d_V^{abc}=\tr_V J^{(a}J^bJ^{c)}$ and $C_V=C_2(V)$.

\subsection{Products in the finite representation ring}

\begin{sproposition}\label{prop:decomp}
At each of $A_1,A_2,G_2,D_4,F_4,E_6,E_7$, the fermionic pieces
of Table~\ref{tab:values} admit the explicit signed, possibly reducible, highest-weight
assignments in the accompanying weight data. With these assignments the following
decompositions hold in the representation ring.
\be \Fund\otimes\fg = \Fund+F_{8,0}+F_{12,2},\qquad F_{12,2}=V(\Lambda+\theta),\label{eq:FgF}\ee
\be \Fund\otimes Y_2 &=& F_{12,2}+F_{20,4}+F_{24,8},\nn\\
    \Fund\otimes Y_2^* &=& \Fund+F_{8,0}+F_{12,2}+F_{12,-4}+F_{18,0}+F_{20,0},\nn\\
    \Fund\otimes X_2 &=& F_{8,0}+F_{12,2}+F_{18,0}+F_{20,4}+F_{24,4},
\label{eq:deg2dec}
\ee
\be
 \Fund\cdot Y_3 &=& F_{24,8} + F_{32,12} + F_{36,18} ,\nn\\
 \Fund\cdot A &=& F_{12,2} + F_{18,0} + F_{20,0} + F_{20,4} + F_{24,0}\nn\\
    & & \quad{}+ F_{24,4} + F_{24,8} + F_{32,6} + F_{30,6} + F_{28,2} ,\nn\\
 \Fund\cdot X_3 &=& F_{18,0} + F_{20,4} + F_{24,4} + F_{28,2} + F_{30,6} + F_{32,8} + F_{36,6} + F_{28,0} ,\nn\\
 \Fund\cdot Y_3^* &=& \Fund + F_{8,0} + F_{12,2} + F_{12,-4} + F_{18,0}\nn\\
    & & \quad{}+ F_{12,-12} + F_{20,0} + F_{20,-6} + F_{24,-6} + F_{24,-4} ,\nn\\
 \Fund\cdot C &=& F_{20,4} + F_{24,4} + F_{24,8} + F_{32,12} + F_{30,6} + F_{32,8} + F_{36,12} ,\nn\\
 \Fund\cdot C^* &=& F_{8,0} + F_{12,2} + F_{12,-4} + 2\,F_{18,0} + F_{20,0} + F_{20,4} + F_{20,-6}\nn\\
    & & \quad{}+ F_{24,0} + F_{24,4} + F_{28,0} + F_{28,2} + F_{24,-4} + F_{30,0} .
\label{eq:deg3dec}
\ee
and the following five products with the adjoint
\be
 F_{8,0}\cdot \mathfrak g &=& \Fund + F_{8,0} + F_{12,2} + F_{12,-4} + F_{18,0} + F_{20,4} ,\nn\\
 F_{12,2}\cdot \mathfrak g &=& \Fund + F_{8,0} + 2\,F_{12,2} + F_{18,0} + F_{20,0} + F_{20,4} + F_{24,4} + F_{24,8} ,\nn\\
 F_{12,-4}\cdot \mathfrak g &=& F_{8,0} + F_{12,-4} + F_{18,0} + F_{12,-12} + F_{20,-6} + F_{24,0} ,\nn\\
 F_{18,0}\cdot \mathfrak g &=& F_{8,0} + F_{12,2} + F_{12,-4} + 2\,F_{18,0} + F_{20,0} + F_{20,4} + F_{20,-6}\nn\\
    & & \quad{}+ F_{24,0} + F_{24,4} + F_{28,0} + F_{28,2} + F_{30,6} + F_{24,-4} ,\nn\\
 F_{12,-12}\cdot \mathfrak g &=& F_{12,-4} + F_{12,-12} + F_{18,-16} + F_{8,-24} + F_{20,-6} + F_{24,-8} .
\label{eq:fig}
\ee

The Casimir line of each piece is $C_2(f)-C_2(\Fund)=a\mathfrak n+b$
(Table~\ref{tab:values}). The member assignments specify the highest weights
of its constituents and hence their $\theta$-levels (Table~\ref{tab:hw} and
\path{anc/weights.json}). Its dimension ratio $f/\Fund$ is a quotient of
products of linear factors in $\mathfrak n$ by \eqref{eq:deg1}, \eqref{eq:mod},
\eqref{eq:deg2} and \eqref{eq:deg3} in Appendix~\ref{app:formulas}.
The full list contains $19$ products
$f\otimes\fg$, with $f$ a fermionic universal piece, and $20$ products
$\Fund\otimes B$, with $B$ an adjoint-generated bosonic piece. Their common product
$\Fund\otimes\fg$ is counted once, giving $19+20-1=38$ distinct identities
at all seven members. Completeness refers to the decomposition of each listed
product; additional products through degree four remain outside this list.
At other parameters the dimension and moment statements are rational identities;
no fundamental representation of $E_8$ or generic tensor category is asserted.
\end{sproposition}

\noindent The four further products with the adjoint through degree three
are given below. Juxtaposition and $\otimes$ both denote tensor product.
The other nineteen complete identities are in
\S\ref{sec:deg4}, where they enter the winding equations.

{\small\allowdisplaybreaks\begin{align*}
F_{20,0}\otimes\fg&=F_{12,2}+F_{18,0}+2\,F_{20,0}+F_{24,4}+F_{24,-6}+F_{24,-4}+F_{28,2}+F_{30,0}\\[-1pt]
&\quad{}+F_{32,6}\\[2pt]
F_{20,4}\otimes\fg&=F_{8,0}+F_{12,2}+F_{18,0}+2\,F_{20,4}+F_{24,4}+F_{24,8}+F_{24,0}+F_{32,12}\\[-1pt]
&\quad{}+F_{28,2}+F_{30,6}+F_{32,8}\\[2pt]
F_{24,4}\otimes\fg&=F_{12,2}+F_{18,0}+F_{20,0}+F_{20,4}+2\,F_{24,4}+F_{24,8}+F_{28,2}+F_{30,0}\\[-1pt]
&\quad{}+F_{28,0}+F_{30,6}+F_{32,8}+F_{32,6}+F_{36,6}+F_{36,12}\\[2pt]
F_{24,8}\otimes\fg&=F_{12,2}+F_{20,4}+F_{24,4}+2\,F_{24,8}+F_{32,12}+F_{36,18}+F_{30,6}+F_{32,6}\\[-1pt]
&\quad{}+F_{36,12}.
\end{align*}}

\subsection{Grades and numerator coefficients}\label{sec:module}
At level $k$, set $\nu=\Lambda+\rho$, $\kappa=k+H$ and
$\mathcal W(\mu)=\det(w)\chi_{w(\mu+\rho)-\rho}$ with the singular
case understood as zero. In the Weyl--Kac formula [Kac, GL],
\begin{equation}\label{eq:affinegradeWK}
\begin{aligned}
 \sum_{m\ge0}\operatorname{ch}L_k(\Lambda)_m\,q^m
 &=P(q,z)\mathcal N_k(q,z),\\
 \mathcal N_k(q,z)&=\sum_{\gamma\in Q^\vee}
 q^{(\nu,\gamma)+\kappa(\gamma,\gamma)/2}
 \mathcal W(\Lambda+\kappa\gamma)(z),\\
 P(q,z)&=\prod_{\ell\ge1}(1-q^\ell)^{-\operatorname{rank}\fg}
 \prod_{\ell\ge1}\prod_{\alpha\in\Delta}(1-q^\ell e^\alpha)^{-1}.
\end{aligned}
\end{equation}
Here $Q^\vee$ is the coroot lattice and $\Delta$ the root system.
The notation $L(\Lambda)$ in the following statement means $L_1(\Lambda)$.

\begin{sproposition}\label{prop:grades}
At each of $A_1,A_2,G_2,D_4,F_4,E_6,E_7$, the level-one fundamental module has the
following decompositions in the finite representation ring through grade four:
\be
 L(\Lambda)_0 &=& \Fund ,\nn\\
 L(\Lambda)_1 &=& \Fund + F_{8,0} ,\nn\\
 L(\Lambda)_2 &=& 2\,\Fund + F_{8,0} + F_{12,2} + F_{12,-4} ,\nn\\
 L(\Lambda)_3 &=& 3\,\Fund + 3\,F_{8,0} + 2\,F_{12,2} + F_{12,-4} + F_{18,0} + F_{12,-12} ,\nn\\
 L(\Lambda)_4 &=& 6\,\Fund + 5\,F_{8,0} + 4\,F_{12,2} + 3\,F_{12,-4} + 2\,F_{18,0}\nn\\
    & & \quad{}+ F_{12,-12} + F_{20,0} + F_{20,4} + F_{8,-24} + F_{20,-6} .
\label{eq:grades}
\ee

Their dimensions also agree, as rational functions of $\l$, with the coefficients
through $q^4$ of the second Frobenius solution of \eqref{eq:mmseq}.
With $r(X)=\dim X/\dim\Fund$ the first two coefficients are
\[
 b_1=1+r(F_{8,0}),\qquad b_2=2+r(F_{8,0})+r(F_{12,2})+r(F_{12,-4}).
\]
In particular $b_1=2(7-\l)(4+\l)/((1-\l)(2-\l))$,
$b_2=(7-\l)(2\l^3+3\l^2+13\l+282)/((1-\l)^2(2-\l)(3-2\l))$.
\end{sproposition}

\section{Highest-weight shifts and character coefficients}\label{sec:ktheta}
\subsection{Highest-root shifts}
Write $(a)_k=\prod_{j=0}^{k-1}(a+j)$. The Cartan-power formula
of Landsberg and Manivel [LM3] and the corresponding identity
for the multiset $X_0=\{(\rho,\alpha):\alpha>0,\ (\theta,\alpha)=1\}$
at the eight ordinary members are
\be \dim V(k\theta)=\frac{6\mathfrak n-1+2k}{6\mathfrak n-1}\;\frac{(6\mathfrak n-1)_k\,(4\mathfrak n)_k\,(5\mathfrak n-1)_k}{k!\,(2\mathfrak n)_k\,(\mathfrak n+1)_k}
\label{eq:LM}
\ee
\begin{equation}\label{eq:LMheightrec}
(z-1)\sum_{x\in X_0}z^x
=z^{6\mathfrak n-1}+z^{4\mathfrak n}+z^{5\mathfrak n-1}-z-z^{2\mathfrak n}-z^{\mathfrak n+1}.
\end{equation}

\begin{sremark}\label{rem:principalstrings}
At $D_4,E_6,E_7,E_8$ the principal $\mathfrak{sl}_2$ of the
centralizer of the highest-root $\mathfrak{sl}_2$ acts on $\fg_1$ with
summand dimensions $6\mathfrak n-2,4\mathfrak n-2,2\mathfrak n$.
Their height intervals have common midpoint $(6\mathfrak n-1)/2$.
At $G_2,F_4$ the signed endpoint identity includes fractional heights.
\end{sremark}

\begin{sproposition}\label{prop:intervals}
Let $\fg=A_1,A_2,G_2,D_4,F_4,E_6$, or $E_7$, put $\mathfrak n=\hv/6$, and let
$X_\Fund=\{(\Lambda+\rho,\alpha):\alpha>0,\ (\theta,\alpha)=1\}$ be a multiset.
Then $(\Lambda+\rho,\theta)=6\mathfrak n$ and
\begin{equation}\label{eq:Fint}
\begin{split}
(z-1)\sum_{x\in X_\Fund}z^x
={}&z^{6\mathfrak n}+z^{5\mathfrak n}+z^{4\mathfrak n}+z^{3\mathfrak n}\\
&-z-z^{\mathfrak n+1}-z^{2\mathfrak n+1}-z^{3\mathfrak n+1}.
\end{split}
\end{equation}
as an identity in $z^{1/6}$.  The multisets are given in Table~\ref{tab:Fheights}.
\end{sproposition}

\begin{table}[!htbp]
\caption{Normalized heights $X_\Fund$.  Here $[a,b]$ is a unit-step interval,
$\sqcup$ denotes multiset union, and a displayed subtraction removes one occurrence.}
\label{tab:Fheights}
\begin{center}\small
\begin{tabular}{c l}\toprule
$\fg$ & $X_\Fund$\\\midrule
$A_1$ & $\varnothing$\\
$A_2$ & $\{1,2\}$\\
$G_2$ & $\{1,5/3,7/3,3\}$\\
$D_4$ & $[1,5]\sqcup[2,4]$\\
$F_4$ & $[1,8]\sqcup\{5/2,7/2,11/2,13/2\}\sqcup\{4,5\}$\\
$E_6$ & $[1,11]\sqcup[3,9]\sqcup[5,7]\setminus\{6\}$\\
$E_7$ & $[1,17]\sqcup[4,14]\sqcup[7,11]\setminus\{9\}$\\\bottomrule
\end{tabular}
\end{center}
\end{table}

\begin{stheorem}\label{thm:Fktheta}
For each of the seven members with a fundamental representation and every integer $k\ge0$,
put $\mathfrak n=\hv/6=-1/\l$. Then
\be \boxed{\;\begin{aligned}\frac{\dim V(\Lambda+k\theta)}{\dim\Fund}
   &=\frac{(6\mathfrak n)_k\,(4\mathfrak n)_k\,(5\mathfrak n)_k}{k!\,(2\mathfrak n+1)_k\,(\mathfrak n+1)_k}\\
   &=\prod_{j=1}^{k}\frac{(6\mathfrak n+j-1)(5\mathfrak n+j-1)(4\mathfrak n+j-1)}{j\,(\mathfrak n+j)(2\mathfrak n+j)}\end{aligned}\;}
\label{eq:Fktheta}
\ee
with $C_2(\Lambda+k\theta)-C_2(\Fund)=2k(6\mathfrak n+k)$.  More generally, put
$\kappa_\mu=(\mu+\rho,\theta)$ for a seed $\mu$. If its normalized
heights $X_\mu$ satisfy the factor recurrence
$\prod_{x\in X_\mu}(u+x+1)/(u+x)=\prod_i(u+p_i)/\prod_j(u+q_j)$, then
\be \frac{\dim V(\mu+k\theta)}{\dim V(\mu)}=\frac{\kappa_\mu+2k}{\kappa_\mu}\;\frac{\prod_i(p_i)_k}{\prod_j(q_j)_k}
\label{eq:kthetagen}\ee
Table~\ref{tab:ktheta}
records the parameter lists certified in Proposition~\ref{prop:seedheights};
for $F_{8,0}$ and $F_{18,0}$ wherever nonzero, writing
$R^{\langle k\rangle}$ for the shift of every highest weight of $R$
by $k\theta$, we obtain
\be
 \frac{\dim F_{8,0}^{\langle k\rangle}}{\dim F_{8,0}} &=& \frac{6\mathfrak n+1+2k}{6\mathfrak n+1}\;\frac{(4\mathfrak n)_k(5\mathfrak n)_k(6\mathfrak n+1)_k}{(1)_k(\mathfrak n+2)_k(2\mathfrak n+2)_k},\nn\\
 \frac{\dim F_{18,0}^{\langle k\rangle}}{\dim F_{18,0}} &=& \frac{6\mathfrak n+2+2k}{6\mathfrak n+2}\;\frac{(3\mathfrak n)_k(4\mathfrak n+2)_k(5\mathfrak n)_k(6\mathfrak n+2)_k}{(1)_k(\mathfrak n+3)_k(2\mathfrak n+1)_k(3\mathfrak n+3)_k}\,.
\label{eq:kthetafam}
\ee

\end{stheorem}

\begin{table}[!htbp]
\caption{Parameters for the $\mu+k\theta$ ratio \eqref{eq:kthetagen}, with
$\mathfrak n=\hv/6$.  The ratio applies to the nonzero seeds specified in
Table~\ref{tab:kthetaseeds}, constituent by constituent; zero seeds are excluded.}
\begin{center}\small
\begin{tabular}{|c|c|p{5.2cm}|p{5.2cm}|}\hline
 $\mu$ & $\kappa_\mu$ & numerator parameters $p_i$ & denominator parameters $q_j$ \\ \hline
$\Fund$ & $6\mathfrak n$ & $3\mathfrak n,\;4\mathfrak n,\;5\mathfrak n,\;6\mathfrak n$ & $1,\;\mathfrak n+1,\;2\mathfrak n+1,\;3\mathfrak n+1$ \\
$F_{8,0}$ & $6\mathfrak n+1$ & $4\mathfrak n,\;5\mathfrak n,\;6\mathfrak n+1$ & $1,\;\mathfrak n+2,\;2\mathfrak n+2$ \\
$F_{18,0}$ & $6\mathfrak n+2$ & $3\mathfrak n,\;4\mathfrak n+2,\;5\mathfrak n,\;6\mathfrak n+2$ & $1,\;\mathfrak n+3,\;2\mathfrak n+1,\;3\mathfrak n+3$ \\
$\fg$ & $6\mathfrak n+1$ & $4\mathfrak n+1,\;5\mathfrak n,\;6\mathfrak n$ & $2,\;\mathfrak n+2,\;2\mathfrak n+1$ \\
$X_2$ & $6\mathfrak n+2$ & $2,\;2\mathfrak n+2,\;3\mathfrak n+1,\;4\mathfrak n,\;4\mathfrak n+2,\;5\mathfrak n+1,\;6\mathfrak n,\;6\mathfrak n+2$ & $1,\;3,\;\mathfrak n+2,\;2\mathfrak n+1,\;2\mathfrak n+3,\;3\mathfrak n+2,\;4\mathfrak n+1,\;6\mathfrak n+1$ \\
$Y_2^*$ & $6\mathfrak n+1$ & $\mathfrak n+2,\;2\mathfrak n+2,\;4\mathfrak n-1,\;4\mathfrak n+1,\;5\mathfrak n-1,\;5\mathfrak n+1,\;6\mathfrak n+1$ & $1,\;\mathfrak n+1,\;\mathfrak n+3,\;2\mathfrak n+1,\;2\mathfrak n+3,\;4\mathfrak n,\;5\mathfrak n$ \\
$A$ & $6\mathfrak n+3$ & $\mathfrak n+3,\;2\mathfrak n+3,\;4\mathfrak n,\;4\mathfrak n+2,\;5\mathfrak n,\;5\mathfrak n+2,\;6\mathfrak n+2$ & $2,\;\mathfrak n+2,\;\mathfrak n+4,\;2\mathfrak n+2,\;2\mathfrak n+4,\;4\mathfrak n+1,\;5\mathfrak n+1$ \\
$C$ & $6\mathfrak n+4$ & $3,\;2\mathfrak n+3,\;3\mathfrak n+2,\;4\mathfrak n+1,\;4\mathfrak n+3,\;5\mathfrak n+2,\;6\mathfrak n+1,\;6\mathfrak n+3$ & $2,\;4,\;\mathfrak n+3,\;2\mathfrak n+2,\;2\mathfrak n+4,\;3\mathfrak n+3,\;4\mathfrak n+2,\;6\mathfrak n+2$ \\
\hline
\end{tabular}
\end{center}
\label{tab:ktheta}
\end{table}

To specify the member interpretation, write
$R^{\langle k\rangle}=\sum_\mu m_\mu V(\mu+k\theta)$ for a signed sum
$R=\sum_\mu m_\mu V(\mu)$ of dominant-weight representations. The shift acts on each summand separately.
Table~\ref{tab:kthetaseeds} gives the four independent additional seeds.
The fundamental is the one fixed in Table~\ref{tab:hw}; at $A_2$ we choose
$\Lambda=\omega_1$, so $F_{8,0}=V(2\omega_2)$.

\begin{table}[!htbp]
\caption{Seed representations for Table~\ref{tab:ktheta}, in Bourbaki labelling:
$[a_1\cdots a_r]=V(\sum_i a_i\omega_i)$.  The entry $0$ is the zero virtual
representation; a dash means that no fundamental-sector seed is asserted.
The remaining seeds are $\fg=V(\theta)$, $A=(Y_2^*)^{\langle1\rangle}$ and
$C=X_2^{\langle1\rangle}$, where $R^{\langle k\rangle}$ shifts each highest weight by $k\theta$.}
\label{tab:kthetaseeds}
\begin{center}\small
\begin{tabular}{c c c c c}\toprule
Member & $F_{8,0}$ & $F_{18,0}$ & $X_2$ & $Y_2^*$\\\midrule
$A_1$ & $0$ & $-[3]$ & $0$ & $0$ \\
$A_2$ & $[02]$ & $0$ & $[30]\oplus[03]$ & $[11]$ \\
$G_2$ & $[20]$ & $[30]$ & $[30]$ & $[20]$ \\
$D_4$ & $[0011]$ & $[1020]\oplus[1002]$ & $[1011]$ & $[2000]\oplus[0020]\oplus[0002]$ \\
$F_4$ & $[0010]$ & $[0011]$ & $[0100]$ & $[0002]$ \\
$E_6$ & $[000010]$ & $[001001]$ & $[000100]$ & $[100001]$ \\
$E_7$ & $[0100000]$ & $[0000100]$ & $[0010000]$ & $[0000010]$ \\
$E_8$ & $\text{--}$ & $\text{--}$ & $[00000010]$ & $[10000000]$ \\
\bottomrule
\end{tabular}
\end{center}
\end{table}

\begin{sproposition}\label{prop:seedheights}
For $\Fund,F_{8,0},F_{18,0}$ at the seven members through $E_7$, and for
$\fg,X_2,Y_2^*,A,C$ at all eight members, every nonzero constituent
$V(\mu)$ in the specified seed has the same $\kappa_\mu$ and signed endpoint
identity
\begin{equation}\label{eq:seedheightrec}
 (z-1)\sum_{\substack{\alpha>0\\(\theta,\alpha)=1}}
 z^{(\mu+\rho,\alpha)}=\sum_i z^{p_i}-\sum_j z^{q_j},
\end{equation}
with the parameters in Table~\ref{tab:ktheta}.  Formula~\eqref{eq:kthetagen}
holds for each constituent at every integer $k\ge0$.  It also holds for
the ratio $\dim R^{\langle k\rangle}/\dim R$ of every nonzero listed seed.  Moreover,
$C_2(\mu+k\theta)-C_2(\mu)=2k(\kappa_\mu+k)$.
\end{sproposition}

\subsection{The affine numerator}

For the affine interpretation, let $\nu$ be dominant integral and
$K\in\mathbb Z_{\ge0}$ with $\ell_\nu=\langle\nu,\theta^\vee\rangle\le K$.
The affine simple root is $\alpha_0=\delta-\theta$, with
$f_0=e_\theta\otimes t^{-1}$.  The integrability relation [Kac, Chapter~12]
in the module induced from $V(\nu)$ is generated by
\begin{equation}\label{eq:firstaffinenull}
 f_0^{\,m}v_\nu,\qquad m=K-\ell_\nu+1,
 \qquad\text{of finite highest weight }\nu+m\theta\text{ and grade }m.
\end{equation}

Let $b_m^{(k)}=\dim L_k(\Lambda)_m/\dim F$,
$p_m(D)=[q^m]\prod_{\ell\ge1}(1-q^\ell)^{-D}$ and $D=\dim\fg$.
For the seven members $b_m^{(k)}=p_m(D)$ at $0\le m<k$, and
\begin{equation}\label{eq:firstnull-intro}
 b_k^{(k)}=p_k(D)-\frac{\dim V(\Lambda+k\theta)}{\dim\Fund}
 =p_k(D)-\frac{(6\mathfrak n)_k(4\mathfrak n)_k(5\mathfrak n)_k}
 {k!\,(2\mathfrak n+1)_k(\mathfrak n+1)_k},
\end{equation}

\begin{sproposition}\label{prop:nullrelations}
Let $\Fund=V(\Lambda)$ be as in Section~\ref{sec:fund}, let $k\ge1$ be an
integer, and let $M$ be the level-$k$ affine module induced from $\Fund$.
Put $W=\Lambda+k\theta$ and $U_k=V(W)\subset M_k$. The relations at grade
$k+1$ form the kernel $R_k$ of
\[
 \Phi_k:\fg\otimes U_k\longrightarrow M_{k+1},\qquad
 x\otimes w\longmapsto J^x_{-1}w .
\]
At $A_1$ we have $R_k=0$. At $A_2,G_2,D_4,F_4,E_6,E_7$ let $\beta$ be
the unique simple root with $(\theta,\beta)=1$ and $(\Lambda,\beta)=0$.
Then
\begin{equation}\label{eq:nullrelations}
 R_k\simeq V\bigl(\Lambda+(k+1)\theta-\beta\bigr)
       =(F_{24,4})^{\langle k-1\rangle}.
\end{equation}
For all seven members, with $\mathfrak n=\hv/6$ and $D=\dim\fg$, we have
\begin{equation}\label{eq:nullratio}
 \xi_k=\frac{\dim R_k}{\dim U_k}
 =\frac{(3\mathfrak n-1)(4\mathfrak n-1)}{\mathfrak n}
 \frac{k(k+5\mathfrak n)(k+6\mathfrak n+1)}
 {(k+1)(k+2\mathfrak n+1)(k+3\mathfrak n+1)}
 \frac{2k+6\mathfrak n+1}{2k+6\mathfrak n}.
\end{equation}
The next normalized fundamental character coefficient after
\eqref{eq:firstnull-intro} is
\begin{equation}\label{eq:secondnullcoeff}
 \boxed{\displaystyle
 b_{k+1}^{(k)}=p_{k+1}(D)-
 \frac{(6\mathfrak n)_k(5\mathfrak n)_k(4\mathfrak n)_k}
 {k!\,(\mathfrak n+1)_k(2\mathfrak n+1)_k}\,(D-\xi_k).}
\end{equation}
\end{sproposition}

Let $\mathcal N_k$ be the sum over translations in
\eqref{eq:affinegradeWK} with $\kappa=H+k$, where $H=\hv$. In the
finite representation ring write
\begin{equation}\label{eq:fundnumerator}
 \mathcal N_k=\Fund+\sum_{m\ge k}(-1)^{m-k+1}\mathcal F_m^{(k)}q^m .
\end{equation}
Here $\mathcal F_m^{(k)}$ records the role of a finite piece in the
character. The subscript $m$ is its grade in the numerator and the
superscript $k$ is the level of the module with ground multiplet $\Fund$.
With the displayed signs, $\mathcal F_k^{(k)}=U_k$ is the first null
multiplet and $\mathcal F_{k+1}^{(k)}=R_k$ records the relations among
its descendants. For example,
\[
 \mathcal N_1=\Fund-q F_{12,2}+q^2 F_{24,4}+O(q^3)
 \quad\xrightarrow{\ G_2\ }\quad
 \mathbf7-q\,\mathbf{64}+q^2\,\mathbf{182}+O(q^3).
\]
Thus $\mathcal F_1^{(1)}=F_{12,2}$ and $\mathcal F_2^{(1)}=F_{24,4}$.
The surviving grade-two states at level one form $L(\Lambda)_2$ in
\eqref{eq:grades}. Later numerator entries can be virtual.

\begin{sproposition}\label{prop:fundnumerator}
At the seven ordinary members of Proposition~\ref{prop:nullrelations},
for every integer $k\ge1$ and $0\le j\le3$,
\begin{equation}\label{eq:numeratorshift}
 \mathcal F_{k+j}^{(k)}
   =\bigl(\mathcal F_{j+1}^{(1)}\bigr)^{\langle k-1\rangle},
 \qquad C_2-C_2(\Fund)=2(k+j)(H+k)
\end{equation}
on each surviving constituent. Its $\theta$-level is $2k+j+1$.
The shift $\langle k-1\rangle$ replaces each term $c_\mu V(\mu)$ by
$c_\mu V(\mu+(k-1)\theta)$, with the same signed multiplicity $c_\mu$.
For example, at $G_2$ take $j=0$ and $k=2$. Adding one $\theta$ takes
the level-one first null multiplet $V(\Lambda+\theta)$ of dimension $64$
to the level-two first null multiplet $V(\Lambda+2\theta)$ of dimension $286$.

For $1\le k\le m\le4$, setting $m=k+j$ gives
$2m(H+k)=12m\mathfrak n+2mk$. The signed characters in the numerator
then have the following tensor labels.
\[
 \mathcal F_m^{(k)}=F_{12m,2mk},\qquad
 \begin{array}{c|cccc}
 m\backslash k&1&2&3&4\\ \hline
 1&F_{12,2}\\
 2&F_{24,4}&F_{24,8}\\
 3&F_{36,6}&F_{36,12}&F_{36,18}\\
 4&F_{48,8}&F_{48,16}&F_{48,24}&F_{48,32}
 \end{array}
\]
Here $F_{48,8}$ denotes the signed piece $\mathcal F_4^{(1)}$ at the
seven members. Corollary~\ref{cor:shared-quartic-remainder}
recovers it independently from the tensor products.
Put $W(k)=\dim U_k/\dim\Fund$ as in \eqref{eq:Fktheta}, $p_i=p_i(D)$,
$\nu=\Lambda+\rho$ and $\mathfrak n=H/6$. Define
\begin{align}
 \zeta_k&=2(3\mathfrak n-2)
 \frac{(k+1)(k+4\mathfrak n)(k+5\mathfrak n+1)(k+6\mathfrak n+2)}
 {(k+2)(k+2\mathfrak n)(k+3\mathfrak n+2)(k+4\mathfrak n+2)}
 \frac{2k+6\mathfrak n+2}{2k+6\mathfrak n+1},\label{eq:thirdmult}\\
 t_k&=\frac{\dim\mathcal F_{k+3}^{(k)}}{\dim\Fund}
 =\sum_{\substack{r\ \mathrm{long\ root}\\(\nu,r)=H-3}}
 \prod_{\alpha>0}\left(1-\frac{(H+k)(r,\alpha)}{(\nu,\alpha)}\right).
 \label{eq:fourthroot}
\end{align}
Then $\dim\mathcal F_{k+2}^{(k)}=\zeta_k\dim R_k$. With $\xi_k$ as in
\eqref{eq:nullratio}, the normalized coefficients are
\begin{equation}\label{eq:twocorrections}
 \boxed{\begin{aligned}
 b_{k+2}^{(k)}&=p_{k+2}-W(k)\bigl[p_2-\xi_k(D-\zeta_k)\bigr],\\
 b_{k+3}^{(k)}&=p_{k+3}-W(k)\bigl[p_3-\xi_k(p_2-D\zeta_k)\bigr]+t_k .
 \end{aligned}}
\end{equation}
Here $p_2=D(D+3)/2$ and $p_3=D(D+1)(D+8)/6$.
\end{sproposition}

Here \eqref{eq:numeratorshift} covers the offsets needed for the first
four corrections. In the \hyperref[main:thm:range]{main theorem} the
comparison starts at any level $k$. It holds up to $j=J_k-1$ for
every higher level, with $J_k=J_1+(k-1)(d_*-1)$. The long-root
formula for the character coefficients
(\hyperref[main:cor:counts]{Corollary~\ref*{main:cor:counts} of the main paper})
has the same range. We now evaluate the term that first lies outside it.

\subsection{The \texorpdfstring{$Y_2^*$}{second} direction}
In Table~\ref{tab:ktheta}, $Y_2^*$ was a seed for shifts by $\theta$.
We can instead shift by its own highest weight $\eta$.
For instance, at $D_4$ the traceless symmetric tensors of ranks $2t$
and $2t+1$ have highest weights $t\eta$ and $\Lambda+t\eta$,
respectively. We use the following weights in Bourbaki numbering.
\[
\begin{array}{c|cccc}
 & D_4 & F_4 & E_6 & E_7\\ \hline
 \Lambda &\omega_1&\omega_4&\omega_1&\omega_7\\
 \eta &2\omega_1&2\omega_4&\omega_1+\omega_6&\omega_6
\end{array}
\]
At $D_4$ the choice of $\Fund$ selects one triality partner.
For $j=0,1$ let $W_j^\eta(t)$ denote
$\dim V(j\Lambda+t\eta)/\dim V(j\Lambda)$ and $W_{j,q}^\eta(t)$ its
quantum analogue. Put
\[
 \begin{gathered}
 L=2\mathfrak n-2,\qquad c_j=4\mathfrak n-3+j,\qquad
 u_j=5\mathfrak n-2+j,\\
 \sum_{a\in A_j} z^a
 =z(1+z^{\mathfrak n-2+j})(1+z^{\mathfrak n})(1+z^{\mathfrak n+1}),
 \end{gathered}
\]
where $A_j$ lists eight starting heights with multiplicities.
Since $(\eta,\eta)=4$ and $(\rho+j\Lambda,\eta)=2u_j$, the Casimir
shift is $C_2(j\Lambda+t\eta)-C_2(j\Lambda)=4t(t+u_j)$.

\begin{sproposition}\label{prop:ystar}
At the four members above, for every integer $t\ge0$,
\begin{align}
 W_j^\eta(t)&=
 \prod_{a\in A_j}\frac{(a+t)_L}{(a)_L}\,
 \frac{(c_j+2t)_{2\mathfrak n+3}}{(c_j)_{2\mathfrak n+3}}\,
 \frac{u_j+2t}{u_j},\label{eq:ystarclass}\\
 W_{j,q}^\eta(t)&=
 \prod_{a\in A_j}\frac{[a+L]_t}{[a]_t}\,
 \frac{[6\mathfrak n+j]_{2t}}{[c_j]_{2t}}\,
 \frac{[u_j+2t]}{[u_j]} .\label{eq:ystarquant}
\end{align}
Here $q$ is generic and $[x]_t=\prod_{i=0}^{t-1}[x+i]$ in the
convention of \eqref{eq:pair}. At $L=0$ omit the product over $A_j$
in both formulas. The fundamental ratio simplifies to
\begin{equation}\label{eq:ystarnine}
 \begin{aligned}
 W_1^\eta(t)&=\prod_{b\in B}\frac{(5\mathfrak n-b)_t}{(b)_t},\\
 B&=\{1,\mathfrak n,\mathfrak n+1,\mathfrak n+2,
 2\mathfrak n-\tfrac12,2\mathfrak n,2\mathfrak n+1,
 2\mathfrak n+2,\tfrac{5\mathfrak n-1}{2}\}.
 \end{aligned}
\end{equation}
\end{sproposition}

\begin{scorollary}\label{cor:ystaraffine}
At each of the four members, the first term of \eqref{eq:affinegradeWK}
from a translation of squared norm greater than two comes from
$\gamma=-\eta$. At level $k\ge1$ it occurs at grade
$m_*=2k+2\mathfrak n+2$. With $t_*=k+\mathfrak n+1$ its contribution
to $[q^{m_*}]\mathcal N_k$ is
\begin{equation}\label{eq:ystaraffine}
 (-1)^{18\mathfrak n-12} V(\Lambda+t_*\eta).
\end{equation}
Its contribution to $\mathcal F_{m_*}^{(k)}$ in \eqref{eq:fundnumerator}
therefore has sign $(-1)^{k+1}$.
\end{scorollary}

Set $p_i(D)=0$ for $i<0$. After multiplication by the oscillator
series, the contribution of this translation to $b_m^{(k)}$ is
\begin{equation}\label{eq:ystarcorr}
 (-1)^{18\mathfrak n-12} W_1^\eta(t_*)\,p_{m-m_*}(D).
\end{equation}
The sign is negative only at $F_4$. There $t_*=k+5/2$ is
half-integral, but $\Lambda+t_*\eta=(2k+6)\omega_4$ is integral,
so the Weyl polynomial \eqref{eq:ystarclass} still applies. At $D_4$ the level-one term is
$V(7\omega_1)$ of dimension $2640$ at grade six. Its level-two
successor $V(9\omega_1)$ enters at grade eight. The grade increases
by two per level, whereas the root contributions in
\eqref{eq:numeratorshift} advance by one.

\subsection{Mixed shifts}
The two directions are related by a second long root.
For $D_4,F_4,E_6,E_7$, in that order, $\beta=\eta-\theta$ has
simple-root coordinates
\[
 (1,0,0,0),\quad (0,1,2,2),\quad (1,0,1,1,1,1),\quad
 (0,1,1,2,2,2,1).
\]
These are positive roots with $(\beta,\beta)=2$ and
$(\theta,\beta)=0$. Thus
$\mu_{s,t}=\Lambda+s\theta+t\eta=\Lambda+(s+t)\theta+t\beta$.
Reflection in $\beta$ determines how the two height lists overlap.

Put $a=4\mathfrak n-2$, $p=\mathfrak n+1$, $L=2\mathfrak n-2$ and
$S=\{1,\mathfrak n,\mathfrak n+1,2\mathfrak n\}$ with multiplicities.
In the notation of \eqref{eq:ystarquant} define
\[
 \mathcal U_c(r)=\frac{[c+2\mathfrak n+2]_r}{[c+1]_r}
                 \frac{[c+p+r]}{[c+p]},\qquad
 \mathcal V_c(r)=\prod_{b\in S}\frac{[c+b+L]_r}{[c+b]_r}.
\]

\begin{sproposition}\label{prop:jointshifts}
At these four members, for all integers $s,t\ge0$ and generic $q$,
\begin{equation}\label{eq:jointshifts}
 \frac{\dim_q V(\mu_{s,t})}{\dim_q\Fund}
 =\frac{[6\mathfrak n+2s+2t][a+2t]}{[6\mathfrak n][a]}\,
 \mathcal U_0(s)\mathcal U_a(s+2t)\mathcal V_0(t)\mathcal V_p(s+t).
\end{equation}
The classical formula is the same product with $[x]=x$ and
$[x]_r=(x)_r$. The Casimir shift is
\[
 C_2(\mu_{s,t})-C_2(\Fund)
 =2s(6\mathfrak n+s)+4t(5\mathfrak n-1+t)+4st .
\]
\end{sproposition}

\section{Quantum dimensions and winding traces}\label{sec:quantum}
\subsection{Quantum integers}
Here $q$ denotes the generic quantum parameter called $v$ in
the main paper. We write $d_X=\dim_q X$ and $r_X=d_X/d_F$.

Treat $Q,q$ as independent deformation variables, with
$Q=q^{\mathfrak n}$ at a member. A pair $[r,s]$ denotes the quantum integer
\be [r\mathfrak n+s]=\frac{Q^{r}q^{s}-Q^{-r}q^{-s}}{q-q^{-1}},\qquad Q=q^{\mathfrak n}\ \text{on a member}.
\label{eq:pair}\ee
In the variables of [MST], $Q^{-1}=v$ and $q=w$.  On a member the quantum Weyl formula
\be \dim_qV(\mu)=\prod_{\alpha>0}\frac{[(\mu+\rho,\alpha)]}{[(\rho,\alpha)]}
\label{eq:qweyl}\ee
(with $\theta^2=2$) uses pairings with short roots in $\frac12\mathbb Z$ at
$F_4$ and $\frac13\mathbb Z$ at $G_2$. For a classical factor
$a+b\l=(a\mathfrak n-b)/\mathfrak n$, the numerator $a\mathfrak n-b$ is
the classical limit of $[a,-b]$. Powers of $\mathfrak n$ and numerical
constants must also be accounted for in the complete quotient. The signed
root heights in \eqref{eq:qweyl} fix the quantum expression at a member.
The adjoint pair products come from Westbury's archive [We26b].

\begin{sproposition}\label{prop:fq}
For each of the $27$ pieces $f$ in Table~\ref{tab:values}, $\dim_qf/\dim_q\Fund$ is the product
$\prod_i[x_i]/\prod_j[y_j]$ of Tables~\ref{tab:fq} and~\ref{tab:fq4}, as an identity in $q$ at every member
on which $f$ is a single (possibly Weyl-reflected) irreducible, sign included.
\end{sproposition}

\begin{stheorem}\label{thm:qktheta}
If the normalized $\fg_1$-multiset $X_\mu=\{(\mu+\rho,\alpha)\}$ of a dominant weight $\mu$ has
the signed endpoint identity
$(z-1)\sum_{x\in X_\mu}z^x=\sum_i z^{p_i}-\sum_j z^{q_j}$, then
\be \frac{\dim_qV(\mu+k\theta)}{\dim_qV(\mu)}=\frac{[\kappa_\mu+2k]}{[\kappa_\mu]}\;
    \frac{\prod_i[p_i]_k}{\prod_j[q_j]_k},\qquad \kappa_\mu=(\mu+\rho,\theta),\quad
    [x]_k=[x][x+1]\cdots[x+k-1],
\label{eq:qfam}\ee
with $p_i,q_j$ the signed endpoints.  Proposition~\ref{prop:seedheights}
establishes this hypothesis for all nonzero member seeds in
Table~\ref{tab:ktheta}.  The same ratio holds for their signed sums
$R^{\langle k\rangle}$, and \eqref{eq:LMheightrec} gives the quantum
Cartan powers at all eight members.  These are identities for generic
$q$ (or after specialization wherever the displayed quotients are defined).
For the fundamental,
\be \frac{\dim_qV(\Lambda+k\theta)}{\dim_q\Fund}
   =\frac{[6\mathfrak n+2k]\,[3\mathfrak n]}{[6\mathfrak n]\,[3\mathfrak n+k]}\;
    \prod_{j=1}^{k}\frac{[6\mathfrak n+j-1]\,[5\mathfrak n+j-1]\,[4\mathfrak n+j-1]}{[j]\,[\mathfrak n+j]\,[2\mathfrak n+j]} .
\label{eq:qFk}\ee
\end{stheorem}

\subsection{Quantum sum rules}

At a Lie-algebra member and generic $q$, the quantum dimensions and twists
$\theta_X=q^{C_2(X)}$ obey the identities of its ribbon category.
For a simple module $Y=V(\mu_Y)$ and a simple constituent
$X\subset Y\otimes\fg$, the double braiding
$\tau=c_{\fg,Y}c_{Y,\fg}$ acts on the $X$-isotypic component by
$t_X=\theta_X/(\theta_Y\theta_\fg)$ [RT, Ki]. Its first two quantum traces are
\be \tr_q\tau^0=\sum_XN_{Y\fg}^X\,d_X=d_Y\,d_\fg,\qquad
    \tr_q\tau=\sum_XN_{Y\fg}^X\,d_X\,t_X=d_Y\,\chi_\fg\bigl(q^{2(\mu_Y+\rho)}\bigr).
\label{eq:qsum}\ee
The second trace evaluates the Hopf link coloured by $Y$ and $\fg$.
At positive integral WZW level with both colours integrable it equals
$S_{Y\fg}/S_{00}$. Traces for reducible and virtual inputs are extended
additively over their signed constituent lists. For fermionic $Y,X$ with
$C_2-C_2(\Fund)=a\mathfrak n+b$ the twist ratios are the monomials
$t_X=Q^{a_X-a_Y-12}q^{b_X-b_Y}$, and $\chi_\fg(q^{2(\mu+\rho)})=r+\sum_\alpha q^{2(\alpha,\mu+\rho)}$
is the sum of the Cartan contribution and the root terms, where $r=\mathrm{rank}\,\fg$.
For $Y=\Fund$ the second identity defines the universal function
\be K(Q,q):=\chi_\fg\bigl(q^{2(\Lambda+\rho)}\bigr)
   =Q^{-12}+\frac{[3\mathfrak n-1][3\mathfrak n][6\mathfrak n+1]}{[\mathfrak n][\mathfrak n+1][2\mathfrak n+1]}\,Q^{-4}
   +\frac{[3\mathfrak n][4\mathfrak n][5\mathfrak n][6\mathfrak n+2]}{[1][\mathfrak n+1][2\mathfrak n+1][3\mathfrak n+1]}\,q^{2},
\label{eq:KF}\ee
the adjoint character at the fundamental point: neither the rank nor the heights of
$\Fund$ are universal, but this sum is.  For a single-weight realization the heights are those of
$\Fund$ plus the numerator pairs minus the denominator pairs of its row in Table~\ref{tab:fq},
\be \chi_\fg\bigl(q^{2(\mu_Y+\rho)}\bigr)=K(Q,q)+\sum_i\bigl(q^{2x_i}+q^{-2x_i}\bigr)
   -\sum_j\bigl(q^{2y_j}+q^{-2y_j}\bigr),
\label{eq:KY}\ee
where $q^{2x}:=Q^{2r}q^{2s}$ for $x=r\mathfrak n+s$.
At the integrable specializations above, dividing the Hopf-link trace by
$d_Y$ gives $S_{\fg Y}/S_{0Y}$. For $\Fund\otimes X$ with
$X$ an adjoint piece the trace is $d_\Fund\chi_X(q^{2(\Lambda+\rho)})$, and the characters
of $\Sym^2\fg,\Lambda^2\fg,\Sym^3\fg,\Lambda^3\fg$ at that point are the plethysms
$(K^2\pm\psi^2K)/2$, $(K^3\pm3K\psi^2K+2\psi^3K)/6$ with $\psi^jK(Q,q)=K(Q^j,q^j)$.

\begin{sproposition}\label{prop:qsum}
With the pair products of Tables~\ref{tab:fq}, \ref{tab:fq4} and
\ref{tab:deg4}--\ref{tab:deg4v}, the adjoint data [We26b], and the displayed Casimir
lines, both identities \eqref{eq:qsum} hold for the nineteen distinct complete products
$f\otimes\fg$ in the product lists of \S\S\ref{sec:decomp} and~\ref{sec:deg4}, with $f$ fermionic. The dimension identity also holds for
the twenty listed complete products $\Fund\otimes B$, with $B$ bosonic. The common product
$\Fund\otimes\fg$ is counted once: this gives $57$ distinct product-and-moment
identities, including the defining identity for $K$. They hold in $\mathbb Q(Q,q)$.
\end{sproposition}

\subsection{The projector lemma}

Closing $m$ windings of the lines coloured by $Y$ and $\fg$ gives
the quantum trace
\be M_m=\tr_q\tau^m=\sum_XN_X\,d_X\,t_X^{\,m},\qquad m\in\mathbb Z
\label{eq:qmoments}\ee
of the $(2,2m)$ torus link. Write $t_1,\ldots,t_N$ for the distinct
eigenvalues. Lagrange interpolation projects onto the channels with
$t_X=t_i$, whose total quantum dimension is the trace of the projector.

\begin{stheorem}\label{thm:projector}
Let $\mathcal C$ be a split semisimple ribbon category over a field, and let $Y$, $\fg$
be simple objects with
$Y\otimes\fg=\bigoplus_XN_XX$, and $P_i=\prod_{j\ne i}(\tau-t_j)/(t_i-t_j)$.
\begin{enumerate}[label=(\roman*)]
\item For each $i$,
\be \sum_{X:\ t_X=t_i}N_X\,d_X=\tr_qP_i
 =\frac{\sum_{m=0}^{N-1}(-1)^{N-1-m}\,e_{N-1-m}(t_j;\,j\ne i)\,M_m}{\prod_{j\ne i}(t_i-t_j)},
\label{eq:projector}\ee
$e_k$ the elementary symmetric polynomials.
\item On the exceptional line, with $C_2(X)-C_2(\Fund)=a_X\mathfrak n+b_X$, $a\in2\mathbb Z$,
$b\in2\mathbb Z$,
\be t_i-t_j=t_j\,q^{v_{ij}}\,(q-q^{-1})\,[v_{ij}],\qquad
    v_{ij}=\tfrac12(a_i-a_j)\,\mathfrak n+\tfrac12(b_i-b_j)\in\mathbb Z\,\mathfrak n+\mathbb Z:
\label{eq:vij}\ee
the spectral denominator is a product of the binomials
$G_{ij}:=q^{v_{ij}}-q^{-v_{ij}}=(q-q^{-1})[v_{ij}]$, up to a Laurent monomial unit.
\item Under the monomial twist convention of (ii), if $M_0,\dots,M_{N-1}$ are
rational functions of $(Q,q)$, so is the total quantum dimension of each
twist eigenspace. In the Laurent ring
$R=\mathbb Q[Q^{\pm1},q^{\pm1}]$, let $D$ be a common denominator of the moments.
The reduced denominator of $\tr_qP_i$ divides $D\prod_{j\ne i}G_{ij}$, up to a unit. Before
cancellation its numerator is, up to a unit,
$A_i=\sum_m(-1)^{N-1-m}e_{N-1-m}(t_j;j\ne i)DM_m$.
For either coordinate $z=Q,q$, put $L_z=\max(0,\max_j\deg_z t_j)$; then
\be \deg_z A_i\le\max_{0\le m<N}
\{\deg_z(DM_m)+(N-1-m)L_z\}.\label{eq:projectorbound}\ee
\item At a member, $d_X=\chi_X(q^{2\rho})$ is a palindromic Laurent polynomial in $q$
(in $q^{1/2}$, $q^{1/3}$ at $F_4$, $G_2$) with top term $q^{(\mu_X,2\rho)}$, so the $q$-degree
of the pair product $d_X/d_\Fund$ at $\mathfrak n=\hv/6$, when all its factors are nonzero, is
\be \sum_i\bigl(|x_i|-1\bigr)-\sum_j\bigl(|y_j|-1\bigr)=(\mu_X-\Lambda,2\rho),
\label{eq:degree}\ee
an affine function of $\mathfrak n$ when all $x_i,y_j>0$. At a removable specialization,
cancel the vanishing factors first. The same degree formula applies to a signed
single-weight realization; its leading coefficient has the corresponding sign.
\end{enumerate}
\end{stheorem}

\begin{sremark}\label{rem:lemma}
A winding measures the total on a given eigenvalue. Repeated
windings cannot distinguish two summands on the same eigenvalue.
The reconstruction below assumes specified multiplicities and Casimir
lines. The height data fix $K_Y$ in \eqref{eq:KY}. For pair products
the involution $\iota:(Q,q)\mapsto(Q^{-1},q^{-1})$ fixes the ratios
and reverses the winding. Here $\iota$ denotes inversion of the two
variables, distinct from the index ratio in \S\ref{sec:index}.
\end{sremark}
\subsection{The original degree-four products}\label{sec:deg4}
The original catalogue has twenty complete products of degree four.
The first, $F_{12,-12}\otimes\fg$, appears in \eqref{eq:fig}.
The following nineteen complete the list. These are signed identities
at the seven members. Reading each label as its quantum dimension gives
the identities in $\mathbb Q(Q,q)$ of Proposition~\ref{prop:qsum}.
The typeface distinguishes the adjoint piece $\mathsf F$ from the
fundamental $F$.

{\small\allowdisplaybreaks\begin{align*}
F_{20,-6}\otimes\fg&=F_{12,-4}+F_{18,0}+F_{12,-12}+F_{24,-4}+F_{18,-16}+F_{24,-8}+2\,F_{20,-6}+F_{24,0}\\[-1pt]
&\quad{}+F_{28,0}+F_{32,0}+F_{24,-12}+F_{28,-8}+F_{30,-4}\\[2pt]
F_{24,0}\otimes\fg&=F_{12,-4}+F_{18,0}+F_{24,-8}+F_{20,4}+F_{20,-6}+2\,F_{24,0}+F_{28,2}+F_{28,0}\\[-1pt]
&\quad{}+F_{30,6}+F_{32,0}+F'_{32,0}+F_{36,8}+F_{30,-4}+F_{36,4}\\[2pt]
F_{28,2}\otimes\fg&=F_{18,0}+F_{24,-4}+F_{20,0}+F_{20,4}+F_{24,0}+F_{24,4}+3\,F_{28,2}+F_{30,0}\\[-1pt]
&\quad{}+F_{28,0}+F_{30,6}+F_{32,8}+F_{32,6}+F_{36,6}+F'_{32,0}+F_{38,6}+F_{40,10}\\[-1pt]
&\quad{}+F_{30,-4}+F_{32,-4}+F'_{36,0}+F_{36,2}+F_{36,4}+F_{38,4}\\[2pt]
F_{30,6}\otimes\fg&=F_{18,0}+F_{20,4}+F_{24,0}+F_{24,4}+F_{24,8}+F_{32,12}+F_{28,2}+F_{28,0}\\[-1pt]
&\quad{}+3\,F_{30,6}+F_{32,8}+F_{32,6}+F_{36,6}+F_{36,12}+F_{32,0}+F_{36,8}+F_{38,6}\\[-1pt]
&\quad{}+F_{40,8}+F_{40,10}+F_{42,12}+F_{42,16}+F_{36,2}+F_{36,4}\\[2pt]
F_{32,8}\otimes\fg&=F_{20,4}+F_{24,4}+F_{32,12}+F_{28,2}+F_{30,6}+2\,F_{32,8}+F_{36,6}+F_{36,12}\\[-1pt]
&\quad{}+F_{40,10}+F_{42,12}+F_{44,12}+F_{44,18}+F_{36,4}+F_{38,4}\\[2pt]
F_{32,6}\otimes\fg&=F_{20,0}+F_{24,4}+F_{24,8}+F_{28,2}+F_{30,0}+F_{30,6}+3\,F_{32,6}+F_{36,6}\\[-1pt]
&\quad{}+F_{36,12}+F_{36,0}+F_{38,6}+F_{40,4}+F'_{40,8}+F_{40,10}+F_{42,8}+F'_{44,12}\\[-1pt]
&\quad{}+F_{44,16}+F_{36,2}\\[2pt]
F_{36,12}\otimes\fg&=F_{24,4}+F_{24,8}+F_{32,12}+F_{36,18}+F_{30,6}+F_{32,8}+F_{32,6}+F_{36,6}\\[-1pt]
&\quad{}+3\,F_{36,12}+F_{40,8}+F_{40,10}+F_{42,8}+F_{42,12}+F_{42,16}+F'_{44,12}+F_{44,16}\\[-1pt]
&\quad{}+F_{44,18}+F_{48,16}+F_{48,20}+F_{48,24}\\[2pt]
F_{32,12}\otimes\fg&=F_{20,4}+F_{24,8}+2\,F_{32,12}+F_{36,18}+F_{30,6}+F_{32,8}+F_{36,12}+F_{36,8}\\[-1pt]
&\quad{}+F_{40,10}+F_{42,16}+F_{44,18}+F_{44,24}\\[2pt]
F_{36,18}\otimes\fg&=F_{24,8}+F_{32,12}+2\,F_{36,18}+F_{36,12}+F_{42,16}+F_{44,16}+F_{44,24}+F_{48,24}\\[-1pt]
&\quad{}+F_{48,32}.
\end{align*}}

{\small\allowdisplaybreaks\begin{align*}
\Fund\otimes Y_4&=F_{36,18}+F_{44,24}+F_{48,32}\\[2pt]
\Fund\otimes \mathsf{D}&=F_{24,8}+F_{32,12}+F_{36,18}+F_{30,6}+F_{32,6}+F_{36,12}+F_{36,8}+F_{40,10}\\[-1pt]
&\quad{}+F_{42,16}+F_{44,16}\\[2pt]
\Fund\otimes \mathsf{D}^*&=F_{12,2}+F_{18,0}+F_{24,-6}+F_{24,-4}+F_{20,0}+F_{24,-8}+F_{20,4}+F_{20,-6}\\[-1pt]
&\quad{}+F_{24,0}+F_{24,4}+F_{24,8}+F_{28,2}+F_{30,0}+F_{28,0}+F_{30,6}+F_{32,6}\\[-1pt]
&\quad{}+F_{32,0}+F_{36,0}+F_{30,-4}+F_{32,-4}+F_{36,2}\\[2pt]
\Fund\otimes \mathsf{E}&=F_{20,4}+F_{24,0}+F_{24,4}+F_{24,8}+F_{32,12}+F_{28,2}+F_{30,0}+F_{28,0}\\[-1pt]
&\quad{}+2\,F_{30,6}+F_{32,8}+F_{32,6}+F_{36,6}+F_{36,12}+F_{32,0}+F_{36,8}+F_{40,8}\\[-1pt]
&\quad{}+F_{40,10}+F_{42,8}+F_{36,2}+F_{36,4}+F_{38,4}\\[2pt]
\Fund\otimes \mathsf{F}&=F_{24,4}+F_{28,2}+F_{30,6}+F_{32,8}+F_{32,6}+F_{36,6}+F_{36,12}+F_{38,6}\\[-1pt]
&\quad{}+F_{40,10}+F_{42,12}+F'_{44,12}+F_{36,4}\\[2pt]
\Fund\otimes \mathsf{F}^*&=F_{18,0}+F_{24,-4}+F_{20,0}+F_{24,0}+F_{24,4}+2\,F_{28,2}+F_{30,0}+F_{28,0}\\[-1pt]
&\quad{}+F_{30,6}+F_{32,6}+F_{36,6}+F'_{32,0}+F_{38,6}+F_{40,4}+F_{30,-4}+F'_{36,0}\\[-1pt]
&\quad{}+F_{36,2}+F_{36,4}\\[2pt]
\Fund\otimes \mathsf{G}&=F_{32,12}+F_{36,18}+F_{36,12}+F_{42,16}+F_{44,18}+F_{44,24}+F_{48,24}\\[2pt]
\Fund\otimes \mathsf{H}&=F_{32,8}+F_{36,12}+F_{42,12}+F_{44,18}+F_{48,20}\\[2pt]
\Fund\otimes \mathsf{I}&=F_{32,12}+F_{30,6}+F_{32,8}+F_{36,6}+F_{36,12}+F_{40,8}+F_{40,10}+F_{42,12}\\[-1pt]
&\quad{}+F_{42,16}+F_{44,12}+F_{44,18}+F_{48,16}\\[2pt]
\Fund\otimes \mathsf{J}&=F_{20,0}+F_{28,2}+F_{32,6}+F'_{32,0}+F_{38,6}+F'_{40,8}.
\end{align*}}

\subsection{What the winding equations determine}
The first block consists of the $24$ ratios through degree three and
three further ratios, those of $F_{18,-16},F_{24,-8},F_{8,-24}$.
In $F_{12,-12}\otimes\fg$ their eigenvalues are
$Q^{-6}q^{-4},q^4,Q^{-16}q^{-12}$. The moments $M_{-1},M_0,M_1$
fix these three ratios once the first $24$ are given.

\begin{sproposition}\label{prop:deg4rank}
Fix the $24$ ratios through degree three with the height data of
\eqref{eq:KY}, the bosonic pair products [We26b], and the multiplicities
and Casimir lines of these twenty products. Adjoin the three ratios
just recovered. The unknowns are $r_X=d_X/d_\Fund$ for the $29$ pieces
in Tables~\ref{tab:deg4}--\ref{tab:deg4v}. The dimension equations and the first moments of
$f\otimes\fg$ have rank $25$ over $\QQ(Q,q)$. Adjoining the inverse moments
of $Y\otimes\fg$ for
\[
 Y=F_{20,-6},\quad F_{24,0},\quad F_{28,2},\quad F_{30,6}
\]
raises the rank successively to $26,27,28,29$. The unique solution is the
list of $29$ tabulated ratios. In particular, the original equations
have a unique solution among vectors fixed by $(Q,q)\mapsto(Q^{-1},q^{-1})$.
No degree-four fermionic ratio is prescribed.
\end{sproposition}

Write $Y^{\langle k\rangle}$ for the signed member family obtained by adding
$k\theta$ to each specified highest weight of $Y$. Then the pair products obey
\be F_{48,32}=\Fund^{\langle4\rangle},\qquad
F_{44,24}=F_{8,0}^{\langle3\rangle},\qquad F_{42,16}=F_{18,0}^{\langle2\rangle}
\label{eq:highshifts}\ee
as quantum dimension identities from \eqref{eq:qfam}; all $21$ corresponding
member highest-weight assignments agree, including the zero and virtual cases.

The quartic Hopf traces for the following two adjoint pieces are outputs of the reconstruction. For
$B=\mathsf F,\mathsf H$ they are
\[
 \frac{M_1(\Fund,B)}{d_\Fund}
 = q^{-C_2(B)}\sum_X N_{\Fund B}^X Q^{a_X}q^{b_X}r_X .
\]

\begin{sproposition}\label{prop:deg4}
Within the original catalogue, twenty of the thirty products of degree four have
complete quantum-dimension identities, using the $21$ pieces in
Tables~\ref{tab:deg4} and~\ref{tab:deg4b} and the eight further pieces
in Table~\ref{tab:deg4v}, all determined in Proposition~\ref{prop:deg4rank}.
The three higher shifts are identified in \eqref{eq:highshifts}.
Propositions~\ref{prop:quartic-channels}--\ref{prop:psi45-quartic-channels}
extend the count from twenty to twenty-eight. For the ten products outside
the original catalogue of complete identities, subtracting all listed known pieces gives an explicit rational function.
Its classical specialization, multiplied by $\dim\Fund$, is integral at the seven
Lie-algebra members and at $\Ehalf$. Exact factorization of the
normalized classical remainders gives numerator factors irreducible over $\mathbb Q$ in $\mathfrak n$, of
degrees $7,9,11,13,15$ for $X\otimes\fg$ with
$X=F_{24,-6},F_{24,-4},F_{30,0},F_{28,0},F_{36,6}$, respectively,
and $15,6,11,7,10$ for $\Fund\otimes X_4,Y_4^*,\mathsf G^*,\mathsf H^*,\mathsf I^*$.
The factors are listed in \path{anc/classical_factors.json}. Such a remainder cannot itself be a pair product
of quantum integers $[r\mathfrak n+s]$, whose classical limit has only linear factors.
\end{sproposition}

\begin{scorollary}\label{cor:quartic-span}
None of the ten normalized quantum remainders in Proposition~\ref{prop:deg4}
is a linear combination of the original $56$ ratios $d_X/d_\Fund$ with
constant rational coefficients. In particular, no fixed signed multiplicities
of the listed pieces complete any of these ten identities.
\end{scorollary}

\subsection{Eight further products and a shared remainder}

Throughout this section, $u_{a,b}$ denotes the signed quantum dimension
on the residual Casimir line $a\mathfrak n+b$ after the stated subtractions,
divided by $d_\Fund$. A line can contain several irreducible summands, as
in the adjoint example $X_5$ of Section~\ref{sec:dimfactorization}.
If two lines meet at a member, the winding projector measures their
combined contribution. The signed highest weights, when specified, give
the finer decomposition.

\begin{sproposition}\label{prop:quartic-channels}
Write $r_X=d_X/d_\Fund$ and label a channel by its relative Casimir
$C_2(X)-C_2(\Fund)=a\mathfrak n+b$. Across the seven ordinary members, the remainder in $F_{24,-6}\otimes\fg$
is supported on four Casimir lines,
\[
 24\mathfrak n-16,\qquad 26\mathfrak n-12,\qquad
 32\mathfrak n-4,\qquad 32\mathfrak n-8 .
\]
The third is $F_{32,-4}$. Write $u_{a,b}$ for the three other signed ratios,
whose factors are given in \hyperlink{cmp-quartic-factors}{Appendix~\ref*{app:tables}}.
In $\QQ(Q,q)$ one has
\[
\begin{aligned}
 r_{F_{24,-6}}d_{\fg}
  &=2r_{F_{24,-6}}+r_{F_{24,-4}}+r_{F_{20,0}}+r_{F_{30,0}}+r_{F_{36,0}}\\
  &\quad+u_{24,-16}+u_{26,-12}+r_{F_{32,-4}}+u_{32,-8},\\[2pt]
 d_{Y_4^*}
  &=1+r_{F_{8,0}}+r_{F_{12,2}}+r_{F_{12,-4}}+r_{F_{18,0}}+r_{F_{12,-12}}\\
  &\quad +r_{F_{24,-6}}+r_{F_{20,0}}+r_{F_{18,-16}}+r_{F_{8,-24}}+r_{F_{24,-4}}+r_{F_{20,-6}}\\
  &\quad +r_{F_{24,-12}}+u_{24,-16}+u_{26,-12}.
\end{aligned}
\]
For the first identity the four channels reproduce the signed highest-weight
remainder at all seven ordinary members. The second gives the quantum
dimension of $\Fund\otimes Y_4^*$ divided by $d_\Fund$. With these $59$ ratios, $22$ degree-four products have complete dimension
identities. The other eight remainders lie outside the span of these ratios
over the constants $\QQ$.
\end{sproposition}

\begin{sproposition}\label{prop:tilde-quartic-channels}
The normalized quantum dimension of $F_{24,-4}\otimes\fg$ satisfies
\[
\begin{aligned}
 r_{F_{24,-4}}d_{\fg}
 &=2r_{F_{24,-4}}+r_{F_{18,0}}+r_{F_{24,-6}}+r_{F_{20,0}}+r_{F_{20,-6}}
       +r_{F_{28,2}}+r_{F_{30,0}}+r_{F_{28,0}}\\
 &\quad +(r_{F_{32,-4}}+u_{26,-12})
       +(r_{F_{24,-12}}+r_{F_{30,-4}}+r_{F_{36,2}}+u_{32,-6}) .
\end{aligned}
\]
After the first line and the first parenthesis are subtracted, the four
remaining channels have respective relative Casimirs $24\mathfrak n-12$,
$30\mathfrak n-4$, $36\mathfrak n+2$ and $32\mathfrak n-6$.
They reproduce the signed highest-weight remainder at all seven ordinary
members. The new ratio $u_{32,-6}$ is given in
\hyperlink{cmp-tilde-quartic-factor}{Appendix~\ref*{app:tables}}.

The corresponding scalar identity for $\Fund\otimes\mathsf G^*$ is
\[
\begin{aligned}
 d_{\mathsf G^*}
 &=\bigl(r_{F_{24,-4}}d_{\fg}-r_{F_{36,2}}\bigr)
   +r_{F_{8,0}}+r_{F_{12,2}}+r_{F_{12,-4}}+r_{F_{18,0}}\\
 &\quad +r_{F_{12,-12}}+r_{F_{18,-16}}+r_{F_{24,-8}}
   +r_{F_{20,4}}+r_{F_{20,-6}}+r_{F_{24,0}}\\
 &\quad +r_{F_{24,4}}+r_{F_{28,-8}}+u_{32,-8}.
\end{aligned}
\]
Here $d_{\mathsf G^*}=d_{\Fund\otimes\mathsf G^*}/d_\Fund$. In particular,
the two products share $u_{32,-6}$, while the $F_{36,2}$ term cancels in the
starred product. These $60$ ratios give complete quantum-dimension
identities for $24$ of the $30$ degree-four products. The other six
remainders lie outside their span over the constants $\QQ$.
\end{sproposition}

\begin{sproposition}\label{prop:psi44-quartic-channels}
Put $Y=F_{30,0}$ and extend $r_X=d_X/d_\Fund$ additively to signed sums.
The terms already prescribed for $Y\otimes\fg$ and $\Fund\otimes\mathsf H^*$
are, respectively,
\[
\begin{aligned}
 L={}& F_{24,-6}+F_{24,-4}+F_{20,0}+F_{24,4}+F_{28,2}+2Y+F_{28,0}
          +F_{32,6}+F_{36,6}+F_{36,0}+F_{40,4}+F_{42,8},\\
 B={}& F_{12,-4}+F_{18,0}+F_{24,-4}+F_{20,0}+F_{20,-6}+F_{24,0}
          +F_{28,2}+Y+F_{28,0}+F'_{32,0} .
\end{aligned}
\]
In $\QQ(Q,q)$ their remaining normalized dimensions are
\[
\begin{aligned}
 r_Yd_{\fg}-r_L
  &=r_{F_{32,-4}}+r_{F_{36,2}}+r_{F_{38,4}}+r_Y+r_{F'_{36,0}}
       +u_{32,-8}+u_{32,-6}+u_{36,-4}+u_{40,0},\\
 d_{\mathsf H^*}-r_B
  &=r_{F_{24,-12}}+r_{F_{30,-4}}+r_{F'_{36,0}}+u_{32,-6}+u_{36,-4}.
\end{aligned}
\]
Here $d_{\mathsf H^*}=d_{\Fund\otimes\mathsf H^*}/d_\Fund$. The first
identity reproduces the signed highest weights at all seven ordinary
members. The two new ratios, with relative
Casimirs $36\mathfrak n-4$ and $40\mathfrak n$, are given in
\hyperlink{cmp-psi44-quartic-factors}{Appendix~\ref*{app:tables}}.
These $62$ ratios give complete quantum-dimension identities for $26$ of
the $30$ degree-four products. The other four remainders lie outside
their span over the constants $\QQ$.
\end{sproposition}

\begin{sproposition}\label{prop:psi45-quartic-channels}
Let $Y=F_{28,0}$. For $Y\otimes\fg$ and $\Fund\otimes\mathsf I^*$,
respectively, subtract the normalized dimensions of the prescribed terms
\[
\begin{aligned}
 L={}& F_{18,0}+F_{24,-4}+F_{20,-6}+F_{24,0}+F_{24,4}+F_{28,2}+F_{30,0}
          +2Y+F_{30,6}+F_{36,6}+F_{32,0}+F_{40,8},\\
 B={}& F_{18,0}+F_{24,-4}+F_{20,4}+F_{20,-6}+F_{24,0}+F_{24,4}
          +F_{28,2}+Y+F_{30,6}+F_{32,0} .
\end{aligned}
\]
Write $\mathcal R_Y=r_Yd_{\fg}-r_L$ and
$\mathcal R_{\mathsf I^*}=d_{\mathsf I^*}-r_B$.
The two remainders satisfy
\[
\begin{aligned}
 \mathcal R_Y &=r_{F_{28,-8}}+r_{F_{30,-4}}+r_{F'_{36,0}}+r_{F_{36,2}}+r_{F_{36,4}}+u_{32,-6}+u_{38,0},\\
 \mathcal R_{\mathsf I^*} &=\mathcal R_Y+r_{F_{28,2}}+r_{F_{30,0}}+r_Y
       +r_{F_{32,8}}+r_{F_{36,6}}+r_{F_{32,-4}}+r_{F_{38,4}}+u_{40,0}.
\end{aligned}
\]
The first identity gives the signed highest weights at the seven ordinary
members. The second is an identity of quantum dimensions. The sole new
ratio $u_{38,0}$ has relative Casimir $38\mathfrak n$ and the product given
in \hyperlink{cmp-psi45-quartic-factor}{Appendix~\ref*{app:tables}}.
With these $63$ ratios, $28$ of the $30$ degree-four products have
complete quantum-dimension identities.
\end{sproposition}

\phantomsection\label{sum:known}For the last two products the prescribed subtractions are
$L$ and $B$ below. The projection of $L$ used in
\hyperref[sec:intro]{Section~\ref*{sec:intro}} is taken before passing
to quantum dimensions. In the notation $r_{\sum c_X X}=\sum c_X r_X$,
set $\mathcal R_{F_{36,6}}=r_{F_{36,6}}d_{\fg}-r_L$ and
$\mathcal R_{X_4}=d_{X_4}-r_B$.

{\small\allowdisplaybreaks\begin{align*}
L&=F_{24,4}+F_{28,2}+F_{30,0}+F_{28,0}+F_{30,6}+F_{32,8}+F_{32,6}+2\,F_{36,6}\\[-1pt]
&\quad{}+F_{36,12}+F_{38,6}+F_{40,4}+F_{40,8}+F_{40,10}+F_{42,8}+F_{42,12}+F_{44,12}\\[-1pt]
&\quad{}+F'_{44,12}+F_{48,16}\\[2pt]
B&=F_{28,2}+F_{28,0}+F_{30,6}+F_{36,6}+F_{38,6}+F_{40,8}+F_{40,10}+F_{42,12}\\[-1pt]
&\quad{}+F_{44,12}.
\end{align*}}

\begin{scorollary}\label{cor:shared-quartic-remainder}
Let $V\subset\QQ(Q,q)$ be the $\QQ$-linear span of the $63$ ratios of
Proposition~\ref{prop:psi45-quartic-channels}. Write $\mathcal R_{F_{36,6}}$ and
$\mathcal R_{X_4}$ for the normalized remainders of
$F_{36,6}\otimes\fg$ and $\Fund\otimes X_4$ in Proposition~\ref{prop:deg4}.
They represent the same nonzero class modulo $V$, with
\[
 \mathcal R_{X_4}-\mathcal R_{F_{36,6}}=r_{F_{32,8}}-u_{40,0}.
\]
On the $F_{36,6}\otimes\fg$ side a representative of this class is
\[
 U=\mathcal R_{F_{36,6}}-r_{F_{36,6}}-r_{F'_{36,0}}-r_{F_{36,2}}-r_{F_{36,4}}-r_{F_{38,4}}-u_{40,0}-u_{38,0}.
\]
At each of the seven ordinary members, restoring the fundamental
factor and performing these subtractions in the representation ring
gives $F_{48,8}$, the grade-four coefficient of the level-one numerator
in Proposition~\ref{prop:fundnumerator}. Its normalized quantum
dimension is the specialization of $U$,
\[
 U(q^{\mathfrak n},q)=\frac{\dim_q F_{48,8}}{\dim_q\Fund},
 \qquad C_2-C_2(\Fund)=48\mathfrak n+8
\]
on the surviving constituents, with removable limits understood.
The classical limit $U_{\rm cl}(x)=\lim_{q\to1}U(q^x,q)$ satisfies, in
$\QQ(x)$ with $x=\mathfrak n$,
\begin{equation}\label{eq:classicalshared}
\begin{aligned}
 U_{\rm cl}(x)
 &=b_4^{(1)}-p_4+W(1)\bigl[p_3-\xi_1(p_2-D\zeta_1)\bigr]\\
 &=\frac{75x^2(2x-1)(3x-1)(4x+1)P_6(x)}
 {(x+1)^4(2x+1)(3x+2)(5x+4)},\\
 P_6(x)&=9000x^6+2250x^5-6775x^4-3575x^3-247x^2+121x+18 .
\end{aligned}
\end{equation}
In the \hyperref[sec:intro]{grade-four calculation} of Section~\ref{sec:intro},
$b_4^{(1)}$ is the normalized Frobenius coefficient of
\eqref{eq:mmseq} and $P_6$ is irreducible over $\QQ$.
\end{scorollary}

\subsection{One fundamental and two adjoint strands}\label{sec:skein}
Let $P_F$ be the projector onto the $F$ summand of $F\otimes\fg$.

At a Lie member and generic $q$, the double braiding on $\Fund\otimes\fg$
satisfies
\be (\tau-Q^{-12})(\tau-Q^{-4})(\tau-q^2)=0.\ee
The three eigenvalues are $v^{12},v^4,w^2$ in the variables of [MST].
For $A_2,G_2,D_4,F_4,E_6,E_7$ the three constituents are distinct simple
objects, so $\mathrm{End}(\Fund\otimes\fg)$ has dimension three and is
spanned by $\mathrm{id},P_\Fund,\tau$. At $A_1$, $F_{8,0}=0$, and this
endomorphism algebra has dimension two. The corresponding Hom space to
$\fg\otimes\Fund$ has the same dimension, since the braiding is an isomorphism.

On $\Fund\otimes\fg\otimes\fg$, let $\tau$ act on the first two factors
and let $\sigma$ braid the two adjoints. The braid axioms give
$\tau\sigma\tau\sigma=\sigma\tau\sigma\tau$.
Consider the quotient of the full centralizer by the two-sided ideal generated
by $P_\Fund\otimes\mathrm{id}_\fg$.

At generic $q$ the dimensions are
\be
\begin{array}{c|rrrrrrr}
\fg&A_1&A_2&G_2&D_4&F_4&E_6&E_7\\\hline
\dim\mathrm{End}(\Fund\otimes\fg^{\otimes2})&9&40&45&56&46&46&45\\
\dim\bigl(\mathrm{End}/\langle P_\Fund\otimes\mathrm{id}\rangle\bigr)
 &1&6&11&15&12&12&11
\end{array}
\label{eq:skeindims}\ee

On this quotient, the surviving eigenvalue relations are
\be (\tau-Q^{-4})(\tau-q^2)=0,\qquad
(\sigma-Q^{-2}q^{-2})(\sigma+1)(\sigma-q^2)=0.\ee
The cubic roots correspond to $Y_2^*,X_2,Y_2$, respectively; the
$1,\fg$ channels of $\fg\otimes\fg$ have been killed. The abstract
algebra with these polynomial and braid relations is an Ariki--Koike algebra
for $G(3,1,2)$, with the roles of the cubic and quadratic generators exchanged;
its dimension is $3^2\,2!=18$ [ArKo]. There is consequently a homomorphism
from it into the member centralizer quotient.

The cubic spectrum agrees with the one in [WZJ, Prop.~6.7,
Eq.~(6.17)] after reversing the adjoint crossing. Their generator $S_i$
has roots $-1,q^{-2},q^2p^2$ in the quotient by diagrams that factor
through fewer adjoint strands. With $p=Q$, the roots for $S_i^{-1}$
are $-1,q^2,q^{-2}Q^{-2}$, the three roots for $\sigma$ above.

Let $Z=(\tau\sigma)^2$ be the full twist. Its value on an output
$V_\nu$ is $q^{C_2(\nu)-C_2(F)-2C_2(\fg)}$. Write
$a=Q^{-4}, b=q^2$ and $c=Q^{-2}q^{-2}, d=-1, e=q^2$.

In the $18$-dimensional Ariki--Koike algebra, the six scalar simples
are labelled $ts$ for $t\in\{a,b\}$ and $s\in\{c,d,e\}$, with
$Z=(ts)^2$. The three two-dimensional simples are labelled $st$ for
unordered pairs of distinct $\sigma$-roots and have
$\operatorname{Spec}(\tau)=\{a,b\}$ and $Z=-abst$.

With $P_s^\sigma=\prod_{u\ne s}(\sigma-u)/(s-u)$ for $s,u\in\{c,d,e\}$,
the additional relations
\begin{align}
 P_d^\sigma (Z-q^4)(Z-Q^{-6})(Z-Q^{-4}q^4)&=0,
   \label{eq:mixed:braid-d}\\
 P_e^\sigma (Z-q^8)(Z-Q^{-4}q^4)&=0.
   \label{eq:mixed:braid-e}
\end{align}
give a $12$-dimensional quotient over $\QQ(Q,q)$ with scalar blocks
$ac,bc,bd,be$ and two matrix blocks $cd,de$ of size two.
The actual images have the following dimensions.
\[
\begin{array}{c|l|r|r}
 &\text{simple braid blocks present} & \dim\text{ image} & \dim\text{ centralizer quotient}\\ \hline
 A_1 & be               &1&1\\
 A_2 & bd,be,de         &6&6\\
 G_2 & ac,bd,be,cd,de   &11&11\\
 D_4 & bc,bd,be,cd,de   &11&15\\
 F_4 & ac,bc,bd,be,cd,de&12&12\\
 E_6 & ac,bc,bd,be,cd,de&12&12\\
 E_7 & bc,bd,be,cd,de   &11&11
\end{array}
\]

At $G_2$ the kernel in the $18$-dimensional algebra is generated by
\begin{equation}
 (Z-q^{-12})(Z-q^{-4})(Z-q^{4/3})(Z-q^4)(Z-q^8)=0
 \label{eq:mixed:g2braid}
\end{equation}

At $D_4$ with $\Fund=8_v$, the two distinct $224$-dimensional
constituents of highest weights $\omega_1+2\omega_3$ and
$\omega_1+2\omega_4$ both carry the simple $cd$, with $Z=q^{-6}$.
The centralizer quotient has an independent $2\times2$ block for each.
The braid image acts by a single diagonal copy of the matrix algebra
after identifying the two equivalent multiplicity representations.
This accounts for the difference $15-11=4$.

\section{Level one and the vacuum amplitude}\label{sec:level1}
The variable $q=e^{2\pi i\tau}$ now records the conformal grade.

At a level-one WZW member, $\dim\Fund$ counts ground states and
$d_\Fund$ is the normalized unknot amplitude. With $h=h_\Fund=H/(H+6)$,
Naculich's formula \eqref{eq:LS} gives
\begin{equation}\label{eq:split}
\begin{aligned}
\dim\Fund&=d_\Fund R(h),\qquad
    N d_\Fund^2=4\sin^2\pi h-1=\frac1{S_{00}^2}-1,\\
R(h)&=2^{8h}\frac{\Gamma(1-2h)\Gamma(\frac12+3h)}{\Gamma(1+2h)\Gamma(\frac12-h)}.
\end{aligned}
\end{equation}

At unit fugacity the $N$ primaries sharing $\chi_\Fund$ give the reduced
character vector $(\chi_0,\chi_\Fund)^t$ the metric
$G=\operatorname{diag}(1,N)$. In the basis $(\chi_0,\sqrt N\chi_\Fund)^t$,
$S$ is symmetric and unitary and the second leading coefficient is
$\sqrt N\dim\Fund$.
The duplication formula removes the apparent pole at the $D_4$ value $h=1/2$, giving
\be R(h)=\frac{2^{6h}\Gamma(1-h)\Gamma(\frac12+3h)}{\sqrt\pi\,\Gamma(1+2h)},
\qquad R(\tfrac12)=8.\label{eq:Rregular}\ee

For the seven members the reduced modular matrix is
\be S_{\rm red}=\begin{pmatrix}S_{00}&Ns\\s&-S_{00}\end{pmatrix},
 \qquad S_{\rm red}^\dagger G S_{\rm red}=G,\qquad
 d_\Fund=s/S_{00}.\label{eq:Smetric}\ee

The level-one characters solve $(D_2D_0-\mu E_4)\chi=0$, where
$D_w=q\partial_q-wE_2/12$, $\mu=c(c+4)/576$, and $c=12h-2$.  In
$K=1728/j$ the equation is hypergeometric with singular points $K=0$ (exponents
$-\frac c{24}$, $h-\frac c{24}$), $K=1$ ($\tau=i$; $0,\frac12$) and $K=\infty$
($\tau=e^{2\pi i/3}$; $0,\frac13$), and
\be \chi_0&=&1728^{\frac c{24}}K^{-\frac c{24}}\,{}_2F_1(a,b;1-h;K),\nn\\
    \chi_\Fund&=&\dim\Fund\,1728^{-(h-\frac c{24})}K^{h-\frac c{24}}\,{}_2F_1(a+h,b+h;1+h;K),
\label{eq:hyp}\ee
$a=\frac1{12}-\frac h2$, $b=a+\frac13$ [MMS2, MMS3, Na, Kir, KZ, CM].

\subsection{The Chern--Simons normalization}

For $\hat\fg$ at level $k$, $\delta=k+\hv$, the Kac--Peterson formula gives
\be S_{00}=Z_{\rm CS}(S^3)=\frac{\prod_{\alpha>0}2\sin\frac{\pi(\alpha,\rho)}{\delta}}
   {\delta^{r/2}\,|P/Q^\vee|^{1/2}},\qquad
    d_\mu=\frac{S_{0\mu}}{S_{00}}=\operatorname{ch}_{V(\mu)}\!\left(e^{2\pi i\rho/\delta}\right),
\label{eq:KP}\ee
with $|P/Q^\vee|=2,3,3,4,4,3,2,1$ for $A_1,\dots,E_8$. Here
$\operatorname{ch}_{V(\mu)}(e^x)=\sum_\nu(\dim V(\mu)_\nu)e^{(\nu,x)}$
is the finite-dimensional character, evaluated at a point of the torus.
The affine character $\chi_\mu(\tau)$ instead traces over every energy grade.
On the exceptional line the adjoint character on the Weyl line is universal [Vo1, MV],
\be f(x):=\operatorname{ch}_{\fg}(e^{x\rho})=r+\sum_{\alpha\in\Delta}e^{x(\alpha,\rho)}
   =2\cosh\frac{x\hv}6\cdot\frac{\sinh\frac{x(\hv+1)}2}{\sinh\frac x2}\cdot
    \frac{\sinh\frac{x(5\hv-6)}{12}}{\sinh\frac{x(\hv+6)}{12}} ,
\label{eq:f}\ee
so the even root-height power sums are universal. Write $H=\hv$ and
$D=f(0)=2(H+1)(5H-6)/(H+6)$. We use the normalization of [Mk,
equations (3.5)--(3.6)]: for $H>0$ and real $k\geq0$,
\begin{equation}\label{eq:CSnormalized}
\begin{aligned}
 Z_2(\delta)&=\exp\!\left[-\int_0^\infty
 \frac{f(x/\delta)-D}{x(e^x-1)}\,dx\right],\qquad \delta=H+k,\\
 Z(H,k)&=\left(\frac{H}{H+k}\right)^{D/2}
 \frac{Z_2(H+k)}{Z_2(H)}.
\end{aligned}
\end{equation}
Thus $Z(H,0)=1$. At the Lie-algebra members and nonnegative integral
levels, this is the Kac--Peterson vacuum entry. At other positive $H$
it defines the universal function used here, without assuming an
underlying conformal theory.

\begin{stheorem}\label{thm:S00}
For real $H>0$, the universal level-one Chern--Simons partition function of the
exceptional line is
\be S_{00}=\frac1{2\sin\frac{6\pi}{H+6}}=\frac1{2\sin\pi h_\Fund},
\label{eq:S00}\ee
equivalently
\be \int_0^\infty\frac{dx}{x(e^x-1)}\Bigl(f\bigl(\tfrac x{H}\bigr)-f\bigl(\tfrac x{H+1}\bigr)\Bigr)
   =\frac{\dim\fg}2\ln\frac{H+1}{H}-\ln\Bigl(2\sin\frac{6\pi}{H+6}\Bigr).
\label{eq:l1id}\ee
Consequently the formal invariant $Nd_\Fund^2$ is $4\sin^2\pi h_\Fund-1$ on this domain,
and Naculich's formula factorises as in \eqref{eq:split} where its normalisation is
non-degenerate.  Statements outside this domain require analytic continuation with
specified branches.
\end{stheorem}

The normalization also gives, for real $H>0$ and $k\ge0$,
\[
 Z(H,k)=\left(\frac{H+1}{H+k}\right)^{D/2}
 \frac{Z_2(H+k)}{2\sin\frac{6\pi}{H+6}\,Z_2(H+1)}.
\]

At $G_2,F_4$ the non-vacuum quantum dimension is
$\varphi=(1+\sqrt5)/2$. The squared ratio $Nd_\Fund^2=\varphi^{-2}$ at
the Lee--Yang-type points leaves a sign to be fixed by the ordering and
normalisation of the characters. With positive top coefficients, \eqref{eq:Rregular}
gives $R(h)<0$ at $h=-1/5$ and $6/5$. Thus the genuine Lee--Yang vacuum
gives $d_\Fund=-\varphi^{-1}$, as does the formal $E_8'$ normalisation;
the effective Lee--Yang ordering and $\Ehalf$ give $+\varphi^{-1}$.
Rows with $H\le0$ use the hypergeometric continuation.

\begin{table}[!htbp]
\caption{Level-one vacuum entries and the signed factors in
$\dim\Fund=d_\Fund R(h_\Fund)$, with $H=h^\vee$, $\lambda=-6/H$ and
$h_\Fund=H/(H+6)$. Here $Nd_\Fund^2=S_{00}^{-2}-1$. A dash marks the absence of a non-vacuum primary.
At these points $h_\Fund$ is the formal exponent difference and $R(h_\Fund)$ is evaluated by continuation.}
\begin{center}\small
\begin{tabular}{|l|c|c|r|r|c|r|r|r|}\hline
 & $H$ & $h_\Fund$ & $S_{00}$ & $Nd_\Fund^2$ & $N$ & $d_\Fund$ & $R(h)$ & $\dim\Fund$ \\ \hline
LY$'$ & $-1$ & $-\tfrac{1}{5}$ & $-0.850651$ & $0.381966$ & 1 & $-0.618034$ & $-1.61803$ & $1$ \\
Trivial & $\tfrac{6}{5}$ & $\tfrac{1}{6}$ & $1.0$ & $0$ & 0 & -- & $1.42635$ & -- \\
LY & $\tfrac{3}{2}$ & $\tfrac{1}{5}$ & $0.850651$ & $0.381966$ & 1 & $0.618034$ & $1.61803$ & $1$ \\
$A_1$ & $2$ & $\tfrac{1}{4}$ & $0.707107$ & $1.0$ & 1 & $1.0$ & $2.0$ & $2$ \\
$A_2$ & $3$ & $\tfrac{1}{3}$ & $0.57735$ & $2.0$ & 2 & $1.0$ & $3.0$ & $3$ \\
$G_2$ & $4$ & $\tfrac{2}{5}$ & $0.525731$ & $2.61803$ & 1 & $1.61803$ & $4.32624$ & $7$ \\
$D_4$ & $6$ & $\tfrac{1}{2}$ & $0.5$ & $3.0$ & 3 & $1.0$ & $8.0$ & $8$ \\
$F_4$ & $9$ & $\tfrac{3}{5}$ & $0.525731$ & $2.61803$ & 1 & $1.61803$ & $16.0689$ & $26$ \\
$E_6$ & $12$ & $\tfrac{2}{3}$ & $0.57735$ & $2.0$ & 2 & $1.0$ & $27.0$ & $27$ \\
$E_7$ & $18$ & $\tfrac{3}{4}$ & $0.707107$ & $1.0$ & 1 & $1.0$ & $56.0$ & $56$ \\
$\Ehalf$ & $24$ & $\tfrac{4}{5}$ & $0.850651$ & $0.381966$ & 1 & $0.618034$ & $92.2279$ & $57$ \\
$E_8$ & $30$ & $\tfrac{5}{6}$ & $1.0$ & $0$ & 0 & -- & $133.585$ & -- \\
$E_8'$ & $-36$ & $\tfrac{6}{5}$ & $-0.850651$ & $0.381966$ & 1 & $-0.618034$ & $-1103.5$ & $682$ \\
\hline
\end{tabular}
\end{center}
\label{tab:cs1}
\end{table}

\subsection{Positive integral dual Coxeter numbers}
For $H$ a positive integer, set $m=H+6$. The grade-one vacuum
coefficient $10m-122+360/m$ is integral exactly at the eighteen
divisors $m>6$ of $360$ [Cv77].

\begin{sproposition}\label{prop:integrality}
Among these eighteen parameters, exactly
\[
 m=8,9,10,12,15,18,24,30,36
\]
have a nonnegative integral unit-leading vacuum series. At the eight Lie
members these are the level-one affine characters; $m=30$ gives the
$c=38/5$ pair associated with $\Ehalf$. Their physical non-vacuum
characters, where present, also have nonnegative integral coefficients.
The other nine parameters already have a nonintegral vacuum coefficient
by grade four.
\end{sproposition}

\section{The level-one pairing and its refinements}\label{sec:e8}

In $(A_1)_1\times(E_7)_1\subset(E_8)_1$, the product
$(\mathbf 2,\mathbf{56})$ accounts for the $112$ currents outside the two
adjoints, with conformal weight $1/4+3/4=1$. The sum of the two
Sugawara stress tensors gives the $E_8$ grading.

The pairs $(A_2,E_6)$, $(G_2,F_4)$ and $(D_4,D_4)$ likewise embed
conformally at level one [DG], with $G_2\times F_4$ giving an example
below maximal rank. On the exceptional line $h=h_\Fund=H/(H+6)$, so
the complementary point $\widetilde H=36/H$ has weight $1-h$.
The character equation gives a bilinear identity for both the Lie and
virtual pairs.

\begin{stheorem}\label{prop:e8}
Let $h\notin\mathbb Z$, $\theta=q\,d/dq$, and let
\[
 f_\pm(h)=q^{1/12\pm h/2}(1+O(q))
\]
be the unit-leading solutions of
\[
 \theta^2 f-\frac{E_2}{6}\theta f
 -\left(\frac{h^2}{4}-\frac1{144}\right)E_4 f=0.
\]
Then, as an identity of convergent Frobenius series near the cusp,
\begin{equation}\label{eq:e8-universal}
 f_-(h)f_-(1-h)+K(h)f_+(h)f_+(1-h)
 =\frac{E_4}{\eta^8}=j^{1/3},\qquad
 K(h)=\frac{12(6h-1)(5-6h)}{h(1-h)}.
\end{equation}
Here $j=E_4^3/\eta^{24}$, and its cube root is taken with leading term $q^{-1/3}$.
Writing $d(h)=2(6h-1)(5h+1)/(1-h)$ and $c(h)=12h-2$, one also has
\begin{equation}\label{eq:e8}
 c(h)+c(1-h)=8,\qquad d(h)+d(1-h)+K(h)=248,
 \qquad \frac{6h}{1-h}+K(h)\frac{h}{12h-2}=30,
\end{equation}
where the last equality is understood as a rational identity.
\end{stheorem}

For the seven pairs used here, the conversion from unit-leading solutions
to the physical or specified virtual characters gives
\begin{equation}\label{eq:e8char}
 \chi^{E_8}_0=\chi_0\tilde\chi_0+N\chi_\Fund\tilde\chi_\Fund
 =q^{-1/3}(1+248q+4124q^2+34752q^3+\cdots).
\end{equation}
Here $K=N\dim\Fund\dim\tilde\Fund$ has the following values:
\[
\begin{gathered}
\text{\small Level-one pairs, with $H=h^\vee$ of the first member and $\lambda=-6/H$.}\\[3pt]
\begin{array}{c|ccccccc}
 (\fg,\tilde\fg)&(A_1,E_7)&(A_2,E_6)&(G_2,F_4)&(D_4,D_4)&
 (\LY,\Ehalf)&(\mathrm{triv.},E_8)&(\LY',E_8')\\ \hline
 H&2&3&4&6&3/2&6/5&-1\\
 h_\Fund&1/4&1/3&2/5&1/2&1/5&1/6&-1/5\\
 K&112&162&182&192&57&0&682
\end{array}
\end{gathered}
\]
At $h=1/6$, $f_-=1$ and the second product has coefficient zero.

The last three columns are character identities with the stated
conventions. They carry no assertion of a conformal embedding.

\subsection{The magic coset and \texorpdfstring{$\det\Phi=1$}{det Phi = 1}}

The magic-triangle construction of [LS] uses the effective Lee--Yang and
$M(3,5)$ functions as two of its atoms. Write
$LY_0=q^{-1/60}G(q)$, $LY_1=q^{11/60}H(q)$, and denote the four
ordinary $M(3,5)$ characters by $M_h$, with
$h=0,-1/20,1/5,3/4$. Their effective ordering puts $M_{-1/20}$ first.
The character identities are
\begin{align}
 \chi^{(A_1)_1}_0&=LY_0M_{-1/20}+LY_1M_{3/4},\nonumber\\
 \chi^{(A_1)_1}_{1/2}&=LY_0M_{1/5}+LY_1M_0.\label{eq:flav0}
\end{align}
The subscript $1/2$ denotes spin.
With
\[
 \Phi=\begin{pmatrix}M_{-1/20}&M_{3/4}\\M_{1/5}&M_0\end{pmatrix},
\]
the two row-vector relations have opposite matrix orientations:
\begin{align}
 (\chi^{\Ehalf}_0,\chi^{\Ehalf}_\Fund)
   &=(\chi^{E_7}_0,\chi^{E_7}_{56})\Phi,\nonumber\\
 (\theta_{0,1},\theta_{1,1})/\eta
   &=(LY_0,LY_1)\Phi^t.\label{eq:flavPhi}
\end{align}
The first is Kawasetsu's character decomposition [Ka, Section~3.2,
equations (7)--(8)]. Its magic-coset interpretation is discussed in [LS].

\begin{stheorem}\label{thm:detPhi}
$\det\Phi=M_{-1/20}M_0-M_{3/4}M_{1/5}=1$.
\end{stheorem}

\subsection{The Lee--Yang atom and \texorpdfstring{$\mathfrak{osp}(1|2)_1$}{osp(1|2) at level one}}

The affine superalgebra $\mathfrak{osp}(1|2)$ has superdimension $3-2=1$
and dual Coxeter number $3/2$. At level one its central charge is $2/5$
and its two untwisted integrable highest-weight modules have conformal
weights $0,1/5$. Their specialized supercharacters give the effective
Lee--Yang functions [KW, CKLR]; this interpretation is also used in [LSW1].
Its even affine subalgebra is $(\mathfrak{sl}_2)_1$, with Virasoro coset
$M(3,5)$ of central charge $-3/5$.

\begin{sproposition}\label{thm:osp}
Let $y=e^{2\pi iz}$ couple to $J_3$, with doublet charges $\pm1/2$, and set
\[
 \theta_{0,1}(\tau,y)=\sum_{j\in\mathbb Z}q^{j^2}y^j,
 \qquad \theta_{1,1}(\tau,y)=\sum_{j\in\mathbb Z+1/2}q^{j^2}y^j.
\]
With even vacuum and even highest-weight doublet, the supercharacters are
\begin{align}
 \widetilde{LY}_0(\tau,y)&=
  (M_0\theta_{0,1}(\tau,y)-M_{3/4}\theta_{1,1}(\tau,y))/\eta,\nonumber\\
 \widetilde{LY}_1(\tau,y)&=
  (M_{-1/20}\theta_{1,1}(\tau,y)-M_{1/5}\theta_{0,1}(\tau,y))/\eta.
 \label{eq:ospchar}
\end{align}
Their leading terms are
\begin{align}
 \widetilde{LY}_0&=q^{-1/60}\bigl[1+
 (y+1+y^{-1}-y^{1/2}-y^{-1/2})q\nonumber\\
 &\hspace{35mm}+(y+3+y^{-1}-2y^{1/2}-2y^{-1/2})q^2+\cdots\bigr],\nonumber\\
 \widetilde{LY}_1&=q^{11/60}\bigl[y^{1/2}-1+y^{-1/2}
 +(2y^{1/2}-2+2y^{-1/2}-y-y^{-1})q+\cdots\bigr].
 \label{eq:osplead}
\end{align}
In the vacuum module the half-integral spins are odd; in the fundamental
module the doublet is even and the singlet odd. At $y=1$ these are
$q^{-1/60}G(q)$ and $q^{11/60}H(q)$.
\end{sproposition}

The theta functions have elliptic index $1/4$ in the stated $J_3$
coordinate: $z\to z+\tau$ multiplies them by $q^{-1/4}y^{-1/2}$
and exchanges them. The index would be one for a variable coupled to
$2J_3$. Modular closure of affine supercharacters can require additional
spin structures; we make no claim that these two untwisted
supercharacters alone form a closed Jacobi vector at general $z$.

Matrix inversion, now with the $M(3,5)$ functions neutral, gives
\begin{align}
 \chi^{(A_1)_1}_0(\tau,y)
   &=\widetilde{LY}_0M_{-1/20}+\widetilde{LY}_1M_{3/4},\nonumber\\
 \chi^{(A_1)_1}_{1/2}(\tau,y)
   &=\widetilde{LY}_0M_{1/5}+\widetilde{LY}_1M_0,\nonumber\\
 \chi^{E_8}(\tau,z_7,y)
   &=\widetilde{LY}_0(\tau,y)\chi^{\Ehalf}_0(\tau,z_7)
    +\widetilde{LY}_1(\tau,y)\chi^{\Ehalf}_\Fund(\tau,z_7).
 \label{eq:e8osp}
\end{align}

\subsection{The positive fermionic form}

A second refinement distributes the charge between both factors and has
nonnegative coefficients. Let $(q)_m=\prod_{i=1}^m(1-q^i)$, with
$(q)_0=1$. Define the following raw series, with the fractional vacuum
powers of $q$ removed:
\begin{align}
 G(q,y)&=\sum_{k\ge0}\frac{q^{k^2}y^{-k}}{(q)_k},&
 H(q,y)&=\sum_{k\ge0}\frac{q^{k^2+k}y^{-k}}{(q)_k},\nonumber\\
 A=\tilde M_{-1/20}&=\sum_{n\ge0}\frac{q^{n^2}y^n}{(q)_{2n}},&
 B=\tilde M_{3/4}&=\sum_{n\ge0}\frac{q^{n^2+2n}y^n}{(q)_{2n+1}},\nonumber\\
 C=\tilde M_{1/5}&=\sum_{n\ge0}\frac{q^{n^2+n}y^{n+1/2}}{(q)_{2n+1}},&
 D=\tilde M_0&=\sum_{n\ge0}\frac{q^{n^2+n}y^{n-1/2}}{(q)_{2n}}.
 \label{eq:fermflav}
\end{align}
At $y=1$ these are the Rogers--Ramanujan and Rogers--Slater forms
[Sl]; the four $M(3,5)$ identifications, including their vacuum powers,
are also displayed in [Ka, Section~3.2]. The negative charges in $G,H$
are compatible with the principal-subspace grading [FS].

\begin{slemma}\label{lem:durfee}
For every integer $r$,
\begin{equation}\label{eq:durfee}
 \frac1{(q)_\infty}=
 \sum_{\substack{k\ge0\\b=2k+r\ge0}}
  \frac{q^{kb}}{(q)_k(q)_b}
 +\sum_{\substack{k\ge0\\b=2k+r\ge-1}}
  \frac{q^{(k+1)(b+1)}}{(q)_k(q)_{b+1}}.
\end{equation}
\end{slemma}

\begin{sproposition}\label{prop:fermflav}
Define normalized affine characters by
\begin{align*}
 \widehat\chi_0&=q^{1/24}\chi^{(A_1)_1}_0(q,y)
  =\frac{\sum_{j\in\mathbb Z}q^{j^2}y^j}{(q)_\infty},\\
 \widehat\chi_{1/2}&=q^{-5/24}\chi^{(A_1)_1}_{1/2}(q,y)
  =\frac{\sum_{j\in\mathbb Z+1/2}q^{j^2-1/4}y^j}{(q)_\infty}.
\end{align*}
Then, to all orders in $\mathbb Z[y^{\pm1/2}][[q]]$,
\begin{equation}\label{eq:flavferm}
 \widehat\chi_0=GA+qHB,\qquad \widehat\chi_{1/2}=GC+HD.
\end{equation}
\end{sproposition}

\begin{sproposition}\label{prop:flavdet}
The series in \eqref{eq:fermflav} satisfy the all-orders identity
\begin{equation}\label{eq:flavdety}
 AD-qBC=y^{-1/2}.
\end{equation}
\end{sproposition}

The fugacity shifts are
\begin{equation}\label{eq:flavflow}
 A(q,qy)=y^{1/2}D(q,y),\qquad
 C(q,qy)=q^{1/2}y^{1/2}B(q,y),\qquad G(q,y/q)=H(q,y).
\end{equation}
These statements about the displayed sums do not assert closure of
their four-component span under a Jacobi group action.

Normalize the $E_7$ characters by
$\widehat\chi^{E_7}_0=q^{7/24}\chi^{E_7}_0$ and
$\widehat\chi^{E_7}_{56}=q^{-11/24}\chi^{E_7}_{56}$.
The positive $\Ehalf$ refinement is
\begin{align}
 \chi^{\Ehalf}_0(q,y)
 &=q^{-19/60}\bigl(\widehat\chi^{E_7}_0 A
       +q\widehat\chi^{E_7}_{56}C\bigr)\nonumber\\
 &=q^{-19/60}\bigl[1+(133+56y^{1/2}+y)q
       +(1673+1024y^{1/2}+134y)q^2+\cdots\bigr],\nonumber\\
 \chi^{\Ehalf}_\Fund(q,y)
 &=q^{29/60}\bigl(\widehat\chi^{E_7}_0 B
       +\widehat\chi^{E_7}_{56}D\bigr)\nonumber\\
 &=q^{29/60}\bigl[56y^{-1/2}+1+(968y^{-1/2}+134)q+\cdots\bigr].
 \label{eq:e75flav}
\end{align}

The lowest pieces in the $E_7$ grading are $133_0+56_{1/2}+1_1$
and $1_0+56_{-1/2}$ [Ka].

The two refinements therefore have different meanings. In
\eqref{eq:e8osp} the Cartan variable belongs to the genuine affine
superalgebra and the $M(3,5)$ factors are neutral. In
\eqref{eq:flavferm} it is a positive charge grading shared between
the factors.

\section{The level-two equation}\label{sec:level2}
The indicial roots fix the modular coefficients up to one multiple
of the cusp form $\Delta$ at weight twelve. The grade-one vacuum
coefficient fixes this multiple in the equation of Lee, Sun and
Wang [LSW1, Appendix~I].

With $H=h^\vee$, put
\[
 c_2=\frac{4(H+1)(5H-6)}{(H+2)(H+6)},\qquad
 d_g=\frac{2(H+1)(5H-6)}{H+6}.
\]
The labels $1,\fg,Y_2^*,2\Lambda,\Fund,F_{8,0}$ specify the candidate weights
$h_0=0$ and
\be h_\fg&=&\frac{H}{H+2},\qquad h_{Y_2^*}=\frac{5H-6}{3(H+2)},\qquad h_{2\Lambda}=\frac{13H^2-6H+216}{6(H+2)(H+6)},\nn\\
    h_\Fund&=&\frac{H(H+1)}{(H+2)(H+6)},\qquad h_{F_{8,0}}=\frac{5H(H+3)}{3(H+2)(H+6)} .
\label{eq:l2h}\ee
The label $2\Lambda$ here denotes the exponent imposed by the six-exponent
Wronskian condition; it need not be the conformal weight of the actual representation
$V(2\Lambda)$ at a specialization. Below $\mathcal Q_{\fg}$ is the left factor of the order-six operator after factoring off the physical character equation on the right.

\begin{sproposition}\label{prop:l2}
For finite $H\notin\{0,-2,-6\}$, equivalently finite $\l\notin\{0,1,3\}$ under $\l=-6/H$, there is a unique monic equation of the form
\be \Bigl[D^6+\mu_1E_4D^4+\mu_2E_6D^3+\mu_3E_4^2D^2+\mu_4E_4E_6D+\mu_5E_4^3+\mu_6E_6^2\Bigr]\chi=0,
\label{eq:l2mlde}\ee
where $D^n=D_{2n-2}\cdots D_2D_0$ and $D_k=q\partial_q-\frac k{12}E_2$,
whose indicial roots are $\alpha_i=h_i-c_2/24$ and for which the coefficient of
$q^{\alpha_0+1}$ vanishes on $q^{\alpha_0}(1+d_gq+O(q^2))$.
Its coefficients $\mu_i$ belong to $\mathbb Q(\l)$.
At each of $A_1,A_2,G_2,D_4,F_4,E_6,E_7,E_8$, every unflavoured level-two WZW
character satisfies this equation.  The physical character-space dimensions are,
respectively, $3,4,4,5,5,6,6,3$.
\end{sproposition}

\begin{table}[!htbp]
\caption{Level-two central charge and candidate conformal weights in $H=h^\vee$,
with $\lambda=-6/H$ and vacuum weight $h_0=0$. The lower panel gives the
distinct physical weights and exact left factor $\mathcal Q_{\fg}$ at each
ordinary member. Its input weight is $2n$, where $n$ counts the physical
weights and $D_k^{[j]}=D_{k+2j-2}\cdots D_k$.}
\centering
{\small
\renewcommand{\arraystretch}{1.7}
\setlength{\tabcolsep}{8pt}
\begin{tabular}{@{}c c @{\qquad\qquad} c c@{}}
\hline
Quantity & Value in $H$ & Quantity & Value in $H$ \\ \hline
$c$ & $\frac{4(H+1)(5H-6)}{(H+2)(H+6)}$ & $h_{2\Lambda}$ & $\frac{13H^2-6H+216}{6(H+2)(H+6)}$ \\
$h_{\fg}$ & $\frac{H}{H+2}$ & $h_{\Fund}$ & $\frac{H(H+1)}{(H+2)(H+6)}$ \\
$h_{Y_2^*}$ & $\frac{5H-6}{3(H+2)}$ & $h_{F_{8,0}}$ & $\frac{5H(H+3)}{3(H+2)(H+6)}$ \\
\hline
\end{tabular}\par}
\medskip
\small
\renewcommand{\arraystretch}{1.5}
\begin{tabular}{c c c l l}
\hline
$\fg$ & $H$ & $n$ & physical weights & $\mathcal Q_{\fg}$ \\
\hline
$A_1$ & $2$ & $3$ & $0,\frac3{16},\frac12$ &
$D_6^{[3]}-\frac{587}{2304}E_4D_6-\frac{407}{55296}E_6$ \\
$A_2$ & $3$ & $4$ & $0,\frac4{15},\frac35,\frac23$ &
$D_8^{[2]}-\frac{11}{150}E_4$ \\
$G_2$ & $4$ & $4$ & $0,\frac13,\frac23,\frac79$ &
$D_8^{[2]}-\frac1{48}E_4$ \\
$D_4$ & $6$ & $5$ & $0,\frac7{16},\frac34,\frac{15}{16},1$ & $D_{10}$ \\
$F_4$ & $9$ & $5$ & $0,\frac6{11},\frac9{11},\frac{12}{11},\frac{13}{11}$ & $D_{10}$ \\
$E_6$ & $12$ & $6$ & $0,\frac{13}{21},\frac67,\frac{25}{21},\frac97,\frac43$ & $1$ \\
$E_7$ & $18$ & $6$ & $0,\frac{57}{80},\frac9{10},\frac{21}{16},\frac75,\frac32$ & $1$ \\
$E_8$ & $30$ & $3$ & $0,\frac{15}{16},\frac32$ &
$D_6^{[3]}-\frac{6683}{36864}E_4D_6+\frac{189475}{3538944}E_6$ \\
\hline
\end{tabular}
\label{tab:l2physical}
\end{table}

\subsection{Grade two as a separate test}
Let $p(x)=\prod_i(x-\alpha_i)$ be the indicial polynomial.
Write $M_2^{(0)}$ for the vacuum coefficient at grade two obtained
from \eqref{eq:l2mlde} and $R_2^{(0)}=d_g(d_g+3)/2$ for the
continued current count.

\begin{sproposition}\label{prop:MR}
On the domain $\l\ne0,1,3$, $p(\alpha_0+2)\ne0$, set
\begin{align*}
 P(\l)&=(1+\l)(2+\l)(3+\l)(4+\l)(1+2\l)(3+2\l)\\
 &\hspace{1.5em}\cdot(1+3\l)(2+3\l)(1+4\l)(1+5\l),\\
 B(\l)&=\l^2(1-\l)^3(3-\l)(3-2\l)(1-3\l)\\
 &\hspace{1.5em}\cdot(2\l^2+17\l+1)(4\l^2-15\l+6)(4\l^2-11\l+2).
\end{align*}
Then the exact rational identity is
\begin{equation}
 M^{(0)}_2-R^{(0)}_2=-\frac{45(5+\l)(6-\l)P(\l)}{B(\l)}.
\label{eq:MminusR}
\end{equation}
The numerator and denominator are coprime.  Consequently $M^{(0)}_2=R^{(0)}_2$
holds at precisely
\begin{equation}
 \l\in\left\{6,-5,-4,-3,-2,-\frac32,-1,-\frac23,-\frac12,
                   -\frac13,-\frac14,-\frac15\right\}.
\label{eq:l2zeros}
\end{equation}
All twelve values lie in the stated domain.  This is a classification of the
grade-two equality, not a sufficiency criterion for the existence of a conformal theory.
\end{sproposition}

\subsection{The intermediate Hecke image}

At $\Ehalf$, Duan, Lee and Sun computed the $\mathsf T_{19}$ image,
its modular $S$-matrix and its sixth-order equation
[DLS, Section~7.1, Eqs.~(7.2)--(7.4)]. They proposed interpreting these
functions as the level-two characters of $\Ehalf$.

\begin{sproposition}\label{prop:l2hecke}
At $\l=-4$, the three characters of the effective $M(2,7)$ model satisfy
\eqref{eq:l2mlde}. At $\l=-\frac14$, its six solutions with leading
coefficients $(1,190,2640,1520,57,1045)$ are precisely the components of
$\mathsf T_{19}M_{\rm eff}(2,13)$, reordered as
$(0,\fg,Y_2^*,2\Lambda,\Fund,F_{8,0})$. All their Fourier coefficients
are integers.
At $\l=6,-5$, the constant function $1$ is a solution.
\end{sproposition}

In the character normalization of Proposition~\ref{prop:l2hecke} put $s_j=\sin(j\pi/13)$.
The intermediate-point matrix, given in [DLS, Eq.~(7.3)], is
\be
 S^{(2)}=\frac2{\sqrt{13}}
 \begin{pmatrix}
 s_3&s_6&s_4&s_1&s_5&s_2\\
 s_6&-s_1&-s_5&s_2&s_3&-s_4\\
 s_4&-s_5&s_1&s_3&-s_2&s_6\\
 s_1&s_2&s_3&s_4&-s_6&-s_5\\
 s_5&s_3&-s_2&-s_6&-s_4&s_1\\
 s_2&-s_4&s_6&-s_5&s_1&-s_3
 \end{pmatrix}.
\label{eq:l2E75}\ee
It is symmetric and satisfies $(S^{(2)})^2=1$. Its vacuum entry is
$2s_3/\sqrt{13}$, and its normalized vacuum row is
$(1,s_6/s_3,s_4/s_3,s_1/s_3,s_5/s_3,s_2/s_3)$.
The exact Galois statement for the full modular representation uses
conductor $156$: before reordering, it is the Frobenius image
$\zeta_{156}\mapsto\zeta_{156}^{115}$, where
$19\cdot115\equiv1\pmod{156}$ [HW]. Specifying only absolute values
or an action on $\zeta_{13}$ loses the signs and the $T$ convention.
The construction gives modular functions; it does not by itself construct
an intermediate affine vertex algebra or prove nonnegative coefficients
at every grade. The independent recursion checks nonnegativity through
$q^{60}$.

\subsection{Coset central charges and signed character identities}

The diagonal central-charge difference is the rational identity
\be 2c(1)-c(2)=1-\frac6{p(p+1)},\qquad
 p=\frac{2(\hv+6)}{\hv-6}=\frac{2(1-\l)}{1+\l}.
\label{eq:cosetp}\ee
For $E_8,E_7,E_6,F_4$, the values $p=3,4,6,10$ give the central charges
of the unitary minimal models; at $D_4$ the limit gives $c=1$.
For $A_1,A_2,G_2$, negative $p$ gives the charge of $M(|p|,|p|-1)$.
Equality of central charges alone does not identify a coset algebra or
exclude an extension of its Virasoro subalgebra. With the formal Kac
weight $h_{r,s}=(((p+1)r-ps)^2-1)/(4p(p+1))$, one also has
\[
 \begin{gathered}
 h_g(2)=1-h_{1,2},\qquad h_Y(2)=2-h_{1,3},\\
 h_F(2)=h_F(1)-h_{p/2,p/2},\qquad
 h_{F_{8,0}}(2)=h_F(1)+1-h_{p/2,p/2-1},\qquad
 2h_F(1)=h_{3,1}.
 \end{gathered}
\]
These identities impose necessary conditions on a proposed branching rule.

At $\Ehalf$, the difference is $38/65$, the central charge of $M(10,13)$.
Write $v_{r,s}$ for its ordinary irreducible Virasoro characters, with
$h_{r,s}=((13r-10s)^2-9)/520$. Let $f_0,f_F$ be the level-one
functions with leading coefficients $1,57$, and let $g_X$ denote the
six level-two functions of Proposition~\ref{prop:l2hecke}, with their
stated leading coefficients. Thus dimensions are included in $f$ and $g$.

\begin{sproposition}\label{prop:signedcoset}
Put
\[
 (X_1,\ldots,X_{12})=(0,g,Y,2\Lambda,F_{8,0},F,F,F_{8,0},2\Lambda,Y,g,0),
 \qquad
 \epsilon_s=\begin{cases}-1&X_s=F,F_{8,0},\\1&\text{otherwise}.
 \end{cases}
\]
As identities of holomorphic functions on the upper half-plane,
\be
 f_0^2=\sum_{s=1}^{12}\epsilon_s g_{X_s}v_{1,s},\qquad
 f_F^2=\sum_{s=1}^{12}\epsilon_s g_{X_s}v_{3,s},\nn\\
 f_0f_F=g_Fv_{5,6}+g_{F_{8,0}}v_{5,5}-g_{2\Lambda}v_{5,4}
             -g_Yv_{5,3}-g_gv_{5,2}-g_0v_{5,1}.
\label{eq:cosetE75}\ee
\end{sproposition}

These signed identities concern characters and carry no assumption of
positive branching multiplicities.

\section{Level three and the exceptional pairing}\label{sec:level3}

Table~\ref{tab:l3data} gives the twelve rational conformal weights of
Lee, Sun and Wang [LSW1]. With $H=h^\vee$, the Sugawara weight at an
ordinary member is $h_\mu=C_2(\mu)/[2(H+3)]$. For the tabulated family write
\[
 c(H)=\frac{6(H+1)(5H-6)}{(H+3)(H+6)},\qquad
 \alpha_i(H)=h_i(H)-\frac{c(H)}{24}.
\]
Their sum is $\sum_i\alpha_i=23/3$, so the formal twelve-component
Wronskian index is $\ell=6(11-23/3)=20$. The member spaces have the
following dimensions and indices:
\begin{center}
\begin{tabular}{c|rrrrrrrr}
$\fg$ & $A_1$ & $A_2$ & $G_2$ & $D_4$ & $F_4$ & $E_6$ & $E_7$ & $E_8$\\\hline
integrable modules & 4 & 10 & 6 & 24 & 9 & 20 & 12 & 5\\
independent characters $n$ & 4 & 6 & 6 & 9 & 9 & 12 & 12 & 5\\
physical index $\ell$ & 0 & 2 & 2 & 8 & 8 & 20 & 20 & 0
\end{tabular}
\end{center}
Here characters related by finite Dynkin-diagram automorphisms coincide.

\subsection{The differential operators}

Let $\mathcal D^{(j)}=\mathcal D_{2j-2}\cdots\mathcal D_0$, with
$\mathcal D_w=q\partial_q-wE_2/12$ and $\mathcal D^{(0)}=1$.
The general level-three equation has the form
\be
 \mathcal L_H=\sum_{j=0}^{12}F_{64-2j}(H;E_4,E_6)\mathcal D^{(j)},
 \qquad F_{64-2j}\in M_{64-2j}(\mathrm{SL}_2(\mathbb Z)).
 \label{eq:l3operator}
\ee
Here the coefficients of the modular forms are rational functions of $H$.

In this section $F_w$ denotes a modular form of weight $w$.
The files in \path{anc/levelthree_data/} give the resolution terms and the three specialized operators. Proposition~\ref{prop:l3univ} specifies the normalization.

\begin{sproposition}\label{prop:l3}
At $H=12$ and $18$, the archived operators \eqref{eq:l3operator}
annihilate every level-three affine $E_6$ and $E_7$ character,
respectively, to all orders. At $E_8$ the five characters satisfy
\be
 \left(\mathcal D^{(5)}-\frac{521}{396}E_4\mathcal D^{(3)}
 +\frac{9187}{8712}E_6\mathcal D^{(2)}
 -\frac{436243}{1724976}E_4^2\mathcal D^{(1)}
 -\frac{626603}{39135393}E_4E_6\right)\chi=0.
 \label{eq:l3E8}
\ee
\end{sproposition}

For both order-twelve member operators, the coefficients satisfy $F_{42}=-\mathcal D_{40}F_{40}$ and
$F_{40}=\kappa E_4\Delta^3P_3(j)$, where $P_3$ is monic and $\kappa\ne0$.
Writing $P_3(j)=j^3+a_2j^2+a_1j+a_0$, the coefficients are
\be E_7:&& a_2=\tfrac{4922167953942024}{45726443081},\qquad
        a_1=-\tfrac{2530627915091863285724352}{3602923629681233},\nn\\
     && a_0=-\tfrac{540576899445582501114781248}{3602923629681233};\nn\\
 E_6:&& a_2=\tfrac{40259821366769}{229574592},\qquad
        a_1=-\tfrac{71661644938568788835}{53261305344},\nn\\
     && a_0=-\tfrac{263375644226373907049}{2508684672},\label{eq:l3P3}\ee

These relations also hold for the Ramond specialization at $H=24$
below. At all three points the cubic has three simple roots distinct
from $0$ and $1728$. Together with the simple $E_4$ zero at
$e^{2\pi i/3}$ they give the weighted zero count $3+1/3=\ell/6$.
These assertions about the zeros are specific to the three specializations.

\subsection{Finite data and the obstruction to holomorphy}

The $37$ resolution terms use two normalizations. The
bosonic entries are raw signed dimensions, whereas the fermionic entries
are divided by $\dim\Fund$. To obtain a series normalized to have
constant coefficient one, each entry must be divided by the top
dimension in the same convention. If $t_{i,d}(H)$ denotes this corrected
ratio, the finite seed coefficients are
\be
 a_{i,n}(H)=p_n(D(H))+\sum_{1\le d\le n}t_{i,d}(H)p_{n-d}(D(H)),
 \qquad D(H)=\frac{2(H+1)(5H-6)}{H+6},
 \label{eq:l3seeds}
\ee
where $\sum p_n(D)q^n=\prod_{m\ge1}(1-q^m)^{-D}$.

The available positive grades are
\begin{center}
\begin{tabular}{c|rrrrrrrrrr}
$i$ & $1$ & $\fg$ & $Y_2^*$ & $X_2$ & $C^*$ & $\Fund$ & $F_{8,0}$ & $F_{12,2}$ & $F_{18,0}$ & $F_{20,0}$\\\hline
highest grade & 7 & 6 & 5 & 5 & 4 & 5 & 5 & 4 & 4 & 3
\end{tabular}
\end{center}
They provide $48$ positive-grade coefficients. The additional input
$a_{2\Lambda,1}=D(H)$ supplies the forty-ninth; for $3\Lambda$ only
the exponent and normalized constant coefficient are used.

\begin{sproposition}\label{prop:l3univ}
Over $\mathbb Q(H)$ there is a unique operator of the form
\eqref{eq:l3operator}, with coefficient of $E_4^{10}\mathcal D^{(12)}$
equal to one, that annihilates the twelve prescribed truncated series
to their specified orders. Its specialization is regular at $H=12,18,24$
and equals the corresponding operator in the accompanying data.
\end{sproposition}

Write $A_m$ for the vacuum coefficients after removing $q^{-c/24}$,
and $b_m$ for the coefficients of $\chi_\Fund$ after removing
$(\dim\Fund)q^{h_\Fund-c/24}$.
At level three the first null occurs at grade four in the vacuum and
at grade three in the fundamental. Thus $A_m=p_m(D)$ for $m\le3$,
$A_4=p_4(D)-\dim V(4\theta)$, and
\[
 b_1=D,\qquad b_2=\frac{D(D+3)}2,\qquad
 b_3=\frac{D(D+1)(D+8)}6-
 \frac{(H)_3(2H/3)_3(5H/6)_3}
      {6(1+H/3)_3(1+H/6)_3}.
\]
The subtraction is the $k=3$ case of \eqref{eq:firstnull-intro}. The vacuum resolution supplies $A_1,\ldots,A_7$
as rational functions of $H$ through \eqref{eq:l3seeds}.
The first prediction is $A_8$.
\begin{center}
\begin{tabular}{@{}lrrr@{}}
\toprule
 & $E_6$ & $E_7$ & $H=24$ (Ramond)\\\midrule
$A_8$ & $5\,765\,865\,534$ & $114\,955\,423\,189$ & $780\,032\,651\,330$\\
$b_3$ & $60\,866$ & $250\,857$ & $631\,810$\\
$b_6$ & $55\,109\,756$ & $502\,412\,345$ & $2\,011\,226\,425$\\
\bottomrule
\end{tabular}
\end{center}

At $E_6$ and $E_7$, the same operator is determined when the five
positive-grade fundamental inputs are replaced by the five vacuum
coefficients $A_8,\ldots,A_{12}$. At $H=24$ the basis is the Ramond
family in Appendix~\ref{app:ramond-span}, as proposed by Sun [Su24].

\begin{sproposition}\label{prop:l3-obstruction}
Among the regular specializations of the family of
Proposition~\ref{prop:l3univ}, only finitely many admit twelve
independent solutions holomorphic on $\HH$. At $H=13$ the equation
has nontrivial local monodromy at $\rho=e^{2\pi i/3}$.
\end{sproposition}

For $A=[E_4E_6^6]F_{40}$, $B=[E_6^7]F_{42}$ and $A F_{40}(i\infty)\ne0$,
the local exponents at $\rho$ are $0,1,\ldots,10,11+3B/A$.
A full holomorphic basis requires $3B/A\in\{1,4,7,10\}$.
This necessary condition applies to the specified rational family.

\subsection{A pairing at unequal levels}

Equal quantum dimensions pair the five sectors of $(E_8)_3$ and $(F_4)_2$.
Write $\mu_m$ for the sector in column $m$ in each theory. The entries
give their ground-state dimensions.
\[
\begin{array}{c|rrrrr}
 m&1&2&3&4&5\\\hline
 (E_8)_3&1&147250&30380&248&3875\\
 (F_4)_2&1&52&324&273&26
\end{array}
\]
In both models the quantum dimensions are
$d_m=\sin(m\pi/11)/\sin(\pi/11)$.

Here $m=1$ denotes the vacuum. In the same order, the conformal
weights multiplied by eleven are $(0,24,20,10,16)$ at $(E_8)_3$
and $(0,9,13,12,6)$ at $(F_4)_2$. The sums are multiples of eleven,
so the corresponding ribbon twists $e^{2\pi i h_m}$ are inverse.

\newpage
\begin{sproposition}\label{prop:e8f4-fusion}
In the order above, the two WZW theories have the same $S$-matrix,
\[
 S_{\mu_m,\mu_n}=\frac{2}{\sqrt{11}}\,(-1)^{(m-1)(n-1)}
       \sin\frac{mn\pi}{11},\qquad 1\le m,n\le5.
\]
Their fusion products are multiplicity-free and in either theory satisfy
\[
 \mu_m\boxtimes\mu_n
 =\bigoplus_{\substack{|m-n|<t<m+n\\t\equiv m+n-1\pmod 2}}
       \mu_{\min(t,11-t)} .
\]
\end{sproposition}

The character matrices satisfy
$T^{E_8}T^{F_4}=e^{-2\pi i/3}I$, since the central charges sum to $32$.
Here $T$ includes the usual central-charge phase.

Fuchs and van Driel identified the exceptional fusion rings [FvD], as
recorded by Gannon [Ga, Thm.~5.1]. Ardonne and Slingerland [AS, Table~2]
identify both with the even-weight fusion ring of $SU(2)_9$.
Lan, Kong and Wen [LKW, Table~XIII] also tabulate the two orientations.

\begin{scorollary}\label{cor:e8f4-ribbon}
Let $\mathcal C(\mathfrak g,k)$ be the WZW ribbon category and let
$\mathcal D=SU(2)_9^{\mathrm{even}}$ be the subcategory of integer spins.
With $\theta_\mu=e^{2\pi i h_\mu}$, the pairing of
Proposition~\ref{prop:e8f4-fusion} is realized by ribbon equivalences
\[
 \mathcal C(F_4,2)\simeq\mathcal D,\qquad
 \mathcal C(E_8,3)\simeq\mathcal D^{\mathrm{rev}}.
\]
\end{scorollary}

\begin{stheorem}\label{thm:glue-c32}
The affine VOAs $U=L_{E_8}(3,0)$ and $V=L_{F_4}(2,0)$ admit a strongly
rational holomorphic conformal extension $U\otimes V\subset W$ of
central charge $32$. Write $\chi^E_a$ and $\chi^F_b$ for the affine
characters labelled by their ground-state dimensions. Then
\[
\begin{aligned}
 \chi_W={}&\chi^E_1\chi^F_1+\chi^E_{147250}\chi^F_{52}
        +\chi^E_{30380}\chi^F_{324}
        +\chi^E_{248}\chi^F_{273}+\chi^E_{3875}\chi^F_{26}\\
      ={}&\frac{E_4}{\eta^8}(j-692)
       =q^{-4/3}\bigl(1+300q+213904q^2+70570192q^3+O(q^4)\bigr),
\end{aligned}
\]
where $j=E_4^3/\Delta=q^{-1}+744+O(q)$ and $\Delta=\eta^{24}$.
\end{stheorem}

The two affine subalgebras are mutual commutants in $W$.
The orientation in Corollary~\ref{cor:e8f4-ribbon} uses the
odd-level classification [FK, NWZ]. The extension uses the diagonal
algebra and the vertex algebra extension formalism [DMNO, HKL, CKM].
\section{Integral series and the two involutions}\label{sec:line}
\subsection{Unit-leading vacua}\label{sec:l1scan}
Set $h=h_F$, $c=12h-2$, $\alpha=1/12-h/2$, $\mu=h^2/4-1/144$.
For the vacuum $q^\alpha\sum_{n\ge0}a_nq^n$, the MMS recurrence is
\begin{equation}
 n(n-h)a_n=\sum_{j=1}^n
 \bigl(240\mu\sigma_3(j)-4(\alpha+n-j)\sigma_1(j)\bigr)a_{n-j},
 \qquad a_0=1.
\label{eq:vac-recurrence}
\end{equation}

\begin{sproposition}\label{prop:vac-candidates}
For rational $h\ne1$, integrality of $a_1$ is equivalent to
\begin{equation}
 r=\frac{60}{1-h}\in\ZZ\setminus\{0\},\qquad r\mid3600,
 \qquad a_1=r+\frac{3600}{r}-122.
\label{eq:integral-divisor}
\end{equation}
Thus there are only ninety rational $h$ candidates before further
coefficient tests. The value $h=0$ is a limiting parameter, not a finite
$\l$. At $h=1$ no unit-leading log-free vacuum exists.
\end{sproposition}

\begin{stheorem}\label{thm:integral-interval}
For rational $c$ with $0\le c\le20$, the MMS equation has a unit-leading
vacuum with integral coefficients to every order exactly at
\[
\begin{split}
 c\in\{&0,\tfrac25,1,2,\tfrac{14}5,4,\tfrac{26}5,6,7,
        \tfrac{38}5,8,\\
       &12,\tfrac{62}5,13,14,\tfrac{74}5,16,\tfrac{86}5,18,19,
        \tfrac{98}5,20\}.
\end{split}
\]
The first eleven have nonnegative vacuum coefficients. Each of the last
eleven has $a_1<0$; these are integral formal solutions rather than
vacuum characters of a theory with nonnegative state multiplicities.
\end{stheorem}

Removing the restriction on $c$ gives exactly $45$ rational values of
$h$ with an integral unit-leading solution, of which $24$ have
nonnegative coefficients (Appendix~\ref{app:arithmetic}). This counts
one log-free series with a fixed leading coefficient. The infinite
quasi-character families of [CM] allow integral rescalings to clear
denominators.

The four scalar examples used here are
\[
 (c,\chi_0)=(0,1),\quad(8,E_4/\eta^8),\quad
 (12,E_6/\eta^{12}),\quad(20,E_4E_6/\eta^{20}).
\]

\begin{table}[!htbp]
\caption{The eleven additional integral-vacuum points with $10<c\le20$, with
$H=h^\vee$, $\lambda=-6/H$ and $h_\Fund=H/(H+6)$. The table gives the non-vacuum leading coefficient and the character construction. The last two columns give the level-two central charge and the denominator of the grade-two
vacuum coefficient. At $H=-18$ the vacuum recursion is resonant ($h_{Y_2^*}=2$).
All eleven points fail the level-two test.}
\begin{center}\small
\begin{tabular}{|c|c|c|r|r|l|c|r|}\hline
$H$ & $c$ & $h_\Fund$ & $\dim\fg$ & $\dim\Fund$ & origin & $c_2$ & den $a_2^{(2)}$ \\ \hline
$-42$ & $12$ & $\tfrac{7}{6}$ & $-492$ & $0$ & scalar, $E_6/\eta^{12}$ & $\tfrac{123}{5}$ & $18335$ \\
$-36$ & $\tfrac{62}{5}$ & $\tfrac{6}{5}$ & $-434$ & $682$ & $T_{31}\,$LY $=E_8'$ & $\tfrac{434}{17}$ & $17$ \\
$-30$ & $13$ & $\tfrac{5}{4}$ & $-377$ & $1248$ & $T_{13}\,A_1$ & $\tfrac{377}{14}$ & $316$ \\
$-24$ & $14$ & $\tfrac{4}{3}$ & $-322$ & $1701\ (N{=}2)$ & $T_7\,A_2$ & $\tfrac{322}{11}$ & $43$ \\
$-21$ & $\tfrac{74}{5}$ & $\tfrac{7}{5}$ & $-296$ & $3774$ & $T_{37}\,$LY & $\tfrac{592}{19}$ & $1121$ \\
$-18$ & $16$ & $\tfrac{3}{2}$ & $-272$ & $4096\ (N{=}3)$ & $D_4$ polynomial & $34$ & pole \\
$-16$ & $\tfrac{86}{5}$ & $\tfrac{8}{5}$ & $-258$ & $12857$ & $T_{43}\,$LY & $\tfrac{258}{7}$ & $7$ \\
$-15$ & $18$ & $\tfrac{5}{3}$ & $-252$ & $13122\ (N{=}2)$ & $A_2$ polynomial & $\tfrac{504}{13}$ & $29$ \\
$-14$ & $19$ & $\tfrac{7}{4}$ & $-247$ & $26752$ & $T_{19}\,A_1$ & $\tfrac{247}{6}$ & $10282$ \\
$-\tfrac{27}{2}$ & $\tfrac{98}{5}$ & $\tfrac{9}{5}$ & $-245$ & $26999$ & $T_{49}\,$LY & $\tfrac{980}{23}$ & $437$ \\
$-\tfrac{66}{5}$ & $20$ & $\tfrac{11}{6}$ & $-244$ & $0$ & scalar, $E_4E_6/\eta^{20}$ & $\tfrac{305}{7}$ & $477871$ \\
\hline
\end{tabular}
\end{center}
\label{tab:quasi}
\end{table}

Hecke labels in the table include the following explicit choices of
order and sign. Put
$\boldsymbol f=(q^{-1/60}G,q^{11/60}H)^t$, where
$G=\prod_{j\equiv1,4\ (5)}(1-q^j)^{-1}$ and
$H=\prod_{j\equiv2,3\ (5)}(1-q^j)^{-1}$.
For a seed of conductor $N$, write
$f_i=\sum_k b_i(k)q^{k/N}$. The integral normalization of the Hecke
operator [HW, Section 4 and Appendix A] gives
\begin{equation}
 [q^{k/N}](\mathsf T_m\boldsymbol f)_i
 =\sum_{\substack{ad=m\\a\mid k}}d\sum_j
       \rho(\sigma_a)_{ij}\,b_j(dk/a),\qquad (m,N)=1.
\label{eq:hecke-full}
\end{equation}
For a prime $m=p$, the divisors $a=1,p$ give the usual two terms.
For $m=49$ the divisor $a=7$ is essential.
For the Lee--Yang seed, the matrices needed here are
\[
\begin{gathered}
 \rho(\sigma_{19})=I,\qquad
 \rho(\sigma_{31})=\rho(\sigma_{49})=-I,\\
 \rho(\sigma_7)=\rho(\sigma_{13})=
 \begin{pmatrix}0&-1\\1&0\end{pmatrix},\qquad
 \rho(\sigma_{37})=\rho(\sigma_{43})=
 \begin{pmatrix}0&1\\-1&0\end{pmatrix}.
\end{gathered}
\]
These are the standard matrices of [HW, eq.~(108)]. If
$\boldsymbol u=\mathsf T_m\boldsymbol f$, the pair
$(\chi_0,\chi_1)$ used in this article is
\[
\begin{array}{c|c|r}
 m&(\chi_0,\chi_1)&\text{leading coefficient of }\chi_1\\\hline
7&(u_1,u_0)&7\\
13&(u_1,u_0)&26\\
19&(u_0,u_1)&57\\
31&(-u_0,u_1)&682\\
37&(-u_1,u_0)&3774\\
43&(-u_1,u_0)&12857\\
49&(-u_0,u_1)&26999
\end{array}
\]
In every row the exponents are $-m/60,(m+10)/60$, giving
\begin{equation}
 \l_m=\frac{m-25}{m+5},\qquad c=\frac{2m}{5},\qquad
 h=\frac{m+5}{30},\qquad d_g=-\frac{2m(m+11)}{m-25}.
\label{eq:heckeorbit}
\end{equation}

Writing $G_i=[q^i]G$ and $H_i=[q^i]H$, the signed $E_8'$ convention gives
\begin{equation}
\begin{split}
 [q^n](q^{31/60}\chi_0)&=G_{n/31}-31G_{31n-16},\\
 [q^n](q^{-41/60}\chi_1)&=31H_{31n+21}-H_{(n-5)/31},
\end{split}
\label{eq:e8prime-hecke}
\end{equation}
with nonintegral or negative indices interpreted as zero.

The two polynomial constructions follow the quasi-character method
of [CM, Sections 4.5--4.6]. For the ordinary $A_2$ characters $(x,y)$,
the $c=18$ pair is
\begin{equation}
 \chi_0=x^9-12x^6y^3-60x^3y^6-10y^9,
 \qquad \chi_1=54x^4y^5+27xy^8.
\label{eq:a2-quasipoly}
\end{equation}
For the ordinary $D_4$ reduced pair it is, at $c=16$,
\begin{equation}
 \chi_0=x^4-6x^2y^2-3y^4,
 \qquad \chi_1=8xy^3.
\label{eq:d4-quasipoly}
\end{equation}

\subsection{The level-two vacuum criterion}\label{sec:l2select}

Compare the continued grade-two current count $d_g(d_g+3)/2$ with
the corresponding MLDE coefficient from Section~\ref{sec:level2}.

\begin{stheorem}\label{thm:select}
For the eleven parameters in Table~\ref{tab:quasi}, the universal sixth-order
equation has no log-free vacuum series with $a_0=1$, $a_1=d_g$ and integral
$a_2$.  At ten of them, $a_2$ is nonintegral; at $\l=1/3$ the grade-two
recursion is inconsistent.  On the regular domain of Proposition~\ref{prop:MR},
the equality $a_2=d_g(d_g+3)/2$ holds exactly at the twelve values
\eqref{eq:l2zeros}; $\l=-1/4$ is its sole solution in $(-1/3,-1/5)$.
\end{stheorem}

The exclusions apply to this continuation of the exponents and the
vacuum count. A pole in a continued $V(\Lambda+k\theta)$ dimension
likewise obstructs that particular formula. Other higher-level
constructions would require their own spectra and vacuum counts.

\subsection{Inversion and reflection}\label{sec:invol}

\emph{Inversion $\l\mapsto1/\l$.}
The paired dual Coxeter numbers obey $\hv\tilde\hv=36$. Inversion exchanges
$(\mathrm{LY}',E_8')$, $(\l=-5,E_8)$,
$(\mathrm{LY},E_{7\frac12})$, $(A_1,E_7)$, $(A_2,E_6)$ and $(G_2,F_4)$,
and fixes $D_4$. The eleven-point polynomial obeys the reciprocity relation
\[
 \l^{11}P(1/\l)(5+1/\l)=P(\l)(5+\l).
\]
The additional factor $6-\l$ in the level-two vacuum difference
\eqref{eq:MminusR} reflects to $6\l-1$. The obstruction therefore
vanishes at $\mathrm{LY}'$ and is nonzero at its partner $E_8'$.

\noindent\emph{Reflection of grouped dimensions.}
At $\lambda\mapsto1-\lambda$ the normalized sum can be regular
even if its individual summands develop poles.

Vogel's transposition
$\alpha\leftrightarrow\beta$ fixes $\dim\fg$ and exchanges
$Y_k\leftrightarrow Y_k^*$ and $C\leftrightarrow C^*$.
On rational functions of $\mathfrak n$ write
$(\tau u)(\mathfrak n)=u(\mathfrak n')$, where
$\mathfrak n'=-\mathfrak n/(1+\mathfrak n)$.
For a formal sum $S$ of fermionic channels put $r(S)=\dim S/\dim\Fund$.
If $B$ and $B^*$ are paired adjoint descendants, then
$r(\Fund\otimes B)=\dim B$ and $\tau r(\Fund\otimes B)=\dim B^*$.
This comparison holds $\Fund$ fixed and acts on the adjoint descendant.
The decomposition
$\Fund\otimes\fg=\Fund+F_{8,0}+F_{12,2}$ gives the invariant sum
$r(F_{8,0})+r(F_{12,2})=\dim\fg-1$. Equation~\eqref{eq:deg1} gives
\[
r(F_{12,2})(\mathfrak n')=\frac{120\mathfrak n^3}{(\mathfrak n-1)(\mathfrak n+1)}.
\]
Its residue in $\mathfrak n-1$ at $D_4$ is $60$.
The residue of $r(F_{8,0})(\mathfrak n')$ is $-60$, so their sum is regular
there, with value $27$. The original ratios are $7$ and $20$ at $D_4$,
which rules out a permutation of these two channels by the involution.
In the quadratic products, $\dim F_{20,4}/\dim\Fund=\dim Y_2^*$, so
$F_{20,4}$ has the total dimension of $\Fund\otimes Y_2^*$. The remaining
channels of $\Fund\otimes Y_2$ have normalized dimension
$\dim(F_{12,2}+F_{24,8})/\dim\Fund=\dim Y_2-\dim Y_2^*$, which changes sign under
the involution.

For the cubic products \eqref{eq:deg3dec}, put $D=\dim\fg$. The pair
$C,C^*$ satisfies
\[
 r(F_{30,6})=\dim C^*,\qquad
 r(R)=\dim C-\dim C^*,\qquad \Fund\otimes C=F_{30,6}+R .
\]
Thus $r(R)$ changes sign. The group $F_{18,0}+F_{20,4}+F_{24,4}$ in $\Fund\otimes C^*$
has invariant ratio $(D^2-5D+2)/2$.
In $\Fund\otimes Y_3=F_{24,8}+F_{32,12}+F_{36,18}$, the transformed ratios of
$F_{24,8}$ and $F_{32,12}$ have residues $-60$ and $60$ at $\mathfrak n=1$.
Their sum has limit $54$ there, and the $F_{36,18}$ ratio is regular.
The same pair occurs in $\Fund\otimes C$. On the $Y_3^*$ side,
$r(\Fund+F_{8,0}+F_{12,2})=D$.

For each cubic pair the only nonempty matching submultisets under
reflection are the complete sums.

At degree four, $\Fund\otimes Y_4=F_{36,18}+F_{44,24}+F_{48,32}$. The three
reflected ratios are regular at $D_4$ and take the values $2,0,0$.
The twelve terms first subtracted from $\Fund\otimes Y_4^*$ consist of the ten
pieces of $\Fund\otimes Y_3^*$ and the two pieces $F_{18,-16},F_{8,-24}$.
Let $R_4$ be the classical limit of $r_{F_{24,-12}}+u_{24,-16}+u_{26,-12}$
from Proposition~\ref{prop:quartic-channels}. Keeping these three
terms together gives
\[
 \tau\bigl(r(F_{18,-16})+r(F_{8,-24})+R_4\bigr)=\dim Y_4-\dim Y_3 .
\]
At $D_4$ the three reflected terms have residues $-245760$, $-115500$
and $361260$, respectively. The poles cancel and the grouped limit is
$6993$. Adding the reflected ten-piece sum gives $6993+1925=8918$,
the dimension of $Y_4$ at $D_4$. Comparing submultiset sums with
$R_4$ treated as one block gives only the complete sums as a nonempty
match under $\tau$.

The complete $\mathsf D,\mathsf D^*$ products contain groups from
\eqref{eq:deg3dec}. In $\Fund\otimes\mathsf D$ the group $F_{24,8}+F_{32,12}+F_{36,18}$
reflects to $\dim Y_3^*$ after normalization. At $D_4$ it contributes
$56$. The reflected group $F_{32,6}+F_{36,8}+F_{40,10}$ has residues
$-1680,-3360,5040$ and finite sum $-3552$. The four individually
regular terms contribute $4096$, giving $600$ in total.
In $\Fund\otimes\mathsf D^*$ the ten terms of $\Fund\otimes A$ have
invariant normalized dimension $\dim A$. Their complement reflects to
$\dim\mathsf D-\dim A$. Its $D_4$ poles cancel within the pairs
$F_{24,-6}+F_{36,0}$, $F_{24,-4}+F_{20,-6}$, $F_{24,-8}+F_{32,-4}$, and $F_{32,0}+F_{36,2}$.
The two groups have limits $1701$ and $11235$, respectively.

The reflected totals at $D_4$ for the five degree-four pairs are
\[
\begin{array}{c|rrrrr}
B&\mathsf D&\mathsf F&\mathsf G&\mathsf H&\mathsf I\\ \hline
\tau r(\Fund\otimes B)&600&2520&105&350&1701\\
\tau r(\Fund\otimes B^*)&12936&11025&25725&15092&26730
\end{array}
\]
All constituent poles at the seven Lie members with a fundamental are
simple and cancel in these sums. At $D_4$ the original remainders in
$\Fund\otimes\mathsf G^*$ and $\Fund\otimes\mathsf I^*$ supply residues
$347820$ and $42000$, respectively. The dimensions of these two blocks are given by
Propositions~\ref{prop:tilde-quartic-channels} and~\ref{prop:psi45-quartic-channels}, respectively. For $\Fund\otimes\mathsf H^*$
the residues of the ten terms originally subtracted cancel among themselves.
Proposition~\ref{prop:psi44-quartic-channels} gives the dimension of the remaining block. The exact submultiset
comparison gives only the complete sums as nonempty matches for
each pair under $\tau$, treating each original remainder as one block.

\subsection{Negative levels}

For a level-one point with parameter $H$, the reflected point has parameter
$H_{\rm p}=-6H/(H+6)$. Its central charge and exponent difference are
\be c_{\rm p}=-2(H+1),\qquad
    h_{\rm p}=\frac{H_{\rm p}}{H_{\rm p}+6}=-\frac{H}{6}.
\label{eq:partner}
\ee
At a Lie member $c_{\rm p}=k\dim\fg/(k+H)$ at level $k=-1-H/6$.
For all eight simple Lie members, Arakawa--Kawasetsu [AK, Section~7]
prove that the vacuum character of the simple affine vertex algebra
$L_{-H/6-1}(\fg)$ solves
\[
 \left(D^2-\frac{H^2-1}{144}E_4\right)\chi=0.
\]
The vacuum exponent is $(H+1)/12$ and its Frobenius denominators are
$n(n+H/6)$, nonzero for $n\ge1$. The unit-leading-coefficient solution
at $1-\l$ is therefore this character to all orders. Its coefficients
are nonnegative integers because they are graded dimensions.

For these negative-level vertex algebras, Popov and Rastelli [PR, Table~1]
formalize results on classical freeness in Lean. They prove it for
$L_{-3/2}(\mathfrak{sl}_3)$ and give conditional theorems for
$D_4,G_2,F_4,E_6,E_7,E_8$.

The exponent difference $-H/6$ is a negative integer at
$D_4,E_6,E_7,\Ehalf,E_8$. At the smaller exponent the recurrence has
a nonzero obstruction at grades $1,2,3,4,5$, respectively, so the
second solution contains a logarithm [AK, KNS]. This does not affect
the ordinary power series for the vacuum. The proposed intermediate
partner has $k=-5$, $c=-50$ [AK, Remark~7.3; LSW1, Section~2.2]. With
unit vacuum coefficient its explicit analytic solution is
\begin{equation}\label{eq:halfnegative}
 \chi_{-5}=-\frac{(E_4'/240)(E_6^3+904E_6\Delta)
                    -\Delta(E_6^2+442\Delta)}{89237148\,\eta^{46}},
 \qquad E_4'=q\frac{dE_4}{dq}.
\end{equation}
\[
 \chi_{-5}=q^{25/12}(1+190q+15695q^2+783010q^3+27319455q^4+\cdots).
\]

\begin{sproposition}\label{prop:negative-positive}
Let $X_{24}$ be the normalized extremal quasimodular form of weight
$24$ and depth one. Then $\chi_{-5}=X_{24}/\eta^{46}$, and every
coefficient of $q^{-25/12}\chi_{-5}$ is a positive integer.
\end{sproposition}

The existence of a vertex algebra realizing this proposed negative-level
partner remains open.

\begin{table}[!htbp]
\caption{The $\alpha\leftrightarrow\beta$ partners of the level-one points, with
$H=h^\vee$ at the original point and $\lambda=-6/H$.
The partner parameter is $H_{\rm p}=-6H/(H+6)$, its level is $k=-1-H/6$
(formal at the non-Lie points), and its exponent difference is $h=-H/6$.
The $a_j$ are its vacuum coefficients. The last column gives the four-dimensional interpretation where available.
The intermediate entry is proposed. The LY row exchanges the two level-one $A_1$ characters and normalises the leading coefficient.}
\begin{center}\small
\begin{tabular}{|c|c|c|c|c|c|r|r|r|r|l|}\hline
 & $H$ & $H_{\rm p}$ & $k$ & $c$ & $h$ & $a_1$ & $a_2$ & $a_3$ & $a_4$ & interpretation \\ \hline
Trivial & $\tfrac{6}{5}$ & $-1$ & $-\tfrac{6}{5}$ & $-\tfrac{22}{5}$ & $-\tfrac{1}{5}$ & $0$ & $1$ & $1$ & $1$ & $H_0$ (LY$'=M(2,5)$) \\
LY & $\tfrac{3}{2}$ & $-\tfrac{6}{5}$ & $-\tfrac{5}{4}$ & $-5$ & $-\tfrac{1}{4}$ & $1$ & $3$ & $4$ & $7$ & -- \\
$A_1$ & $2$ & $-\tfrac{3}{2}$ & $-\tfrac{4}{3}$ & $-6$ & $-\tfrac{1}{3}$ & $3$ & $9$ & $19$ & $42$ & $H_1$ \\
$A_2$ & $3$ & $-2$ & $-\tfrac{3}{2}$ & $-8$ & $-\tfrac{1}{2}$ & $8$ & $36$ & $128$ & $394$ & $H_2$ \\
$G_2$ & $4$ & $-\tfrac{12}{5}$ & $-\tfrac{5}{3}$ & $-10$ & $-\tfrac{2}{3}$ & $14$ & $92$ & $456$ & $1848$ & -- \\
$D_4$ & $6$ & $-3$ & $-2$ & $-14$ & $-1$ & $28$ & $329$ & $2632$ & $16380$ & $SU(2)$, $N_f{=}4$ \\
$F_4$ & $9$ & $-\tfrac{18}{5}$ & $-\tfrac{5}{2}$ & $-20$ & $-\tfrac{3}{2}$ & $52$ & $1106$ & $14808$ & $147239$ & -- \\
$E_6$ & $12$ & $-4$ & $-3$ & $-26$ & $-2$ & $78$ & $2509$ & $49270$ & $698425$ & MN $E_6$ \\
$E_7$ & $18$ & $-\tfrac{9}{2}$ & $-4$ & $-38$ & $-3$ & $133$ & $7505$ & $254885$ & $6093490$ & MN $E_7$ \\
$E_{7\frac12}$ & $24$ & $-\tfrac{24}{5}$ & $-5$ & $-50$ & $-4$ & $190$ & $15695$ & $783010$ & $27319455$ & $(E_{7\frac12})_{-5}$ [LSW1] \\
$E_8$ & $30$ & $-5$ & $-6$ & $-62$ & $-5$ & $248$ & $27249$ & $1821002$ & $85118126$ & MN $E_8$ \\
\hline
\end{tabular}
\end{center}
\label{tab:partners}
\end{table}

For comparison, the actual level-two weight of $2\Lambda$ is
$h_{V(2\Lambda)}=\bigl(C_2(\Fund)+(\Lambda,\Lambda)\bigr)/(H+2)
=\frac12,\frac23,\frac79,1,\frac{13}{11},\frac43,\frac32$
for $A_1,\dots,E_7$. It lies in $\frac12+\ZZ$ exactly for the dual
pair $(A_1,E_7)$; $D_4$ has integer weight. These actual highest-weight
values must be distinguished from the formal sixth exponent of the
universal equation (Section~\ref{sec:level2}).

\section{The intermediate point}\label{sec:e7half}

Between $E_7$ and $E_8$, the level-two vacuum count agrees with the
character equation at a single point, $\l=-\frac14$
(Theorem~\ref{thm:select}). Here $\hv=24$ and $N=1$. The level-one vacuum-labelled series has
grade-one coefficient $\dim\fg=190$, and the other series starts with
$\dim\Fund=57$ ground states.

\emph{Dimensions.} At $H=24$ the signed dimensions are $57\,r_f(4)$, where
$r_f=\dim f/\dim\Fund$. They are integers for the $27$ labels of
Table~\ref{tab:values} and the $29$ additional degree-four pieces of
Tables~\ref{tab:deg4}--\ref{tab:deg4v}. The ratios themselves can be
fractional. For instance, $r_{F_{32,0}}(4)=-595595/3$ gives the signed
dimension $-11316305$. For the positive entries one finds
\[
 \begin{array}{c|rrrrr}
 X & F_{8,0} & F_{12,2} & F_{18,0} & F_{20,0} & F_{20,4}\\ \hline
 \dim X& 1045&9728&38760&102410&150480
 \end{array}
\]
The common entries agree with the proposed $\Ehalf$-module tables of
Lee--Sun--Wang \lsw{}. At $\mathfrak n=4$ the classical dimension formula for
$V(\Lambda+k\theta)$ specializes to
\[
 d_k=57\,\frac{(24)_k(20)_k(16)_k}{k!\,(5)_k(9)_k},\qquad
 (d_1,d_2,d_3)=(9\,728,\,723\,520,\,32\,248\,320).
\]
Theorem~\ref{thm:Fktheta} identifies this family of dimensions at the
seven Lie members. An interpretation by modules at the intermediate
point requires a separate construction. For the fundamental theta
function, Appendix~\ref{app:ramond-span} proves both coefficient
formulas \eqref{eq:twocorrections} with the replacement
\eqref{eq:thetafourth}.
The second direction of Proposition~\ref{prop:ystar} gives the
multiplicities of two families of theta functions by
\eqref{eq:ystarmirror}, including the $F_{20,0}$ and $F'_{40,8}$ entries.

\emph{Quantum dimensions.} At $\mathfrak n=4$, setting $Q=q^4$ in
the pair products gives one-variable quantum dimensions. A categorical
realization of these functions at the intermediate point remains open
in the framework of [MST].

\emph{Characters.} The effective central charges at levels one, two and three are
$38/5$, $190/13$ and $190/9$, respectively. At level one the Verlinde
formula in the chosen character basis gives the signed product
$\Fund\times\Fund=1-\Fund$. At level two, Proposition~\ref{prop:l2hecke} recovers the Hecke
character vector of [DLS, Section~7.1] to all orders.
At level three, Proposition~\ref{prop:ramond-span} constructs a
basis of the specialized equation from Ramond traces.

\hypertarget{cmp-ramond-reformulation}{}%
\emph{Comparison with [LSW1, Conjecture~1.1].}
For $W_k=\mathcal W^{\min}_{k-6}(E_8)$ the affine $E_7$ currents have
level $k$. In the indicated Ramond family write $h_*$ for its least ground
weight and set $h_i^{\rm eff}=h_i^{\rm R}-h_*$.
Then $h_i^{\rm R}-c_W/24=h_i^{\rm eff}-(c_W-24h_*)/24$.
The effective charge $190k/(k+24)$ and the weights at $k=1,2,3$
agree with the proposed intermediate data [Ka18, Su24, LSW1].
This is a statement about traces. It assumes neither rationality nor
an ordinary affine vacuum for the intermediate algebra.

At $k=4,5$, use the $25$ and $44$ one-wall theta functions of
\eqref{eq:arxiv-walltheta} with $N=28,29$, respectively, and normalize
each row to leading coefficient one.
\hypertarget{cmp-level-four-ramond}{}At $k=4$ the two rows of effective
weight $20/7$ have grade-one coefficients $563/8$ and $756/11$.
Taking their difference raises one leading exponent by one, so the
cusp order is $70/3+1=73/3$ and $\ell=154$.
\hypertarget{cmp-level-five-ramond}{}At $k=5$ the pairs with weights
$72/29$, $80/29$ and $84/29$ first differ at relative grades $1,2,1$.
The resulting leading exponents are distinct, their sum is
$155/3+4=167/3$, and $\ell=612$.
The file \path{anc/theta_spans.json} gives the leading coefficients that
distinguish the rows. These indices describe specified spaces of
functions. Deducing that they are indices of a full spectrum would
also require a classification of modules.

\noindent\emph{Weight one.} At every level a simple vertex operator
algebra of CFT type with $V_1=[V_1,V_1]$ has a nondegenerate invariant
form on $V_1$ by \href{https://doi.org/10.1016/0022-4049(94)90104-X}{Li's theorem}. The perfect intermediate algebra has a nonzero
centre, so it cannot be the full $V_1$ under these hypotheses.
Kawasetsu's construction inherits a grading from the lattice vertex
operator algebra [Ka]. The level-two coefficient $190$ in Sun's
description counts states above a Ramond ground state [Su24].
The signed coset identities of Proposition~\ref{prop:signedcoset}
leave the coset or extension construction open.

\subsection{A signed trefoil for the 57-dimensional colour}\label{sec:trefoil57}

The signed tensor square of the $\mathbf{57}$ suggests a test that is
sensitive to the exchange of two lines. Closing the braid $\sigma_1^3$
gives the trefoil. We use zero framing and normalize the unknot to $1$.
Write $v$ for the quantum parameter of \eqref{eq:pair} and $d_R$ for
the corresponding principal specialization. The signed squares of
$F=\mathbf{57}$ in [LSW1, (5.40)--(5.41)] are
\[
 \Sym^2 F=\mathbf{1520}+\mathbf{190}-F,\qquad
 \wedge^2F=\mathbf{2640}-\mathbf{1045}+\mathbf1 .
\]
For a genuine colour with twist $v^{C_2(F)}$, the two-strand Rosso--Jones
formula [RJ] assigns a channel $R$ the factor
$v^{3C_2(R)/2-6C_2(F)}d_R/d_F$, with coefficient its multiplicity in
$\Sym^2F-\wedge^2F$. Here $C_2(F)=40$ and the channel Casimirs in the two
displayed orders are $(84,48,40)$ and $(76,72,0)$.
Applying the formula to these virtual characters defines the signed candidate
\begin{equation}\label{eq:trefoil57}
 \begin{aligned}
 d_{57}\,\mathcal J^{\mathrm{cand}}_{57}(3_1;v)
   ={}& d_{1520}v^{-114}+d_{190}v^{-168}-d_{57}v^{-180}\\
     &{}-d_{2640}v^{-126}+d_{1045}v^{-132}-v^{-240}.
 \end{aligned}
\end{equation}

The table gives $d_R=\prod_{a\in A}[a]/\prod_{b\in B}[b]$, where
$[j]=(v^j-v^{-j})/(v-v^{-1})$. Each row specializes the indicated
signed label of [We26, We26b] at $Q=v^4$.
\begin{center}
\begin{tabular}{@{}rlll@{}}
\toprule
$R$ & Label & $A$ & $B$\\\midrule
$57$   & $-V_{5100}$ & $4,9,14,19,24$  & $2,3,7,8,12$\\
$190$  & $L$         & $16,19,25$       & $5,8$\\
$1045$ & $-V_{4100}$ & $11,14,19,24,25$ & $2,3,5,7,8$\\
$1520$ & $V_{3100}$  & $16,19,20,24,25$ & $2,3,5,8,10$\\
$2640$ & $V_{2100}$  & $9,11,16,20,24,25$ & $3,5,6,8,10$\\
\bottomrule
\end{tabular}
\end{center}
Exact Laurent division in \eqref{eq:trefoil57} gives $54$ nonzero coefficients
in $t=v^{-2}$, from $t^{38}$ to $-t^{101}$. The same products give
$d_{\Sym^2 F}+d_{\wedge^2F}=d_{57}^2$ and
$d_{\Sym^2 F}-d_{\wedge^2F}=d_{57}(v^2)$.

At level one, put $v=e^{\pi i/25}$ and $\zeta=v^{10}=e^{2\pi i/5}$.

The reduced specialization agrees with the genuine Lee--Yang trefoil,
with $d_{57}=1/\varphi$ and $d_X=-1/\varphi$ [DB],
\begin{equation}\label{eq:trefoil57LY}
 \mathcal J^{\mathrm{cand}}_{57}(3_1;e^{\pi i/25})
 =-\zeta^2-\zeta/d_{57}
 =\zeta^{-1}+\zeta^3-\zeta^2
 =\mathcal J_{M(2,5),X}(3_1).
\end{equation}

The ordinary exceptional two-strand spectra were studied in [BS].
A ribbon realization of the intermediate colour remains open.

For $c(E_8')=62/5$ the two series begin
$q^{-31/60}(1-434q+\cdots)$ and $q^{41/60}(682+\cdots)$ [GLTY, Table~VI].
The bilinear identity at grade one reads $-434+682=248$. The negative vacuum
coefficient rules out these series as ordinary graded dimensions.
In the reverse ribbon category of $M(2,5)$ the nontrivial simple has
$d=-\varphi^{-1}$, where $\varphi=(1+\sqrt5)/2$, and twist
$e^{2\pi i(6/5)}=\zeta$, with $\zeta=e^{2\pi i/5}$ [DB].
Reversing the crossings in \eqref{eq:trefoil57LY} gives its reduced positive trefoil
\begin{equation}\label{eq:e8prime-reverse-trefoil}
 \mathcal J_{\rm rev}(3_1)=\zeta+\zeta^2-\zeta^3 .
\end{equation}
This is the ribbon-category value compatible with the $E_8'$ character pairing.
A generic quantum trace for the formal colour of leading coefficient $682$
would require a tensor square and braiding.

\clearpage
\phantomsection\label{guide:companion}
\pdfbookmark[1]{Guide to the main paper}{supportmap}
\begin{center}\bfseries\color{ink}Guide to the main paper\end{center}
The first column links to the main paper. The last two columns link
to the corresponding results in this supplement, whose sections restart
at~1. All page numbers belong to this volume.

\smallskip
\noindent\begin{tabular*}{\linewidth}{@{}l@{\extracolsep{\fill}}llr@{}}
\toprule
Main paper & Subject & Supplement & Page\\\midrule
\hyperref[main:thm:range]{Theorem~\ref*{main:thm:range}} & Numerator shifts and tensor labels & Prop.~\ref{prop:fundnumerator} &\localpage{prop:fundnumerator}\\
\hyperref[main:lem:min]{Lemma~\ref*{main:lem:min}} & First longer translation at $D_4,F_4,E_6,E_7$ & Cor.~\ref{cor:ystaraffine}&\localpage{cor:ystaraffine}\\
\hyperref[main:cor:stabilization]{Cor.~\ref*{main:cor:stabilization}} & Stabilization at each fixed offset & \hyperref[reader:routes]{Two directions} & \localpage{reader:routes}\\
\hyperref[main:eq:secondshift]{Eq.~(\ref*{main:eq:secondshift})} & Dimensions in the $\eta$ direction & Prop.~\ref{prop:ystar}&\localpage{prop:ystar}\\
 & Shifts by $s\theta+t\eta$ & Prop.~\ref{prop:jointshifts}&\localpage{prop:jointshifts}\\
\hyperref[main:prop:dim]{Prop.~\ref*{main:prop:dim}} & Classical dimension of $V(\Lambda+k\theta)$ & Thm.~\ref{thm:Fktheta}&\localpage{thm:Fktheta}\\
 & Quantum dimension of $V(\Lambda+k\theta)$ & Thm.~\ref{thm:qktheta}&\localpage{thm:qktheta}\\
\hyperref[main:prop:nullrelations]{Prop.~\ref*{main:prop:nullrelations}} & Kernel above the first null multiplet & Prop.~\ref{prop:nullrelations}&\localpage{prop:nullrelations}\\
\hyperref[main:cor:counts]{Cor.~\ref*{main:cor:counts}} & From numerator to states at level one & Prop.~\ref{prop:grades}&\localpage{prop:grades}\\
\hyperref[main:eq:seeds]{Eq.~(\ref*{main:eq:seeds})} & The common remainder $F_{48,8}$ & Cor.~\ref{cor:shared-quartic-remainder}&\localpage{cor:shared-quartic-remainder}\\
\hyperref[main:signedpair]{Sec.~\ref*{main:signedpair}} & The $D_4$ difference $8800-6600$ & \hyperref[sec:intro]{Sec.~\ref*{sec:intro}}&\localpage{sec:intro}\\
 & Intermediate theta specialization & Eq.~\eqref{eq:thetafourth}&\localpage{eq:thetafourth}\\
\bottomrule
\end{tabular*}

\medskip
\noindent\textbf{Example.} At $G_2$, the grade-one term of the level-one
numerator is $-F_{12,2}=-\mathbf{64}$. Its grade-two term is
$F_{24,4}=\mathbf{182}$. The surviving grade-two space has character
$2F+F_{8,0}+F_{12,2}+F_{12,-4}$. Substituting the $G_2$ column of
Table~\ref{tab:values} gives $2\cdot7+27+64+14=119$.
The two positive entries $182$ and $119$ answer different questions.
The former counts relations among descendants of the first null
multiplet. The latter counts physical states after quotienting.

\medskip
\noindent\textbf{The reach of the formulas.}
The signed decompositions of \S\ref{sec:decomp} refer to actual Lie
members. At general parameters the tables give rational functions.
For the categorical question, Joha [Jo, Theorems A and B] identifies
the classical adjoint quotients at the eight members and obtains a
vanishing generic quotient for the specified symmetric presentation.
Realizing the mixed products in a tensor category would require
additional structure [De, MST].

\medskip
\noindent{\bfseries\color{ink}Finding a table}\par
\smallskip
\noindent\begin{tabular*}{\linewidth}{@{}l@{\extracolsep{\fill}}lr@{}}
\toprule
Topic & Tables & Pages\\\midrule
Weights, virtual specializations and dimensions &
 \ref{tab:hw}--\ref{tab:values}&\localpage{tab:hw}--\localpage{tab:values}\\
Quantum ratios for the first $27$ labels &
 \ref{tab:fq}, \ref{tab:fq4}&\localpage{tab:fq}\\
Degree-four factors and additional channels &
 \ref{tab:deg4}--\ref{tab:deg4v} and following&\localpage{tab:deg4}--\localpage{eq:channelend}\\
Level-three weights & \ref{tab:l3data}&\localpage{tab:l3data}\\
Degree-four adjoint data &
 \ref{tab:adjoint-four-1}, \ref{tab:adjoint-four-2} &
 \localpage{tab:adjoint-four-1}--\localpage{tab:adjoint-four-2}\\
Degree-five adjoint factorizations &
 \ref{tab:adjoint-five-quantum} &\localpage{tab:adjoint-five-quantum}\\
\bottomrule
\end{tabular*}

\clearpage
\appendix
\section{Representation and character tables}\label{app:tables}
\noindent\textbf{Guide.}
For a label $F_{a,b}$ first look up its member weight in
Table~\ref{tab:hw} and its ordinary dimensions in Table~\ref{tab:values}.
The two-variable quantum ratios are in
Tables~\ref{tab:fq}--\ref{tab:deg4v} and immediately following.
Table~\ref{tab:l3data} gives the twelve level-three weights.
The absolute indices in \S\ref{app:adjoint-indices} use
\eqref{eq:indexdef}.

\subsection{Dimension formulas of the fermionic pieces}\label{app:formulas}

Here $f/\Fund=\dim f/\dim\Fund$. Of the $27$ tabulated labels, $24$ occur
through $\Fund\otimes\fg^{\otimes3}$ and $F_{18,-16},F_{24,-8},F_{8,-24}$ first occur
in $F_{12,-12}\otimes\fg$ at degree four (Proposition~\ref{prop:decomp}).
At $G_2$, the first two ratios are $27/7$ and $64/7$, as in the example in \S\ref{sec:fundlabels}.
\be
 F_{8,0}/\Fund &=& \frac{3 (3 \mathfrak n - 1) (6 \mathfrak n + 1)}{(\mathfrak n + 1) (2 \mathfrak n + 1)} ,\nn\\
 F_{12,2}/\Fund &=& \frac{120 \mathfrak n^{3}}{(\mathfrak n + 1) (2 \mathfrak n + 1)} .
\label{eq:deg1}
\ee
\be
 F_{12,-4}/\Fund &=& - \frac{30 \mathfrak n^{2} (\mathfrak n - 3) (2 \mathfrak n - 1) (6 \mathfrak n + 1)}{(\mathfrak n + 1)^{2} (2 \mathfrak n + 1) (3 \mathfrak n + 2)} ,\nn\\
 F_{18,0}/\Fund &=& \frac{32 (2 \mathfrak n - 1) (4 \mathfrak n - 1) (4 \mathfrak n + 1) (6 \mathfrak n + 1)}{(\mathfrak n + 1)^{2} (\mathfrak n + 2) (3 \mathfrak n + 2)} ,\nn\\
 F_{12,-12}/\Fund &=& - \frac{10 \mathfrak n^{2} (\mathfrak n - 2) (\mathfrak n + 5) (2 \mathfrak n - 1) (3 \mathfrak n - 1) (4 \mathfrak n - 1) (6 \mathfrak n + 1)}{(\mathfrak n + 1)^{3} (\mathfrak n + 2) (2 \mathfrak n + 1) (3 \mathfrak n + 2) (4 \mathfrak n + 3)} ,\nn\\
 F_{8,-24}/\Fund &=& - \frac{15 \mathfrak n^{2} (\mathfrak n - 2) (\mathfrak n - 1) (2 \mathfrak n - 1) (3 \mathfrak n - 2) (3 \mathfrak n - 1) (3 \mathfrak n + 7) (4 \mathfrak n - 1) (6 \mathfrak n + 1)}{(\mathfrak n + 1)^{4} (\mathfrak n + 2) (2 \mathfrak n + 1) (2 \mathfrak n + 3) (3 \mathfrak n + 2) (4 \mathfrak n + 3) (5 \mathfrak n + 4)} ,\nn\\
 F_{20,-6}/\Fund &=& - \frac{240 \mathfrak n^{2} (\mathfrak n - 2) (3 \mathfrak n - 2) (3 \mathfrak n - 1) (4 \mathfrak n + 1) (6 \mathfrak n + 1)}{(\mathfrak n + 1)^{3} (2 \mathfrak n + 1) (2 \mathfrak n + 3) (4 \mathfrak n + 3)} .
\label{eq:mod}
\ee
\be
 F_{20,0}/\Fund &=& \frac{6 (2 \mathfrak n - 1) (3 \mathfrak n - 2) (3 \mathfrak n - 1) (5 \mathfrak n + 1) (6 \mathfrak n + 1)}{(\mathfrak n + 1)^{2} (\mathfrak n + 2) (2 \mathfrak n + 1)} ,\nn\\
 F_{20,4}/\Fund &=& \frac{90 \mathfrak n^{2} (3 \mathfrak n - 1) (6 \mathfrak n + 1)}{(\mathfrak n + 1)^{2} (\mathfrak n + 2)} ,\nn\\
 F_{24,4}/\Fund &=& \frac{90 \mathfrak n^{2} (3 \mathfrak n - 1) (4 \mathfrak n - 1) (5 \mathfrak n + 1)}{(\mathfrak n + 1)^{2} (3 \mathfrak n + 2)} ,\nn\\
 F_{24,8}/\Fund &=& \frac{30 \mathfrak n^{3} (4 \mathfrak n + 1) (5 \mathfrak n + 1) (6 \mathfrak n + 1)}{(\mathfrak n + 1)^{2} (\mathfrak n + 2) (2 \mathfrak n + 1)} .
\label{eq:deg2}
\ee

The remaining ratios are
\be
 F_{24,0}/\Fund &=& - \frac{5 (\mathfrak n - 3) (2 \mathfrak n - 1) (3 \mathfrak n - 1) (4 \mathfrak n - 1) (4 \mathfrak n + 1) (5 \mathfrak n + 1) (6 \mathfrak n + 1)}{(\mathfrak n + 1)^{3} (2 \mathfrak n + 1) (2 \mathfrak n + 3)} ,\nn\\
 F_{24,-6}/\Fund &=& - \frac{80 \mathfrak n^{2} (\mathfrak n - 4) (\mathfrak n - 2) (2 \mathfrak n - 1) (3 \mathfrak n - 1) (5 \mathfrak n + 1) (6 \mathfrak n + 1)}{(\mathfrak n + 1)^{3} (\mathfrak n + 2) (2 \mathfrak n + 1) (2 \mathfrak n + 3)} ,\nn\\
 F_{24,-4}/\Fund &=& \frac{30 \mathfrak n^{2} (\mathfrak n - 3) (\mathfrak n - 2) (2 \mathfrak n - 3) (3 \mathfrak n - 1) (4 \mathfrak n + 1) (5 \mathfrak n + 1) (6 \mathfrak n + 1)}{(\mathfrak n + 1)^{3} (\mathfrak n + 2) (2 \mathfrak n + 1) (2 \mathfrak n + 3) (3 \mathfrak n + 2)} ,\nn\\
 F_{18,-16}/\Fund &=& - \frac{480 \mathfrak n^{2} (\mathfrak n - 1) (2 \mathfrak n - 3) (2 \mathfrak n - 1) (3 \mathfrak n - 1) (4 \mathfrak n - 1) (4 \mathfrak n + 1) (6 \mathfrak n + 1)}{(\mathfrak n + 1)^{4} (\mathfrak n + 2) (2 \mathfrak n + 1) (3 \mathfrak n + 2) (3 \mathfrak n + 4) (5 \mathfrak n + 4)} ,\nn\\
 F_{24,-8}/\Fund &=& - \frac{45 \mathfrak n^{2} (\mathfrak n - 2) (\mathfrak n - 1) (\mathfrak n + 5) (3 \mathfrak n - 2) (4 \mathfrak n - 1) (4 \mathfrak n + 1) (5 \mathfrak n + 1) (6 \mathfrak n + 1)}{(\mathfrak n + 1)^{4} (\mathfrak n + 2) (2 \mathfrak n + 1) (3 \mathfrak n + 2) (3 \mathfrak n + 4)} ,\nn\\
 F_{32,12}/\Fund &=& \frac{30 \mathfrak n^{2} (3 \mathfrak n - 1) (3 \mathfrak n + 1) (4 \mathfrak n + 1) (5 \mathfrak n + 1) (6 \mathfrak n + 1) (6 \mathfrak n + 5)}{(\mathfrak n + 1)^{2} (\mathfrak n + 2) (\mathfrak n + 3) (2 \mathfrak n + 1) (2 \mathfrak n + 3)} ,\nn\\
 F_{36,18}/\Fund &=& \frac{40 \mathfrak n^{3} (3 \mathfrak n + 1) (4 \mathfrak n + 1) (5 \mathfrak n + 1) (5 \mathfrak n + 2) (6 \mathfrak n + 1)}{(\mathfrak n + 1)^{2} (\mathfrak n + 2) (\mathfrak n + 3) (2 \mathfrak n + 3)} ,\nn\\
 F_{28,2}/\Fund &=& \frac{1080 \mathfrak n^{3} (3 \mathfrak n - 2) (3 \mathfrak n - 1) (3 \mathfrak n + 1) (6 \mathfrak n + 1)}{(\mathfrak n + 1)^{3} (\mathfrak n + 2) (2 \mathfrak n + 1) (2 \mathfrak n + 3)} ,\nn\\
 F_{30,0}/\Fund &=& \frac{64 (2 \mathfrak n - 3) (2 \mathfrak n - 1) (3 \mathfrak n - 1) (4 \mathfrak n - 1) (4 \mathfrak n + 1) (5 \mathfrak n + 1) (6 \mathfrak n + 1)}{(\mathfrak n + 1)^{3} (\mathfrak n + 2) (\mathfrak n + 3) (3 \mathfrak n + 2)} ,\nn\\
 F_{30,6}/\Fund &=& \frac{640 \mathfrak n^{2} (2 \mathfrak n - 1) (4 \mathfrak n - 1) (4 \mathfrak n + 1) (6 \mathfrak n + 1)}{(\mathfrak n + 1)^{3} (\mathfrak n + 2) (\mathfrak n + 3)} ,\nn\\
 F_{32,8}/\Fund &=& \frac{270 \mathfrak n^{3} (3 \mathfrak n - 1) (4 \mathfrak n - 1) (5 \mathfrak n + 1) (6 \mathfrak n + 1)}{(\mathfrak n + 1)^{3} (\mathfrak n + 2) (2 \mathfrak n + 3)} ,\nn\\
 F_{32,6}/\Fund &=& \frac{240 \mathfrak n^{2} (2 \mathfrak n - 1) (3 \mathfrak n - 2) (3 \mathfrak n - 1) (3 \mathfrak n + 1) (5 \mathfrak n + 2) (6 \mathfrak n + 1)}{(\mathfrak n + 1)^{3} (\mathfrak n + 3) (2 \mathfrak n + 1) (2 \mathfrak n + 3)} ,\nn\\
 F_{36,6}/\Fund &=& \frac{80 \mathfrak n^{2} (3 \mathfrak n - 2) (3 \mathfrak n - 1) (4 \mathfrak n - 1) (4 \mathfrak n + 1) (5 \mathfrak n + 1) (5 \mathfrak n + 2)}{(\mathfrak n + 1)^{3} (2 \mathfrak n + 1) (4 \mathfrak n + 3)} ,\nn\\
 F_{28,0}/\Fund &=& - \frac{54 (\mathfrak n - 3) (3 \mathfrak n - 2) (3 \mathfrak n - 1) (3 \mathfrak n + 1) (4 \mathfrak n - 1) (5 \mathfrak n + 1) (6 \mathfrak n + 1)}{(\mathfrak n + 1)^{3} (\mathfrak n + 2) (\mathfrak n + 3) (4 \mathfrak n + 3)} ,\nn\\
 F_{36,12}/\Fund &=& \frac{10 \mathfrak n^{2} (3 \mathfrak n - 1) (4 \mathfrak n - 1) (4 \mathfrak n + 1) (5 \mathfrak n + 1) (5 \mathfrak n + 2) (6 \mathfrak n + 1) (6 \mathfrak n + 5)}{(\mathfrak n + 1)^{3} (\mathfrak n + 2) (2 \mathfrak n + 3) (3 \mathfrak n + 2)} .
\label{eq:deg3}
\ee

The normalization is $\iota(\Fund)=1$. For the other $26$ labels,
$\iota(f)=(f/\Fund)\,C_2(f)/C_2(\Fund)$ from Proposition~\ref{prop:index} gives
\be
 \iota(F_{8,0}) &=& \frac{15(3\mathfrak n-1)}{\mathfrak n+1},\nn\\
 \iota(F_{12,2}) &=& \frac{120\mathfrak n^{2}}{\mathfrak n+1},\nn\\
 \iota(F_{12,-4}) &=& -\frac{30\mathfrak n(\mathfrak n-3)(2\mathfrak n-1)(4\mathfrak n-1)}{(\mathfrak n+1)^{2}(2\mathfrak n+1)},\nn\\
 \iota(F_{18,0}) &=& \frac{160(2\mathfrak n-1)(4\mathfrak n-1)(4\mathfrak n+1)}{(\mathfrak n+1)^{2}(\mathfrak n+2)},\nn\\
 \iota(F_{12,-12}) &=& -\frac{10\mathfrak n(\mathfrak n-2)(\mathfrak n+5)(2\mathfrak n-1)(3\mathfrak n-2)(3\mathfrak n-1)(4\mathfrak n-1)}{(\mathfrak n+1)^{3}(\mathfrak n+2)(2\mathfrak n+1)(3\mathfrak n+2)},\nn\\
 \iota(F_{20,0}) &=& \frac{6(2\mathfrak n-1)(3\mathfrak n-2)(3\mathfrak n-1)(5\mathfrak n+1)(16\mathfrak n+11)}{(\mathfrak n+1)^{2}(\mathfrak n+2)(2\mathfrak n+1)},\nn\\
 \iota(F_{20,4}) &=& \frac{90\mathfrak n(3\mathfrak n-1)(16\mathfrak n^{2}+13\mathfrak n+2)}{(\mathfrak n+1)^{2}(\mathfrak n+2)},\nn\\
 \iota(F_{24,4}) &=& \frac{90\mathfrak n(3\mathfrak n-1)(4\mathfrak n-1)(5\mathfrak n+1)}{(\mathfrak n+1)^{2}},\nn\\
 \iota(F_{24,8}) &=& \frac{30\mathfrak n^{2}(4\mathfrak n+1)(5\mathfrak n+1)(9\mathfrak n+4)}{(\mathfrak n+1)^{2}(\mathfrak n+2)},\nn\\
 \iota(F_{8,-24}) &=& -\frac{15\mathfrak n(\mathfrak n-2)(\mathfrak n-1)(2\mathfrak n-3)(2\mathfrak n-1)(3\mathfrak n-2)(3\mathfrak n-1)(3\mathfrak n+7)(4\mathfrak n-1)}{(\mathfrak n+1)^{4}(\mathfrak n+2)(2\mathfrak n+1)(2\mathfrak n+3)(3\mathfrak n+2)(4\mathfrak n+3)},\nn\\
 \iota(F_{20,-6}) &=& -\frac{240\mathfrak n(\mathfrak n-2)(3\mathfrak n-2)(3\mathfrak n-1)(4\mathfrak n-1)(4\mathfrak n+1)}{(\mathfrak n+1)^{3}(2\mathfrak n+1)(2\mathfrak n+3)},\nn\\
 \iota(F_{24,0}) &=& -\frac{5(\mathfrak n-3)(2\mathfrak n-1)(3\mathfrak n-1)(4\mathfrak n-1)(4\mathfrak n+1)(5\mathfrak n+1)(18\mathfrak n+13)}{(\mathfrak n+1)^{3}(2\mathfrak n+1)(2\mathfrak n+3)},\nn\\
 \iota(F_{24,-6}) &=& -\frac{80\mathfrak n(\mathfrak n-4)(\mathfrak n-2)(2\mathfrak n-1)(3\mathfrak n-1)(5\mathfrak n+1)(18\mathfrak n^{2}+10\mathfrak n-3)}{(\mathfrak n+1)^{3}(\mathfrak n+2)(2\mathfrak n+1)(2\mathfrak n+3)},
\label{eq:iota}
\ee
\newpage
\be
 \iota(F_{24,-4}) &=& \frac{30\mathfrak n(\mathfrak n-3)(\mathfrak n-2)(2\mathfrak n-3)(3\mathfrak n-1)(4\mathfrak n+1)(5\mathfrak n+1)(18\mathfrak n^{2}+11\mathfrak n-2)}{(\mathfrak n+1)^{3}(\mathfrak n+2)(2\mathfrak n+1)(2\mathfrak n+3)(3\mathfrak n+2)},\nn\\
 \iota(F_{18,-16}) &=& -\frac{480\mathfrak n(\mathfrak n-1)(2\mathfrak n-3)(2\mathfrak n-1)(3\mathfrak n-2)(3\mathfrak n-1)(4\mathfrak n-1)(4\mathfrak n+1)}{(\mathfrak n+1)^{4}(\mathfrak n+2)(2\mathfrak n+1)(3\mathfrak n+2)(3\mathfrak n+4)},\nn\\
 \iota(F_{24,-8}) &=& -\frac{45\mathfrak n(\mathfrak n-2)(\mathfrak n-1)(\mathfrak n+5)(3\mathfrak n-2)(4\mathfrak n-1)(4\mathfrak n+1)(5\mathfrak n+1)(18\mathfrak n^{2}+9\mathfrak n-4)}{(\mathfrak n+1)^{4}(\mathfrak n+2)(2\mathfrak n+1)(3\mathfrak n+2)(3\mathfrak n+4)},\nn\\
 \iota(F_{32,12}) &=& \frac{30\mathfrak n(3\mathfrak n-1)(3\mathfrak n+1)(4\mathfrak n+1)(5\mathfrak n+1)(6\mathfrak n+5)(11\mathfrak n+6)}{(\mathfrak n+1)^{2}(\mathfrak n+2)(\mathfrak n+3)(2\mathfrak n+3)},\nn\\
 \iota(F_{36,18}) &=& \frac{40\mathfrak n^{2}(3\mathfrak n+1)(4\mathfrak n+1)(5\mathfrak n+1)(5\mathfrak n+2)(24\mathfrak n^{2}+28\mathfrak n+9)}{(\mathfrak n+1)^{2}(\mathfrak n+2)(\mathfrak n+3)(2\mathfrak n+3)},\nn\\
 \iota(F_{28,2}) &=& \frac{1080\mathfrak n^{2}(3\mathfrak n-2)(3\mathfrak n-1)(3\mathfrak n+1)(20\mathfrak n^{2}+16\mathfrak n+1)}{(\mathfrak n+1)^{3}(\mathfrak n+2)(2\mathfrak n+1)(2\mathfrak n+3)},\nn\\
 \iota(F_{30,0}) &=& \frac{64(2\mathfrak n-3)(2\mathfrak n-1)(3\mathfrak n-1)(4\mathfrak n-1)(4\mathfrak n+1)(5\mathfrak n+1)(21\mathfrak n+16)}{(\mathfrak n+1)^{3}(\mathfrak n+2)(\mathfrak n+3)(3\mathfrak n+2)},\nn\\
 \iota(F_{30,6}) &=& \frac{640\mathfrak n(2\mathfrak n-1)(4\mathfrak n-1)(4\mathfrak n+1)(21\mathfrak n^{2}+19\mathfrak n+3)}{(\mathfrak n+1)^{3}(\mathfrak n+2)(\mathfrak n+3)},\nn\\
 \iota(F_{32,8}) &=& \frac{270\mathfrak n^{2}(3\mathfrak n-1)(4\mathfrak n-1)(5\mathfrak n+1)(22\mathfrak n^{2}+21\mathfrak n+4)}{(\mathfrak n+1)^{3}(\mathfrak n+2)(2\mathfrak n+3)},\nn\\
 \iota(F_{32,6}) &=& \frac{240\mathfrak n(2\mathfrak n-1)(3\mathfrak n-2)(3\mathfrak n-1)(3\mathfrak n+1)(5\mathfrak n+2)(22\mathfrak n^{2}+20\mathfrak n+3)}{(\mathfrak n+1)^{3}(\mathfrak n+3)(2\mathfrak n+1)(2\mathfrak n+3)},\nn\\
 \iota(F_{36,6}) &=& \frac{80\mathfrak n(3\mathfrak n-2)(3\mathfrak n-1)(4\mathfrak n-1)(4\mathfrak n+1)(5\mathfrak n+1)(5\mathfrak n+2)}{(\mathfrak n+1)^{3}(2\mathfrak n+1)},\nn\\
 \iota(F_{28,0}) &=& -\frac{270(\mathfrak n-3)(3\mathfrak n-2)(3\mathfrak n-1)(3\mathfrak n+1)(4\mathfrak n-1)(5\mathfrak n+1)}{(\mathfrak n+1)^{3}(\mathfrak n+2)(\mathfrak n+3)},\nn\\
 \iota(F_{36,12}) &=& \frac{10\mathfrak n(3\mathfrak n-1)(4\mathfrak n-1)(4\mathfrak n+1)(5\mathfrak n+1)(5\mathfrak n+2)(6\mathfrak n+5)(8\mathfrak n+3)}{(\mathfrak n+1)^{3}(\mathfrak n+2)(2\mathfrak n+3)}.
\label{eq:iota-rest}
\ee

Table~\ref{tab:hw} gives the member assignments at $E_7,E_6,F_4,D_4,G_2$,
and Table~\ref{tab:virtual} gives the dimensions at the three virtual points.
\begin{table}[H]
\caption{Highest weights (Bourbaki labelling) of the constituents realising each piece;
$[d]$ marks a virtual piece of dimension $d$ that is hidden by a cancellation.  For the
earlier tables note that the labelling used there has the branch node last:
$E_7$: $1,3,4,5,6,7,2\to1,\dots,7$; $E_6$: $1,3,4,5,6,2\to1,\dots,6$.}
\begin{center}\scriptsize
\begin{tabular}{|c|c|c|c|c|c|}\hline
 $f$ & $E_7$ & $E_6$ & $F_4$ & $D_4$ & $G_2$ \\ \hline
$\Fund$ & $(0,0,0,0,0,0,1)$ & $(1,0,0,0,0,0)$ & $(0,0,0,1)$ & $(1,0,0,0)$ & $(1,0)$ \\
$F_{8,0}$ & $(0,1,0,0,0,0,0)$ & $(0,0,0,0,1,0)$ & $(0,0,1,0)$ & $(0,0,1,1)$ & $(2,0)$ \\
$F_{12,2}$ & $(1,0,0,0,0,0,1)$ & $(1,1,0,0,0,0)$ & $(1,0,0,1)$ & $(1,1,0,0)$ & $(1,1)$ \\
$F_{12,-4}$ & 0 & $(0,0,0,0,0,2)$ & $(0,0,0,2)$ & $(0,0,1,1)$ & $(0,1)$ \\
$F_{18,0}$ & $(0,0,0,0,1,0,0)$ & $(0,0,1,0,0,1)$ & $(0,0,1,1)$ & $(1,0,2,0)+(1,0,0,2)$ & $(3,0)$ \\
$F_{12,-12}$ & [-912] & 0 & $(1,0,0,0)$ & $(1,0,0,0)$ & $(0,0)$ \\
$F_{20,0}$ & $(0,0,0,0,0,1,1)$ & $(2,0,0,0,0,1)$ & $(0,0,0,3)$ & $(3,0,0,0)$ & 0 \\
$F_{20,4}$ & $(1,1,0,0,0,0,0)$ & $(0,1,0,0,1,0)$ & $(1,0,1,0)$ & $(0,1,1,1)$ & $(2,1)$ \\
$F_{24,4}$ & $(0,0,1,0,0,0,1)$ & $(1,0,0,1,0,0)$ & $(0,1,0,1)$ & $(2,0,1,1)$ & $(4,0)$ \\
$F_{24,8}$ & $(2,0,0,0,0,0,1)$ & $(1,2,0,0,0,0)$ & $(2,0,0,1)$ & $(1,2,0,0)$ & $(1,2)$ \\
$F_{8,-24}$ & [-56] & 0 & $(0,0,0,0)$ & 0 & 0 \\
$F_{20,-6}$ & [-27664] & 0 & $(0,1,0,0)$ & $(1,1,0,0)$ & 0 \\
$F_{24,0}$ & 0 & $(0,1,0,0,0,2)$ & $(1,0,0,2)$ & $(0,1,1,1)$ & $(0,2)$ \\
$F_{24,-6}$ & $(0,0,0,0,0,0,3)$ & 0 & [-2652] & [-448] & [-64] \\
$F_{24,-4}$ & 0 & 0 & 0 & [-112] & [-77] \\
$F_{18,-16}$ & [-6480] & [-351] & 0 & 0 & [-1] \\
$F_{24,-8}$ & [-86184] & 0 & $(2,0,0,0)$ & 0 & 0 \\
$F_{32,12}$ & $(2,1,0,0,0,0,0)$ & $(0,2,0,0,1,0)$ & $(2,0,1,0)$ & $(0,2,1,1)$ & $(2,2)$ \\
$F_{36,18}$ & $(3,0,0,0,0,0,1)$ & $(1,3,0,0,0,0)$ & $(3,0,0,1)$ & $(1,3,0,0)$ & $(1,3)$ \\
$F_{28,2}$ & $(0,1,0,0,0,1,0)$ & $(1,0,0,0,1,1)$ & $(0,0,1,2)$ & $(0,0,3,1)+(0,0,1,3)$ & 0 \\
$F_{30,0}$ & $(0,1,0,0,0,0,2)$ & $(2,0,1,0,0,0)$ & 0 & [-1344] & [-182] \\
$F_{30,6}$ & $(1,0,0,0,1,0,0)$ & $(0,1,1,0,0,1)$ & $(1,0,1,1)$ & $(1,1,2,0)+(1,1,0,2)$ & $(3,1)$ \\
$F_{32,8}$ & $(0,1,1,0,0,0,0)$ & $(0,0,0,1,1,0)$ & $(0,1,1,0)$ & $(1,0,2,2)$ & $(5,0)$ \\
$F_{32,6}$ & $(1,0,0,0,0,1,1)$ & $(2,1,0,0,0,1)$ & $(1,0,0,3)$ & $(3,1,0,0)$ & 0 \\
$F_{36,6}$ & $(0,0,0,1,0,0,1)$ & $(1,0,1,0,1,0)$ & $(0,0,2,1)$ & $(3,0,2,0)+(3,0,0,2)$ & 0 \\
$F_{28,0}$ & 0 & $(0,0,2,0,0,0)$ & $(0,0,2,0)$ & [1296] & 0 \\
$F_{36,12}$ & $(1,0,1,0,0,0,1)$ & $(1,1,0,1,0,0)$ & $(1,1,0,1)$ & $(2,1,1,1)$ & $(4,1)$ \\
\hline
\end{tabular}
\end{center}
\label{tab:hw}
\end{table}

\begin{table}[H]
\caption{The adjoint-generated and the fermionic pieces at the three virtual points
$\l=6$ (LY$'$), $\l=-5$ and $\l=\frac16$ ($E_8'$), with $\dim\Fund=1,0,682$.  At $\l=-5$ the
fermionic column vanishes because $\dim\Fund=0$; the involution $\l\to1-\l$ exchanges the
first two columns together with $Y_2\leftrightarrow Y_2^*$, $C\leftrightarrow C^*$.}
\begin{center}\scriptsize
\begin{tabular}{|c|r|r|r|}\hline
 & LY$'$ & $\l=-5$ & $E_8'$ \\ \hline
$\mathfrak g$ & 0 & 0 & -434 \\
$X_2$ & 0 & 0 & 94829 \\
$Y_2$ & -1 & 0 & 115506 \\
$Y_2^*$ & 0 & -1 & -21546 \\
$A$ & 0 & 0 & 13750205 \\
$C$ & 1 & 0 & -37168256 \\
$C^*$ & 0 & 1 & -4018560 \\
$X_3$ & 0 & 0 & -13907530 \\
$Y_3$ & 0 & 0 & -26921454 \\
$Y_3^*$ & 0 & 0 & -453530 \\
\hline
\end{tabular}
\qquad
\begin{tabular}{|c|r|r|r|}\hline
 $f$ & LY$'$ & $\l=-5$ & $E_8'$ \\ \hline
$\Fund$ & 1 & 0 & 682 \\
$F_{8,0}$ & 0 & 0 & 24738 \\
$F_{12,2}$ & -1 & 0 & -321408 \\
$F_{12,-4}$ & 0 & 0 & 685503 \\
$F_{18,0}$ & 0 & 0 & 3568565 \\
$F_{12,-12}$ & 0 & 0 & 229710 \\
$F_{20,0}$ & 0 & 0 & -18652452 \\
$F_{20,4}$ & 0 & 0 & -14694372 \\
$F_{24,4}$ & 1 & 0 & 76095855 \\
$F_{24,8}$ & 0 & 0 & 93790872 \\
$F_{8,-24}$ & 0 & 0 & -453530 \\
$F_{20,-6}$ & 0 & 0 & 55488512 \\
$F_{24,0}$ & 0 & 0 & -357505330 \\
$F_{24,-6}$ & 0 & 0 & -795837952 \\
$F_{24,-4}$ & 0 & 0 & 445506642 \\
$F_{18,-16}$ & 0 & 0 & -38405745 \\
$F_{24,-8}$ & 0 & 0 & -117238590 \\
$F_{32,12}$ & 0 & 0 & 5797086428 \\
$F_{36,18}$ & 0 & 0 & -24251308928 \\
$F_{28,2}$ & 0 & 0 & -726703488 \\
$F_{30,0}$ & 0 & 0 & -3932558630 \\
$F_{30,6}$ & 0 & 0 & -2740657920 \\
$F_{32,8}$ & 0 & 0 & 4261367880 \\
$F_{32,6}$ & 0 & 0 & 13062719488 \\
$F_{36,6}$ & -1 & 0 & -12068751360 \\
$F_{28,0}$ & 0 & 0 & 1724839380 \\
$F_{36,12}$ & 0 & 0 & -32821739335 \\
\hline
\end{tabular}
\end{center}
\label{tab:virtual}
\end{table}

\clearpage
\subsection{Casimir lines, values and pair products}

The following tables collect the Casimir, dimension and quantum-integer data used in Sections~2--6.

\begin{table}[H]
\caption{The $27$ fundamental-sector labels, first tensor degrees, nominal $\theta$-levels,
Casimir differences $C_2-C_2(\Fund)$ and signed dimensions at each parameter.
The $\Ehalf$ column is the specialization at $\mathfrak n=4$.}
\begin{center}\scriptsize
\resizebox{\textwidth}{!}{\begin{tabular}{|c|c|c|c||r|r|r|r|r|r|r|r|r|}\hline
 name & degree & $n$ & $C_2-C_2(\Fund)$ & LY & $A_1$ & $A_2$ & $G_2$ & $D_4$ & $F_4$ & $E_6$ & $E_7$ & $\Ehalf$ \\ \hline
$\Fund$ & 0 & 1 & $0$ & 1 & 2 & 3 & 7 & 8 & 26 & 27 & 56 & 57 \\
$F_{8,0}$ & 1 & 2 & $8\mathfrak n$ & -1 & 0 & 6 & 27 & 56 & 273 & 351 & 912 & 1045 \\
$F_{12,2}$ & 1 & 3 & $12\mathfrak n+2$ & 1 & 4 & 15 & 64 & 160 & 1053 & 1728 & 6480 & 9728 \\
$F_{12,-4}$ & 2 & 2 & $12\mathfrak n-4$ & -1 & -2 & 0 & 14 & 56 & 324 & 351 & 0 & -1520 \\
$F_{18,0}$ & 2 & 3 & $18\mathfrak n$ & 0 & -4 & 0 & 77 & 448 & 4096 & 7371 & 27664 & 38760 \\
$F_{12,-12}$ & 3 & 0,1,2 & $12\mathfrak n-12$ & 0 & 0 & 0 & 1 & 8 & 52 & 0 & -912 & -2640 \\
$F_{20,0}$ & 2 & 3 & $20\mathfrak n$ & -1 & 0 & 0 & 0 & 112 & 2652 & 7722 & 51072 & 102410 \\
$F_{20,4}$ & 2 & 4 & $20\mathfrak n+4$ & -1 & 0 & 24 & 189 & 840 & 8424 & 17550 & 86184 & 150480 \\
$F_{24,4}$ & 2 & 4 & $24\mathfrak n+4$ & 0 & 0 & 15 & 182 & 1296 & 19278 & 51975 & 362880 & 812592 \\
$F_{24,8}$ & 2 & 5 & $24\mathfrak n+8$ & 1 & 6 & 42 & 286 & 1400 & 17901 & 46332 & 320112 & 723520 \\
$F_{8,-24}$ & 4 & 0 & $8\mathfrak n-24$ & 0 & 0 & 0 & 0 & 0 & 1 & 0 & -56 & -190 \\
$F_{20,-6}$ & 3 & 3 & $20\mathfrak n-6$ & 1 & 0 & -6 & 0 & 160 & 1274 & 0 & -27664 & -87040 \\
$F_{24,0}$ & 3 & 4 & $24\mathfrak n$ & 0 & 0 & 0 & 77 & 840 & 10829 & 19305 & 0 & -237405 \\
$F_{24,-6}$ & 3 & 3 & $24\mathfrak n-6$ & -1 & 0 & 0 & -64 & -448 & -2652 & 0 & 24320 & 0 \\
$F_{24,-4}$ & 3 & -- & $24\mathfrak n-4$ & 1 & 0 & -15 & -77 & -112 & 0 & 0 & 0 & 25840 \\
$F_{18,-16}$ & 4 & -- & $18\mathfrak n-16$ & 0 & 0 & 0 & -1 & 0 & 0 & -351 & -6480 & -17765 \\
$F_{24,-8}$ & 4 & 4 & $24\mathfrak n-8$ & 0 & 2 & 6 & 0 & 0 & 1053 & 0 & -86184 & -392445 \\
$F_{32,12}$ & 3 & 6 & $32\mathfrak n+12$ & -1 & 0 & 60 & 729 & 6160 & 119119 & 393822 & 3635840 & 9741680 \\
$F_{36,18}$ & 3 & 7 & $36\mathfrak n+18$ & 1 & 8 & 90 & 896 & 7840 & 184756 & 741312 & 9405760 & 32248320 \\
$F_{28,2}$ & 3 & 4 & $28\mathfrak n+2$ & 1 & 0 & -15 & 0 & 1344 & 34749 & 112320 & 861840 & 1896960 \\
$F_{30,0}$ & 3 & 4 & $30\mathfrak n$ & 0 & 0 & 0 & -182 & -1344 & 0 & 54054 & 885248 & 2558160 \\
$F_{30,6}$ & 3 & 5 & $30\mathfrak n+6$ & 0 & -6 & 0 & 448 & 5600 & 106496 & 314496 & 2282280 & 4961280 \\
$F_{32,8}$ & 3 & 5 & $32\mathfrak n+8$ & 0 & 0 & 21 & 378 & 4536 & 107406 & 386100 & 3792096 & 10342080 \\
$F_{32,6}$ & 3 & 5 & $32\mathfrak n+6$ & -1 & 0 & 0 & 0 & 1568 & 76076 & 359424 & 4522000 & 13911040 \\
$F_{36,6}$ & 3 & 5 & $36\mathfrak n+6$ & 0 & 0 & -21 & 0 & 4800 & 205751 & 967680 & 13069056 & 44233728 \\
$F_{28,0}$ & 3 & 4 & $28\mathfrak n$ & 0 & 0 & -24 & 0 & 1296 & 19448 & 34398 & 0 & -347490 \\
$F_{36,12}$ & 3 & 6 & $36\mathfrak n+12$ & 0 & 0 & 48 & 924 & 12936 & 379848 & 1640925 & 21633248 & 74186640 \\
\hline
\end{tabular}}
\end{center}
\label{tab:values}
\end{table}

\begin{table}[H]
\caption{Quantum dimensions of the fermionic pieces relative to $\Fund$: $\dim_qf/\dim_q\Fund=\prod_i[x_i]/\prod_j[y_j]$, $[x]=(q^x-q^{-x})/(q-q^{-1})$, $\mathfrak n=\hv/6$.  The last column lists the members on which the formula was fitted and verified.}
\begin{center}\footnotesize
\resizebox{\textwidth}{!}{\begin{tabular}{|c|p{6.1cm}|p{5.4cm}|c|}\hline
 $f$ & numerator $x_i$ & denominator $y_j$ & members \\ \hline
 $F_{8,0}$ & $3\mathfrak n{-}1$, $3\mathfrak n$, $6\mathfrak n{+}1$ & $\mathfrak n$, $\mathfrak n{+}1$, $2\mathfrak n{+}1$ & $A_2$, $G_2$, $D_4$, $F_4$, $E_6$, $E_7$ \\
 $F_{12,2}$ & $3\mathfrak n$, $4\mathfrak n$, $5\mathfrak n$, $6\mathfrak n{+}2$ & $1$, $\mathfrak n{+}1$, $2\mathfrak n{+}1$, $3\mathfrak n{+}1$ & all seven \\
 $F_{12,-4}$ & $3{-}\mathfrak n$, $2\mathfrak n{-}1$, $3\mathfrak n$, $4\mathfrak n$, $5\mathfrak n$, $6\mathfrak n{+}1$ & $1$, $\mathfrak n$, $\mathfrak n{+}1$, $2\mathfrak n{+}1$, $2\mathfrak n{+}2$, $3\mathfrak n{+}2$ & $A_1$, $G_2$, $D_4$, $F_4$, $E_6$ \\
 $F_{18,0}$ & $2\mathfrak n{-}2$, $2\mathfrak n{-}1$, $2\mathfrak n$, $4\mathfrak n{-}1$, $4\mathfrak n$, $4\mathfrak n{+}1$, $6\mathfrak n{+}1$, $6\mathfrak n{+}2$ & $\mathfrak n{-}1$, $\mathfrak n$, $\mathfrak n$, $\mathfrak n{+}1$, $\mathfrak n{+}1$, $\mathfrak n{+}2$, $3\mathfrak n{+}1$, $3\mathfrak n{+}2$ & $A_1$, $G_2$, $F_4$, $E_6$, $E_7$ \\
 $F_{12,-12}$ & $2{-}\mathfrak n$, $\mathfrak n{+}5$, $2\mathfrak n{-}1$, $3\mathfrak n{-}1$, $3\mathfrak n$, $4\mathfrak n{-}1$, $4\mathfrak n$, $5\mathfrak n$, $6\mathfrak n{+}1$ & $1$, $\mathfrak n$, $\mathfrak n{+}1$, $\mathfrak n{+}2$, $2\mathfrak n{+}1$, $2\mathfrak n{+}2$, $3\mathfrak n{+}2$, $3\mathfrak n{+}3$, $4\mathfrak n{+}3$ & $G_2$, $D_4$, $F_4$, $E_7$ \\
 $F_{20,0}$ & $2\mathfrak n{-}1$, $3\mathfrak n{-}2$, $3\mathfrak n{-}1$, $3\mathfrak n$, $4\mathfrak n$, $5\mathfrak n{+}1$, $6\mathfrak n{+}1$, $6\mathfrak n{+}2$ & $1$, $\mathfrak n$, $\mathfrak n{+}1$, $\mathfrak n{+}2$, $2\mathfrak n$, $2\mathfrak n{+}1$, $2\mathfrak n{+}2$, $3\mathfrak n{+}1$ & $D_4$, $F_4$, $E_6$, $E_7$ \\
 $F_{20,4}$ & $3\mathfrak n{-}1$, $3\mathfrak n$, $4\mathfrak n$, $5\mathfrak n$, $6\mathfrak n{+}1$, $6\mathfrak n{+}3$ & $1$, $\mathfrak n$, $\mathfrak n{+}1$, $\mathfrak n{+}2$, $2\mathfrak n{+}1$, $2\mathfrak n{+}2$ & $A_2$, $G_2$, $D_4$, $F_4$, $E_6$, $E_7$ \\
 $F_{20,-6}$ & $4$, $2{-}\mathfrak n$, $2\mathfrak n$, $3\mathfrak n{-}2$, $3\mathfrak n{-}1$, $3\mathfrak n$, $4\mathfrak n$, $4\mathfrak n{+}1$, $5\mathfrak n$, $6\mathfrak n{+}1$, $6\mathfrak n{+}2$ & $1$, $2$, $\mathfrak n$, $\mathfrak n$, $\mathfrak n{+}1$, $\mathfrak n{+}1$, $2\mathfrak n{+}1$, $2\mathfrak n{+}2$, $2\mathfrak n{+}3$, $3\mathfrak n{+}1$, $4\mathfrak n{+}3$ & $A_2$, $D_4$, $F_4$, $E_7$ \\
 $F_{24,0}$ & $3{-}\mathfrak n$, $2\mathfrak n{-}1$, $3\mathfrak n{-}1$, $4\mathfrak n{-}1$, $4\mathfrak n{+}1$, $5\mathfrak n$, $5\mathfrak n{+}1$, $6\mathfrak n{+}1$, $6\mathfrak n{+}3$ & $1$, $1$, $\mathfrak n$, $\mathfrak n{+}1$, $\mathfrak n{+}1$, $2\mathfrak n{+}1$, $2\mathfrak n{+}1$, $2\mathfrak n{+}3$, $3\mathfrak n{+}3$ & $G_2$, $D_4$, $F_4$, $E_6$ \\
 $F_{24,4}$ & $3\mathfrak n{-}1$, $3\mathfrak n$, $4\mathfrak n{-}1$, $4\mathfrak n$, $5\mathfrak n$, $5\mathfrak n{+}1$, $6\mathfrak n{+}2$, $6\mathfrak n{+}3$ & $1$, $2$, $\mathfrak n$, $\mathfrak n{+}1$, $2\mathfrak n{+}1$, $2\mathfrak n{+}2$, $3\mathfrak n{+}1$, $3\mathfrak n{+}2$ & $A_2$, $G_2$, $D_4$, $F_4$, $E_6$, $E_7$ \\
 $F_{24,8}$ & $3\mathfrak n$, $4\mathfrak n$, $4\mathfrak n{+}1$, $5\mathfrak n$, $5\mathfrak n{+}1$, $6\mathfrak n{+}1$, $6\mathfrak n{+}4$ & $1$, $2$, $\mathfrak n{+}1$, $\mathfrak n{+}2$, $2\mathfrak n{+}1$, $2\mathfrak n{+}2$, $3\mathfrak n{+}2$ & all seven \\ \hline
 $F_{32,12}$ & $3\mathfrak n{-}1$, $3\mathfrak n$, $4\mathfrak n$, $4\mathfrak n{+}1$, $5\mathfrak n$, $5\mathfrak n{+}1$, $6\mathfrak n{+}1$, $6\mathfrak n{+}2$, $6\mathfrak n{+}5$ & $1$, $2$, $\mathfrak n$, $\mathfrak n{+}1$, $\mathfrak n{+}2$, $\mathfrak n{+}3$, $2\mathfrak n{+}1$, $2\mathfrak n{+}2$, $2\mathfrak n{+}3$ & $A_2$, $G_2$, $D_4$, $F_4$, $E_6$, $E_7$ \\
 $F_{36,18}$ & $3\mathfrak n$, $4\mathfrak n$, $4\mathfrak n{+}1$, $4\mathfrak n{+}2$, $5\mathfrak n$, $5\mathfrak n{+}1$, $5\mathfrak n{+}2$, $6\mathfrak n{+}1$, $6\mathfrak n{+}2$, $6\mathfrak n{+}6$ & $1$, $2$, $3$, $\mathfrak n{+}1$, $\mathfrak n{+}2$, $\mathfrak n{+}3$, $2\mathfrak n{+}1$, $2\mathfrak n{+}2$, $2\mathfrak n{+}3$, $3\mathfrak n{+}3$ & all seven \\
 $F_{28,2}$ & $2\mathfrak n{-}2$, $3\mathfrak n{-}2$, $3\mathfrak n{-}1$, $3\mathfrak n$, $3\mathfrak n$, $4\mathfrak n$, $5\mathfrak n$, $6\mathfrak n{+}1$, $6\mathfrak n{+}2$, $6\mathfrak n{+}3$ & $1$, $\mathfrak n{-}1$, $\mathfrak n$, $\mathfrak n{+}1$, $\mathfrak n{+}1$, $\mathfrak n{+}2$, $2\mathfrak n{+}1$, $2\mathfrak n{+}1$, $2\mathfrak n{+}2$, $2\mathfrak n{+}3$ & $A_2$, $F_4$, $E_6$, $E_7$ \\
 $F_{30,0}$ & $2\mathfrak n{-}3$, $2\mathfrak n{-}2$, $2\mathfrak n{-}1$, $3\mathfrak n{-}1$, $4\mathfrak n{-}1$, $4\mathfrak n$, $4\mathfrak n$, $4\mathfrak n{+}1$, $5\mathfrak n{+}1$, $6\mathfrak n{+}1$, $6\mathfrak n{+}2$, $6\mathfrak n{+}3$ & $1$, $\mathfrak n{-}1$, $\mathfrak n$, $\mathfrak n$, $\mathfrak n{+}1$, $\mathfrak n{+}1$, $\mathfrak n{+}2$, $\mathfrak n{+}3$, $2\mathfrak n{+}1$, $3\mathfrak n{+}1$, $3\mathfrak n{+}2$, $3\mathfrak n{+}3$ & $G_2$, $E_6$, $E_7$ \\
 $F_{28,0}$ & $3{-}\mathfrak n$, $3\mathfrak n{-}2$, $3\mathfrak n{-}1$, $3\mathfrak n$, $3\mathfrak n$, $4\mathfrak n{-}1$, $4\mathfrak n$, $5\mathfrak n{+}1$, $6\mathfrak n{+}1$, $6\mathfrak n{+}2$, $6\mathfrak n{+}3$ & $1$, $\mathfrak n$, $\mathfrak n$, $\mathfrak n{+}1$, $\mathfrak n{+}1$, $\mathfrak n{+}2$, $\mathfrak n{+}3$, $2\mathfrak n$, $2\mathfrak n{+}1$, $2\mathfrak n{+}2$, $4\mathfrak n{+}3$ & $A_2$, $D_4$, $F_4$, $E_6$ \\
 $F_{30,6}$ & $2\mathfrak n{-}2$, $2\mathfrak n{-}1$, $2\mathfrak n$, $3\mathfrak n$, $4\mathfrak n{-}1$, $4\mathfrak n$, $4\mathfrak n{+}1$, $4\mathfrak n{+}2$, $5\mathfrak n$, $6\mathfrak n{+}1$, $6\mathfrak n{+}2$, $6\mathfrak n{+}4$ & $1$, $\mathfrak n{-}1$, $\mathfrak n$, $\mathfrak n$, $\mathfrak n{+}1$, $\mathfrak n{+}1$, $\mathfrak n{+}2$, $\mathfrak n{+}3$, $2\mathfrak n{+}1$, $3\mathfrak n{+}1$, $3\mathfrak n{+}2$, $3\mathfrak n{+}3$ & $A_1$, $G_2$, $F_4$, $E_6$, $E_7$ \\
 $F_{32,8}$ & $3\mathfrak n{-}1$, $3\mathfrak n$, $3\mathfrak n$, $4\mathfrak n{-}1$, $4\mathfrak n$, $5\mathfrak n$, $5\mathfrak n{+}1$, $6\mathfrak n{+}1$, $6\mathfrak n{+}3$, $6\mathfrak n{+}4$ & $1$, $2$, $\mathfrak n$, $\mathfrak n{+}1$, $\mathfrak n{+}1$, $\mathfrak n{+}2$, $2\mathfrak n{+}1$, $2\mathfrak n{+}2$, $2\mathfrak n{+}3$, $3\mathfrak n{+}2$ & $A_2$, $G_2$, $D_4$, $F_4$, $E_6$, $E_7$ \\
 $F_{32,6}$ & $2\mathfrak n{-}1$, $3\mathfrak n{-}2$, $3\mathfrak n{-}1$, $3\mathfrak n$, $4\mathfrak n$, $4\mathfrak n$, $5\mathfrak n$, $5\mathfrak n{+}2$, $6\mathfrak n{+}1$, $6\mathfrak n{+}2$, $6\mathfrak n{+}4$ & $1$, $1$, $\mathfrak n$, $\mathfrak n{+}1$, $\mathfrak n{+}1$, $\mathfrak n{+}3$, $2\mathfrak n$, $2\mathfrak n{+}1$, $2\mathfrak n{+}2$, $2\mathfrak n{+}3$, $3\mathfrak n{+}2$ & $D_4$, $F_4$, $E_6$, $E_7$ \\
 $F_{36,6}$ & $2\mathfrak n{-}2$, $3\mathfrak n{-}2$, $3\mathfrak n{-}1$, $3\mathfrak n$, $4\mathfrak n{-}1$, $4\mathfrak n$, $4\mathfrak n$, $4\mathfrak n{+}1$, $5\mathfrak n$, $5\mathfrak n{+}1$, $5\mathfrak n{+}2$, $6\mathfrak n{+}2$, $6\mathfrak n{+}3$, $6\mathfrak n{+}4$ & $1$, $2$, $3$, $\mathfrak n{-}1$, $\mathfrak n$, $\mathfrak n{+}1$, $2\mathfrak n$, $2\mathfrak n{+}1$, $2\mathfrak n{+}1$, $2\mathfrak n{+}2$, $3\mathfrak n{+}1$, $3\mathfrak n{+}2$, $3\mathfrak n{+}3$, $4\mathfrak n{+}3$ & $A_2$, $F_4$, $E_6$, $E_7$ \\
 $F_{36,12}$ & $3\mathfrak n{-}1$, $3\mathfrak n$, $4\mathfrak n{-}1$, $4\mathfrak n$, $4\mathfrak n{+}1$, $5\mathfrak n$, $5\mathfrak n{+}1$, $5\mathfrak n{+}2$, $6\mathfrak n{+}1$, $6\mathfrak n{+}3$, $6\mathfrak n{+}5$ & $1$, $1$, $3$, $\mathfrak n$, $\mathfrak n{+}1$, $\mathfrak n{+}2$, $2\mathfrak n{+}1$, $2\mathfrak n{+}2$, $2\mathfrak n{+}3$, $3\mathfrak n{+}2$, $3\mathfrak n{+}3$ & $A_2$, $G_2$, $D_4$, $F_4$, $E_6$, $E_7$ \\
 $F_{24,-8}$ & $2{-}\mathfrak n$, $\mathfrak n{+}5$, $2\mathfrak n{-}2$, $3\mathfrak n{-}2$, $3\mathfrak n$, $4\mathfrak n{-}1$, $4\mathfrak n$, $4\mathfrak n{+}1$, $5\mathfrak n$, $5\mathfrak n{+}1$, $6\mathfrak n{+}1$, $6\mathfrak n{+}3$ & $1$, $1$, $\mathfrak n$, $\mathfrak n{+}1$, $\mathfrak n{+}1$, $\mathfrak n{+}2$, $2\mathfrak n{+}1$, $2\mathfrak n{+}1$, $2\mathfrak n{+}2$, $3\mathfrak n{+}2$, $3\mathfrak n{+}4$, $4\mathfrak n{+}4$ & $A_1$, $A_2$, $F_4$, $E_7$ \\
\hline
\end{tabular}}
\end{center}
\label{tab:fq}
\end{table}

\begin{table}[H]
\caption{The four quantum dimensions not fixed by the members, from the sum rules \eqref{eq:qsum} (notation of Table~\ref{tab:fq}).}
\begin{center}\footnotesize
\begin{tabular}{|c|p{6.3cm}|p{5.5cm}|}\hline
 $f$ & numerator $x_i$ & denominator $y_j$ \\ \hline
 $F_{24,-6}$ & $4{-}\mathfrak n$, $\mathfrak n{-}2$, $2\mathfrak n{-}2$, $2\mathfrak n{-}1$, $3\mathfrak n{-}1$, $3\mathfrak n$, $4\mathfrak n$, $4\mathfrak n$, $5\mathfrak n$, $5\mathfrak n{+}1$, $6\mathfrak n{+}1$, $6\mathfrak n{+}2$ & $1$, $1$, $\mathfrak n{-}1$, $\mathfrak n$, $\mathfrak n{+}1$, $\mathfrak n{+}2$, $2\mathfrak n$, $2\mathfrak n{+}1$, $2\mathfrak n{+}2$, $2\mathfrak n{+}3$, $3\mathfrak n{+}1$, $3\mathfrak n{+}3$ \\
 $F_{24,-4}$ & $\mathfrak n{-}3$, $\mathfrak n{-}2$, $2\mathfrak n{-}3$, $3\mathfrak n{-}1$, $3\mathfrak n$, $4\mathfrak n$, $4\mathfrak n{+}1$, $5\mathfrak n$, $5\mathfrak n{+}1$, $6\mathfrak n{+}1$, $6\mathfrak n{+}2$ & $1$, $2$, $\mathfrak n$, $\mathfrak n{+}1$, $\mathfrak n{+}1$, $\mathfrak n{+}2$, $2\mathfrak n{+}1$, $2\mathfrak n{+}2$, $2\mathfrak n{+}3$, $3\mathfrak n{+}1$, $3\mathfrak n{+}2$ \\
 $F_{18,-16}$ & $3{-}2\mathfrak n$, $3$, $2\mathfrak n{-}2$, $2\mathfrak n{-}1$, $2\mathfrak n$, $2\mathfrak n{+}6$, $3\mathfrak n{-}1$, $3\mathfrak n$, $4\mathfrak n{-}1$, $4\mathfrak n$, $4\mathfrak n{+}1$, $5\mathfrak n$, $6\mathfrak n{+}1$, $6\mathfrak n{+}2$ & $1$, $\mathfrak n$, $\mathfrak n$, $\mathfrak n{+}1$, $\mathfrak n{+}1$, $\mathfrak n{+}2$, $\mathfrak n{+}3$, $2\mathfrak n{+}1$, $2\mathfrak n{+}2$, $3\mathfrak n{+}1$, $3\mathfrak n{+}2$, $3\mathfrak n{+}3$, $3\mathfrak n{+}4$, $5\mathfrak n{+}4$ \\
 $F_{8,-24}$ & $2{-}\mathfrak n$, $3$, $2\mathfrak n{-}2$, $2\mathfrak n{-}1$, $3\mathfrak n{-}2$, $3\mathfrak n{-}1$, $3\mathfrak n$, $3\mathfrak n{+}7$, $4\mathfrak n{-}1$, $4\mathfrak n$, $5\mathfrak n$, $6\mathfrak n{+}1$ & $1$, $\mathfrak n$, $\mathfrak n{+}1$, $\mathfrak n{+}2$, $2\mathfrak n{+}1$, $2\mathfrak n{+}2$, $2\mathfrak n{+}3$, $3\mathfrak n{+}2$, $3\mathfrak n{+}3$, $4\mathfrak n{+}3$, $4\mathfrak n{+}4$, $5\mathfrak n{+}4$ \\
\hline
\end{tabular}
\end{center}
\label{tab:fq4}\end{table}

\subsection{Degree four}

Tables~\ref{tab:deg4}--\ref{tab:deg4v} list the degree-four pieces and their pair products.
\begin{table}[H]
\caption{The first $21$ pieces of the degree-four reconstruction. The Casimir line $(a,b)$ means $C_2-C_2(\Fund)=a\mathfrak n+b$. The remaining columns give the pair product in the notation of Table~\ref{tab:fq}, its $E_7$ weight in Dynkin labels, and its $\Ehalf$ dimension $57\,r_X(4)$ for the piece $X$. A minus sign denotes a signed Weyl reflection and $0$ denotes a vanishing piece.}
\begin{center}\scriptsize
\resizebox{\textwidth}{!}{\begin{tabular}{|c|c|>{\raggedright\arraybackslash}p{4.7cm}|>{\raggedright\arraybackslash}p{3.7cm}|c|r|}\hline
 piece & $(a,b)$ & numerator $x_i$ & denominator $y_j$ & $E_7$ weight & $\Ehalf$ \\ \hline
 $F_{32,0}$ & $(32,0)$ & $-4$, $\mathfrak n{-}2$, $2\mathfrak n{-}1$, $3\mathfrak n{-}2$, $3\mathfrak n{-}1$, $3\mathfrak n$, $4\mathfrak n{-}1$, $4\mathfrak n{+}1$, $4\mathfrak n{+}2$, $5\mathfrak n$, $5\mathfrak n{+}1$, $6\mathfrak n{+}1$, $6\mathfrak n{+}2$, $6\mathfrak n{+}4$ & $2$, $\mathfrak n$, $\mathfrak n$, $\mathfrak n{+}1$, $\mathfrak n{+}1$, $\mathfrak n{+}2$, $2\mathfrak n{+}1$, $2\mathfrak n{+}1$, $2\mathfrak n{+}2$, $2\mathfrak n{+}4$, $3\mathfrak n{+}2$, $4\mathfrak n{+}4$ & -(1000100) & $-11316305$ \\
 $F'_{32,0}$ & $(32,0)$ & $3{-}\mathfrak n$, $2\mathfrak n{-}2$, $3\mathfrak n{-}2$, $3\mathfrak n{-}1$, $3\mathfrak n$, $4\mathfrak n{-}1$, $4\mathfrak n{+}1$, $5\mathfrak n$, $5\mathfrak n{+}2$, $6\mathfrak n{+}1$, $6\mathfrak n{+}2$, $6\mathfrak n{+}3$ & $\mathfrak n$, $\mathfrak n$, $\mathfrak n{+}1$, $\mathfrak n{+}2$, $\mathfrak n{+}2$, $2\mathfrak n{+}1$, $2\mathfrak n{+}2$, $2\mathfrak n{+}2$, $2\mathfrak n{+}3$, $3\mathfrak n{+}3$ & 0 & $-2078505$ \\
 $F_{36,0}$ & $(36,0)$ & $4{-}\mathfrak n$, $\mathfrak n{-}2$, $2\mathfrak n{-}2$, $2\mathfrak n{-}1$, $3\mathfrak n{-}1$, $3\mathfrak n{-}1$, $4\mathfrak n{-}1$, $4\mathfrak n$, $4\mathfrak n{+}1$, $5\mathfrak n$, $5\mathfrak n{+}1$, $5\mathfrak n{+}2$, $6\mathfrak n{+}1$, $6\mathfrak n{+}2$, $6\mathfrak n{+}4$ & $\mathfrak n{-}1$, $\mathfrak n$, $\mathfrak n{+}1$, $\mathfrak n{+}1$, $\mathfrak n{+}2$, $2\mathfrak n$, $2\mathfrak n{+}1$, $2\mathfrak n{+}2$, $2\mathfrak n{+}2$, $2\mathfrak n{+}4$, $3\mathfrak n{+}2$, $3\mathfrak n{+}4$ & (1000003) & $0$ \\
 $F_{36,8}$ & $(36,8)$ & $3{-}\mathfrak n$, $2\mathfrak n{-}1$, $3\mathfrak n{-}1$, $3\mathfrak n$, $4\mathfrak n{-}1$, $4\mathfrak n$, $4\mathfrak n{+}2$, $5\mathfrak n$, $5\mathfrak n{+}1$, $5\mathfrak n{+}2$, $6\mathfrak n{+}1$, $6\mathfrak n{+}2$, $6\mathfrak n{+}5$ & $2$, $\mathfrak n$, $\mathfrak n{+}1$, $\mathfrak n{+}1$, $\mathfrak n{+}2$, $2\mathfrak n{+}1$, $2\mathfrak n{+}1$, $2\mathfrak n{+}2$, $2\mathfrak n{+}4$, $3\mathfrak n{+}1$, $3\mathfrak n{+}4$ & 0 & $-16334395$ \\
 $F_{38,6}$ & $(38,6)$ & $2\mathfrak n{-}2$, $2\mathfrak n{-}1$, $2\mathfrak n$, $3\mathfrak n{-}2$, $3\mathfrak n{-}1$, $3\mathfrak n$, $4\mathfrak n{-}1$, $4\mathfrak n$, $4\mathfrak n{+}1$, $4\mathfrak n{+}2$, $5\mathfrak n$, $6\mathfrak n{+}1$, $6\mathfrak n{+}2$, $6\mathfrak n{+}3$, $6\mathfrak n{+}4$ & $1$, $\mathfrak n{-}1$, $\mathfrak n$, $\mathfrak n$, $\mathfrak n{+}1$, $\mathfrak n{+}1$, $\mathfrak n{+}1$, $\mathfrak n{+}2$, $\mathfrak n{+}2$, $\mathfrak n{+}3$, $2\mathfrak n{+}1$, $2\mathfrak n{+}3$, $3\mathfrak n{+}1$, $3\mathfrak n{+}2$, $3\mathfrak n{+}3$ & (0000110) & $44651520$ \\
 $F_{40,4}$ & $(40,4)$ & $2\mathfrak n{-}3$, $2\mathfrak n{-}2$, $3\mathfrak n{-}2$, $3\mathfrak n{-}1$, $3\mathfrak n{-}1$, $3\mathfrak n$, $3\mathfrak n$, $4\mathfrak n$, $4\mathfrak n{+}1$, $5\mathfrak n$, $5\mathfrak n{+}1$, $6\mathfrak n{+}1$, $6\mathfrak n{+}2$, $6\mathfrak n{+}3$, $6\mathfrak n{+}4$ & $1$, $2$, $\mathfrak n{-}1$, $\mathfrak n$, $\mathfrak n$, $\mathfrak n{+}1$, $\mathfrak n{+}1$, $\mathfrak n{+}2$, $2\mathfrak n{+}1$, $2\mathfrak n{+}1$, $2\mathfrak n{+}2$, $2\mathfrak n{+}2$, $2\mathfrak n{+}3$, $2\mathfrak n{+}4$, $3\mathfrak n{+}2$ & (0000102) & $77597520$ \\
 $F_{40,8}$ & $(40,8)$ & $3{-}\mathfrak n$, $3\mathfrak n{-}2$, $3\mathfrak n{-}1$, $3\mathfrak n$, $3\mathfrak n$, $4\mathfrak n{-}1$, $4\mathfrak n$, $4\mathfrak n{+}1$, $5\mathfrak n$, $5\mathfrak n{+}2$, $6\mathfrak n{+}1$, $6\mathfrak n{+}2$, $6\mathfrak n{+}3$, $6\mathfrak n{+}5$ & $\mathfrak n$, $\mathfrak n$, $\mathfrak n{+}1$, $\mathfrak n{+}1$, $\mathfrak n{+}2$, $\mathfrak n{+}2$, $\mathfrak n{+}4$, $2\mathfrak n{+}1$, $2\mathfrak n{+}1$, $2\mathfrak n{+}2$, $2\mathfrak n{+}3$, $4\mathfrak n{+}4$ & 0 & $-40184430$ \\
 $F'_{40,8}$ & $(40,8)$ & $2\mathfrak n{-}1$, $3\mathfrak n{-}2$, $3\mathfrak n{-}1$, $3\mathfrak n{-}1$, $3\mathfrak n$, $3\mathfrak n$, $4\mathfrak n{-}1$, $4\mathfrak n$, $5\mathfrak n$, $5\mathfrak n{+}3$, $6\mathfrak n{+}1$, $6\mathfrak n{+}2$, $6\mathfrak n{+}3$, $6\mathfrak n{+}4$ & $1$, $2$, $\mathfrak n$, $\mathfrak n{+}1$, $\mathfrak n{+}1$, $\mathfrak n{+}2$, $\mathfrak n{+}2$, $\mathfrak n{+}3$, $2\mathfrak n{+}1$, $2\mathfrak n{+}1$, $2\mathfrak n{+}2$, $2\mathfrak n{+}2$, $2\mathfrak n{+}3$, $3\mathfrak n{+}2$ & (0000021) & $59991360$ \\
 $F_{40,10}$ & $(40,10)$ & $2\mathfrak n{-}2$, $3\mathfrak n{-}2$, $3\mathfrak n{-}1$, $3\mathfrak n$, $3\mathfrak n$, $4\mathfrak n$, $4\mathfrak n$, $5\mathfrak n$, $5\mathfrak n{+}1$, $6\mathfrak n{+}1$, $6\mathfrak n{+}2$, $6\mathfrak n{+}3$, $6\mathfrak n{+}5$ & $\mathfrak n{-}1$, $\mathfrak n$, $\mathfrak n{+}1$, $\mathfrak n{+}1$, $\mathfrak n{+}2$, $\mathfrak n{+}3$, $2\mathfrak n{+}1$, $2\mathfrak n{+}1$, $2\mathfrak n{+}2$, $2\mathfrak n{+}3$, $2\mathfrak n{+}4$ & (1100010) & $220047360$ \\
 $F_{42,8}$ & $(42,8)$ & $2\mathfrak n{-}3$, $2\mathfrak n{-}2$, $2\mathfrak n{-}1$, $3\mathfrak n{-}1$, $3\mathfrak n$, $4\mathfrak n{-}1$, $4\mathfrak n$, $4\mathfrak n$, $4\mathfrak n{+}1$, $4\mathfrak n{+}2$, $5\mathfrak n$, $5\mathfrak n{+}2$, $6\mathfrak n{+}1$, $6\mathfrak n{+}2$, $6\mathfrak n{+}3$, $6\mathfrak n{+}5$ & $1$, $1$, $\mathfrak n{-}1$, $\mathfrak n$, $\mathfrak n$, $\mathfrak n{+}1$, $\mathfrak n{+}1$, $\mathfrak n{+}2$, $\mathfrak n{+}2$, $\mathfrak n{+}4$, $2\mathfrak n{+}1$, $2\mathfrak n{+}2$, $3\mathfrak n{+}1$, $3\mathfrak n{+}2$, $3\mathfrak n{+}3$, $3\mathfrak n{+}4$ & (1100002) & $306019890$ \\
 $F_{42,12}$ & $(42,12)$ & $2\mathfrak n{-}2$, $2\mathfrak n{-}1$, $3\mathfrak n{-}1$, $3\mathfrak n$, $4\mathfrak n{-}1$, $4\mathfrak n$, $4\mathfrak n$, $4\mathfrak n{+}1$, $4\mathfrak n{+}3$, $5\mathfrak n$, $5\mathfrak n{+}1$, $6\mathfrak n{+}1$, $6\mathfrak n{+}2$, $6\mathfrak n{+}4$, $6\mathfrak n{+}5$ & $2$, $\mathfrak n{-}1$, $\mathfrak n$, $\mathfrak n$, $\mathfrak n{+}1$, $\mathfrak n{+}1$, $\mathfrak n{+}2$, $\mathfrak n{+}2$, $\mathfrak n{+}3$, $2\mathfrak n{+}3$, $3\mathfrak n{+}1$, $3\mathfrak n{+}2$, $3\mathfrak n{+}3$, $3\mathfrak n{+}4$ & (0010100) & $298994640$ \\
\hline\end{tabular}}\end{center}\label{tab:deg4}\end{table}

\begin{table}[H]
\caption{Table~\ref{tab:deg4}, continued.}
\begin{center}\scriptsize
\resizebox{\textwidth}{!}{\begin{tabular}{|c|c|>{\raggedright\arraybackslash}p{4.7cm}|>{\raggedright\arraybackslash}p{3.7cm}|c|r|}\hline
 piece & $(a,b)$ & numerator $x_i$ & denominator $y_j$ & $E_7$ weight & $\Ehalf$ \\ \hline
 $F_{42,16}$ & $(42,16)$ & $2\mathfrak n{-}2$, $2\mathfrak n{-}1$, $2\mathfrak n$, $3\mathfrak n$, $4\mathfrak n{-}1$, $4\mathfrak n$, $4\mathfrak n{+}1$, $4\mathfrak n{+}2$, $4\mathfrak n{+}3$, $5\mathfrak n$, $5\mathfrak n{+}1$, $6\mathfrak n{+}1$, $6\mathfrak n{+}2$, $6\mathfrak n{+}3$, $6\mathfrak n{+}6$ & $1$, $2$, $\mathfrak n{-}1$, $\mathfrak n$, $\mathfrak n$, $\mathfrak n{+}1$, $\mathfrak n{+}1$, $\mathfrak n{+}2$, $\mathfrak n{+}3$, $\mathfrak n{+}4$, $2\mathfrak n{+}1$, $2\mathfrak n{+}2$, $3\mathfrak n{+}2$, $3\mathfrak n{+}3$, $3\mathfrak n{+}4$ & (2000100) & $290801745$ \\
 $F_{44,12}$ & $(44,12)$ & $2\mathfrak n{-}1$, $3\mathfrak n{-}2$, $3\mathfrak n{-}1$, $3\mathfrak n$, $4\mathfrak n{-}1$, $4\mathfrak n$, $4\mathfrak n$, $4\mathfrak n{+}1$, $5\mathfrak n$, $5\mathfrak n{+}1$, $5\mathfrak n{+}2$, $6\mathfrak n{+}1$, $6\mathfrak n{+}3$, $6\mathfrak n{+}4$, $6\mathfrak n{+}5$ & $1$, $2$, $3$, $\mathfrak n$, $\mathfrak n$, $\mathfrak n{+}1$, $\mathfrak n{+}1$, $\mathfrak n{+}2$, $2\mathfrak n{+}1$, $2\mathfrak n{+}1$, $2\mathfrak n{+}2$, $2\mathfrak n{+}2$, $2\mathfrak n{+}3$, $3\mathfrak n{+}4$, $4\mathfrak n{+}3$ & (0101000) & $446421360$ \\
 $F'_{44,12}$ & $(44,12)$ & $2\mathfrak n{-}1$, $3\mathfrak n{-}2$, $3\mathfrak n{-}1$, $3\mathfrak n$, $3\mathfrak n$, $4\mathfrak n{-}1$, $4\mathfrak n$, $4\mathfrak n{+}1$, $4\mathfrak n{+}2$, $5\mathfrak n$, $5\mathfrak n{+}1$, $5\mathfrak n{+}3$, $6\mathfrak n{+}1$, $6\mathfrak n{+}2$, $6\mathfrak n{+}4$, $6\mathfrak n{+}5$ & $1$, $1$, $2$, $\mathfrak n$, $\mathfrak n$, $\mathfrak n{+}1$, $\mathfrak n{+}2$, $\mathfrak n{+}3$, $2\mathfrak n{+}1$, $2\mathfrak n{+}1$, $2\mathfrak n{+}2$, $2\mathfrak n{+}2$, $2\mathfrak n{+}4$, $3\mathfrak n{+}2$, $3\mathfrak n{+}3$, $4\mathfrak n{+}3$ & (0010011) & $908027120$ \\
 $F_{44,16}$ & $(44,16)$ & $2\mathfrak n{-}1$, $3\mathfrak n{-}2$, $3\mathfrak n{-}1$, $3\mathfrak n$, $4\mathfrak n$, $4\mathfrak n$, $4\mathfrak n{+}1$, $5\mathfrak n$, $5\mathfrak n{+}1$, $5\mathfrak n{+}3$, $6\mathfrak n{+}1$, $6\mathfrak n{+}2$, $6\mathfrak n{+}3$, $6\mathfrak n{+}6$ & $1$, $1$, $2$, $\mathfrak n$, $\mathfrak n{+}1$, $\mathfrak n{+}1$, $\mathfrak n{+}2$, $\mathfrak n{+}4$, $2\mathfrak n$, $2\mathfrak n{+}1$, $2\mathfrak n{+}2$, $2\mathfrak n{+}3$, $2\mathfrak n{+}4$, $3\mathfrak n{+}3$ & (2000011) & $851809140$ \\
 $F_{44,18}$ & $(44,18)$ & $3\mathfrak n{-}1$, $3\mathfrak n$, $3\mathfrak n$, $4\mathfrak n{-}1$, $4\mathfrak n$, $4\mathfrak n{+}1$, $5\mathfrak n$, $5\mathfrak n{+}1$, $5\mathfrak n{+}2$, $6\mathfrak n{+}1$, $6\mathfrak n{+}2$, $6\mathfrak n{+}4$, $6\mathfrak n{+}6$ & $1$, $1$, $3$, $\mathfrak n$, $\mathfrak n{+}1$, $\mathfrak n{+}1$, $\mathfrak n{+}2$, $\mathfrak n{+}3$, $2\mathfrak n{+}1$, $2\mathfrak n{+}2$, $2\mathfrak n{+}3$, $2\mathfrak n{+}4$, $3\mathfrak n{+}3$ & (1110000) & $827706880$ \\
 $F_{44,24}$ & $(44,24)$ & $3\mathfrak n{-}1$, $3\mathfrak n$, $4\mathfrak n$, $4\mathfrak n{+}1$, $4\mathfrak n{+}2$, $5\mathfrak n$, $5\mathfrak n{+}1$, $5\mathfrak n{+}2$, $6\mathfrak n{+}1$, $6\mathfrak n{+}2$, $6\mathfrak n{+}3$, $6\mathfrak n{+}7$ & $1$, $2$, $3$, $\mathfrak n$, $\mathfrak n{+}1$, $\mathfrak n{+}2$, $\mathfrak n{+}3$, $\mathfrak n{+}4$, $2\mathfrak n{+}1$, $2\mathfrak n{+}2$, $2\mathfrak n{+}3$, $2\mathfrak n{+}4$ & (3100000) & $386601930$ \\
 $F_{48,16}$ & $(48,16)$ & $2\mathfrak n{-}2$, $3\mathfrak n{-}2$, $3\mathfrak n{-}1$, $3\mathfrak n$, $4\mathfrak n{-}1$, $4\mathfrak n$, $4\mathfrak n$, $4\mathfrak n{+}1$, $4\mathfrak n{+}2$, $5\mathfrak n$, $5\mathfrak n{+}1$, $5\mathfrak n{+}2$, $5\mathfrak n{+}3$, $6\mathfrak n{+}1$, $6\mathfrak n{+}3$, $6\mathfrak n{+}4$, $6\mathfrak n{+}6$ & $1$, $1$, $2$, $4$, $\mathfrak n{-}1$, $\mathfrak n$, $\mathfrak n{+}1$, $\mathfrak n{+}2$, $2\mathfrak n$, $2\mathfrak n{+}1$, $2\mathfrak n{+}2$, $2\mathfrak n{+}2$, $2\mathfrak n{+}3$, $3\mathfrak n{+}2$, $3\mathfrak n{+}3$, $3\mathfrak n{+}4$, $4\mathfrak n{+}4$ & (1001001) & $4170120570$ \\
 $F_{48,20}$ & $(48,20)$ & $3\mathfrak n{-}1$, $3\mathfrak n$, $3\mathfrak n$, $4\mathfrak n{-}1$, $4\mathfrak n$, $4\mathfrak n$, $4\mathfrak n{+}1$, $5\mathfrak n$, $5\mathfrak n{+}1$, $5\mathfrak n{+}2$, $5\mathfrak n{+}3$, $6\mathfrak n{+}1$, $6\mathfrak n{+}2$, $6\mathfrak n{+}5$, $6\mathfrak n{+}6$ & $1$, $2$, $2$, $3$, $\mathfrak n$, $\mathfrak n{+}1$, $\mathfrak n{+}1$, $\mathfrak n{+}2$, $2\mathfrak n{+}1$, $2\mathfrak n{+}2$, $2\mathfrak n{+}3$, $2\mathfrak n{+}4$, $3\mathfrak n{+}2$, $3\mathfrak n{+}3$, $3\mathfrak n{+}4$ & (0020001) & $2464645040$ \\
 $F_{48,24}$ & $(48,24)$ & $3\mathfrak n{-}1$, $3\mathfrak n$, $4\mathfrak n{-}1$, $4\mathfrak n$, $4\mathfrak n{+}1$, $4\mathfrak n{+}2$, $5\mathfrak n$, $5\mathfrak n{+}1$, $5\mathfrak n{+}2$, $5\mathfrak n{+}3$, $6\mathfrak n{+}1$, $6\mathfrak n{+}2$, $6\mathfrak n{+}4$, $6\mathfrak n{+}7$ & $1$, $1$, $2$, $4$, $\mathfrak n$, $\mathfrak n{+}1$, $\mathfrak n{+}2$, $\mathfrak n{+}3$, $2\mathfrak n{+}1$, $2\mathfrak n{+}2$, $2\mathfrak n{+}3$, $2\mathfrak n{+}4$, $3\mathfrak n{+}3$, $3\mathfrak n{+}4$ & (2010001) & $3457939485$ \\
 $F_{48,32}$ & $(48,32)$ & $3\mathfrak n$, $4\mathfrak n$, $4\mathfrak n{+}1$, $4\mathfrak n{+}2$, $4\mathfrak n{+}3$, $5\mathfrak n$, $5\mathfrak n{+}1$, $5\mathfrak n{+}2$, $5\mathfrak n{+}3$, $6\mathfrak n{+}1$, $6\mathfrak n{+}2$, $6\mathfrak n{+}3$, $6\mathfrak n{+}8$ & $1$, $2$, $3$, $4$, $\mathfrak n{+}1$, $\mathfrak n{+}2$, $\mathfrak n{+}3$, $\mathfrak n{+}4$, $2\mathfrak n{+}1$, $2\mathfrak n{+}2$, $2\mathfrak n{+}3$, $2\mathfrak n{+}4$, $3\mathfrak n{+}4$ & (4000001) & $990880020$ \\
\hline\end{tabular}}\end{center}\label{tab:deg4b}\end{table}

\begin{table}[H]
\caption{The eight additional degree-four pieces determined by Proposition~\ref{prop:deg4rank}: Casimir line, pair product and signed dimensions $\dim\Fund\cdot r_X$ for the piece $X$ at $A_1,\dots,E_7$ and $\Ehalf$.}
\begin{center}\scriptsize
\resizebox{\textwidth}{!}{\begin{tabular}{|c|c|>{\raggedright\arraybackslash}p{4.4cm}|>{\raggedright\arraybackslash}p{3.2cm}|>{\raggedright\arraybackslash}p{4.2cm}|}\hline
 piece & $(a,b)$ & numerator $x_i$ & denominator $y_j$ & values at $A_1,\dots,E_7$; $\Ehalf$ \\ \hline
 $F_{24,-12}$ & $(24,-12)$ & $3$, $\mathfrak n{-}4$, $\mathfrak n{-}1$, $\mathfrak n{+}5$, $2\mathfrak n{-}2$, $3\mathfrak n{-}1$, $3\mathfrak n$, $3\mathfrak n$, $4\mathfrak n{-}1$, $4\mathfrak n$, $4\mathfrak n{+}1$, $5\mathfrak n$, $5\mathfrak n{+}1$, $6\mathfrak n{+}1$, $6\mathfrak n{+}2$ & $2$, $\mathfrak n$, $\mathfrak n$, $\mathfrak n{+}1$, $\mathfrak n{+}1$, $\mathfrak n{+}3$, $2\mathfrak n{+}2$, $2\mathfrak n{+}2$, $2\mathfrak n{+}3$, $3\mathfrak n{+}1$, $3\mathfrak n{+}2$, $3\mathfrak n{+}4$, $4\mathfrak n{+}3$ & $0$, $-3$, $-14$, $0$, $-1274$, $-7371$, $-51072$; $0$ \\
 $F_{28,-8}$ & $(28,-8)$ & $-5{-}\mathfrak n$, $2\mathfrak n{-}3$, $2\mathfrak n{-}2$, $2\mathfrak n{-}1$, $3\mathfrak n{-}2$, $3\mathfrak n{-}1$, $3\mathfrak n$, $3\mathfrak n$, $4\mathfrak n$, $5\mathfrak n$, $5\mathfrak n{+}1$, $6\mathfrak n{+}1$, $6\mathfrak n{+}2$, $6\mathfrak n{+}3$ & $\mathfrak n{-}1$, $\mathfrak n$, $\mathfrak n$, $\mathfrak n{+}1$, $\mathfrak n{+}1$, $\mathfrak n{+}2$, $2\mathfrak n{+}1$, $2\mathfrak n{+}1$, $2\mathfrak n{+}2$, $2\mathfrak n{+}2$, $2\mathfrak n{+}3$, $2\mathfrak n{+}4$, $5\mathfrak n{+}4$ & $0$, $0$, $0$, $224$, $0$, $-19305$, $-362880$; $-1089270$ \\
 $F_{30,-4}$ & $(30,-4)$ & $-4$, $2\mathfrak n{-}3$, $2\mathfrak n{-}2$, $2\mathfrak n{-}1$, $3\mathfrak n$, $4\mathfrak n{-}1$, $4\mathfrak n$, $4\mathfrak n$, $4\mathfrak n{+}1$, $5\mathfrak n$, $6\mathfrak n{+}1$, $6\mathfrak n{+}2$, $6\mathfrak n{+}3$ & $2$, $\mathfrak n$, $\mathfrak n$, $\mathfrak n{+}1$, $\mathfrak n{+}1$, $\mathfrak n{+}1$, $\mathfrak n{+}2$, $\mathfrak n{+}2$, $2\mathfrak n{+}1$, $3\mathfrak n{+}2$, $3\mathfrak n{+}3$, $3\mathfrak n{+}4$ & $4$, $0$, $-77$, $0$, $0$, $-34398$, $-861840$; $-3023280$ \\
 $F_{32,-4}$ & $(32,-4)$ & $4{-}\mathfrak n$, $\mathfrak n{-}3$, $2\mathfrak n{-}2$, $2\mathfrak n{-}1$, $3\mathfrak n{-}1$, $3\mathfrak n$, $3\mathfrak n$, $4\mathfrak n{-}1$, $4\mathfrak n$, $5\mathfrak n$, $5\mathfrak n{+}1$, $6\mathfrak n{+}1$, $6\mathfrak n{+}2$, $6\mathfrak n{+}3$ & $2$, $\mathfrak n{-}1$, $\mathfrak n$, $\mathfrak n$, $\mathfrak n{+}1$, $\mathfrak n{+}1$, $\mathfrak n{+}2$, $2\mathfrak n{+}1$, $2\mathfrak n{+}1$, $2\mathfrak n{+}2$, $2\mathfrak n{+}2$, $2\mathfrak n{+}3$, $3\mathfrak n{+}4$ & $0$, $0$, $-189$, $-2592$, $-34749$, $-54054$, $0$; $0$ \\
 $F'_{36,0}$ & $(36,0)$ & $3{-}\mathfrak n$, $\mathfrak n{-}2$, $\mathfrak n{-}1$, $2\mathfrak n{-}3$, $2\mathfrak n{-}2$, $2\mathfrak n{-}1$, $3\mathfrak n{-}2$, $3\mathfrak n{-}1$, $4\mathfrak n$, $4\mathfrak n{+}1$, $4\mathfrak n{+}2$, $5\mathfrak n$, $5\mathfrak n{+}1$, $5\mathfrak n{+}2$, $6\mathfrak n{+}1$, $6\mathfrak n{+}2$, $6\mathfrak n{+}3$ & $2$, $3$, $\mathfrak n$, $\mathfrak n{+}1$, $\mathfrak n{+}1$, $\mathfrak n{+}2$, $\mathfrak n{+}2$, $\mathfrak n{+}3$, $2\mathfrak n$, $2\mathfrak n{+}1$, $2\mathfrak n{+}1$, $2\mathfrak n{+}2$, $2\mathfrak n{+}2$, $2\mathfrak n{+}3$, $3\mathfrak n{+}1$, $3\mathfrak n{+}2$ & $0$, $0$, $0$, $0$, $0$, $0$, $0$; $-319770$ \\
 $F_{36,2}$ & $(36,2)$ & $\mathfrak n{-}3$, $\mathfrak n{-}2$, $2\mathfrak n{-}3$, $3\mathfrak n{-}1$, $3\mathfrak n$, $3\mathfrak n$, $4\mathfrak n{-}1$, $4\mathfrak n$, $4\mathfrak n{+}2$, $5\mathfrak n$, $5\mathfrak n{+}1$, $5\mathfrak n{+}2$, $6\mathfrak n{+}1$, $6\mathfrak n{+}2$, $6\mathfrak n{+}4$ & $2$, $\mathfrak n$, $\mathfrak n{+}1$, $\mathfrak n{+}1$, $\mathfrak n{+}1$, $\mathfrak n{+}2$, $2\mathfrak n{+}1$, $2\mathfrak n{+}1$, $2\mathfrak n{+}3$, $2\mathfrak n{+}4$, $3\mathfrak n{+}1$, $3\mathfrak n{+}2$, $3\mathfrak n{+}3$ & $0$, $-42$, $-448$, $-1568$, $0$, $0$, $0$; $3745280$ \\
 $F_{36,4}$ & $(36,4)$ & $3{-}\mathfrak n$, $2\mathfrak n{-}1$, $3\mathfrak n{-}2$, $3\mathfrak n$, $4\mathfrak n{-}1$, $4\mathfrak n$, $4\mathfrak n$, $5\mathfrak n$, $5\mathfrak n{+}1$, $5\mathfrak n{+}2$, $6\mathfrak n{+}1$, $6\mathfrak n{+}3$, $6\mathfrak n{+}4$ & $2$, $\mathfrak n$, $\mathfrak n$, $\mathfrak n{+}1$, $\mathfrak n{+}1$, $2\mathfrak n{+}1$, $2\mathfrak n{+}2$, $2\mathfrak n{+}2$, $2\mathfrak n{+}3$, $3\mathfrak n{+}2$, $3\mathfrak n{+}4$ & $6$, $0$, $0$, $4536$, $160056$, $494208$, $0$; $-18098640$ \\
 $F_{38,4}$ & $(38,4)$ & $2\mathfrak n{-}3$, $2\mathfrak n{-}2$, $2\mathfrak n{-}1$, $3\mathfrak n{-}1$, $3\mathfrak n$, $4\mathfrak n{-}1$, $4\mathfrak n$, $4\mathfrak n$, $4\mathfrak n{+}1$, $5\mathfrak n$, $6\mathfrak n{+}1$, $6\mathfrak n{+}2$, $6\mathfrak n{+}3$, $6\mathfrak n{+}4$ & $\mathfrak n{-}1$, $\mathfrak n$, $\mathfrak n$, $\mathfrak n{+}1$, $\mathfrak n{+}1$, $\mathfrak n{+}1$, $\mathfrak n{+}2$, $\mathfrak n{+}2$, $\mathfrak n{+}3$, $2\mathfrak n{+}1$, $2\mathfrak n{+}2$, $3\mathfrak n{+}2$, $3\mathfrak n{+}4$ & $0$, $0$, $-378$, $-4800$, $0$, $412776$, $9480240$; $33256080$ \\
\hline\end{tabular}}\end{center}\label{tab:deg4v}\end{table}

\begin{table}[H]
\medskip
\noindent\hypertarget{cmp-quartic-factors}{\emph{Three further degree-four ratios.}}
In each numerator or denominator column the entry in row $r$ lists the
offsets $s$ of the factors $[r\mathfrak n+s]$. A dash denotes the empty
list. Each $u_{a,b}$ in Proposition~\ref{prop:quartic-channels} is
\emph{minus} the product of its numerator factors divided by the product
of its denominator factors.
\begin{center}\footnotesize
\setlength{\tabcolsep}{4pt}
\begin{tabular}{c ll ll ll}
\toprule
&\multicolumn{2}{c}{$u_{24,-16}$}&\multicolumn{2}{c}{$u_{26,-12}$}
&\multicolumn{2}{c}{$u_{32,-8}$}\\
\cmidrule(lr){2-3}\cmidrule(lr){4-5}\cmidrule(lr){6-7}
$r$ & Num. & Den. & Num. & Den. & Num. & Den.\\
\midrule
$0$ & $3$ & $2$ & $3,4,5$ & --- & $5$ & $2$\\
$1$ & $-3,-2,6$ & $-1,0,1,2,2$ & --- & $-1,0,0,1,1,2,2,3$ & $-3,-2$ & $-1,0,0,1,1,2$\\
$2$ & $-2,-1$ & $0,1,2,3$ & $-2,-1$ & $1,2,3$ & $-2$ & $1,2,3,4$\\
$3$ & $-1,-1,0$ & $1,3,4$ & $-1,0$ & $1,2,3,4$ & $-2,-1,-1,0$ & $1,2$\\
$4$ & $-1,0,0$ & $4$ & $-1,0,0,1$ & --- & $0,0,1$ & $4$\\
$5$ & $0,1$ & --- & $0,1$ & --- & $0,1$ & ---\\
$6$ & $1,2$ & --- & $1,2$ & --- & $1,2,3$ & ---\\
\bottomrule
\end{tabular}\end{center}
\end{table}

\noindent\hypertarget{cmp-tilde-quartic-factor}{The remaining ratio}
in Proposition~\ref{prop:tilde-quartic-channels} has a short expression
in terms of $r_{F_{44,16}}$ from Table~\ref{tab:deg4b},
\[
 u_{32,-6}=r_{F_{44,16}}\,
 \frac{[4][\mathfrak n-4][\mathfrak n+4][2\mathfrak n-2][2\mathfrak n+2]}
      {[\mathfrak n+1][2\mathfrak n+1][4\mathfrak n+3][5\mathfrak n+3][6\mathfrak n+6]} .
\]

\noindent\hypertarget{cmp-psi44-quartic-factors}{The two ratios}
in Proposition~\ref{prop:psi44-quartic-channels} are given by
\[
\begin{aligned}
 u_{36,-4} &=-u_{32,-8}\,
 \frac{[\mathfrak n-4][\mathfrak n-1][\mathfrak n+1][2\mathfrak n-3][2\mathfrak n+3][4\mathfrak n+4][5\mathfrak n+2]}
      {[5][\mathfrak n-2][\mathfrak n+3][2\mathfrak n+1][2\mathfrak n+2][3\mathfrak n-2][3\mathfrak n+3]},\\[3pt]
 u_{40,0} &=r_{F_{28,0}}\,
 \frac{[\mathfrak n-4][2\mathfrak n-2][3\mathfrak n-1][4\mathfrak n][4\mathfrak n+1][5\mathfrak n+2][6\mathfrak n+4]}
      {[2][\mathfrak n-1][\mathfrak n+4][2\mathfrak n][2\mathfrak n+1][3\mathfrak n+2][4\mathfrak n+4]} .
\end{aligned}
\]
Cancel common factors before specialization. At $G_2$, for example,
$u_{32,-8}$ and $[3\mathfrak n-2]$ both vanish. Their cancellation in
the first formula gives $d_{V_{4,0}}/d_\Fund$.

\phantomsection\label{eq:channelend}\noindent\hypertarget{cmp-psi45-quartic-factor}{For the line $38\mathfrak n$}
in Proposition~\ref{prop:psi45-quartic-channels}, the new ratio reduces to
a multiple of a lower-degree ratio,
\[
 u_{38,0}=-r_{F_{30,0}}\,
 \frac{[4][3\mathfrak n-2][3\mathfrak n][5\mathfrak n+2][6\mathfrak n+4]}
      {[2][\mathfrak n][\mathfrak n+4][2\mathfrak n+2][5\mathfrak n+4]} .
\]

\subsection{Level three}

Table~\ref{tab:l3data} records the central charge and formal weights entering the level-three analysis.
\begin{table}[H]
\caption{Level-three central charge $c$ and conformal weights $h_\mu=C_2(\mu)/[2(H+3)]$, with $H=h^\vee$ and $\lambda=-6/H$. The lower panel gives their values at each member. At $E_6,E_7$ these are affine data. At $\Ehalf$, $c$ and $h_\mu$ are the effective Ramond central charge and weights of $\mathcal W^{\min}_{-3}(E_8)$. Other members have fewer independent characters. The labels $2\Lambda$ and $3\Lambda$ are formal except where identified in the text.}
\begin{center}\small\renewcommand{\arraystretch}{1.6}
\setlength{\tabcolsep}{10pt}
\begin{tabular}{|c|c||c|c|}\hline
Quantity & Value in $H$ & Quantity & Value in $H$ \\ \hline
$c$ & $\frac{6(H+1)(5H-6)}{(H+3)(H+6)}$ &  &  \\ \hline
$1$ & $0$ & $F_{12,2}$ & $\frac{2(H+1)}{H+6}$ \\
$\Fund$ & $\frac{H(H+1)}{(H+3)(H+6)}$ & $X_2$ & $\frac{2H}{H+3}$ \\
$\fg$ & $\frac{H}{H+3}$ & $F_{18,0}$ & $\frac{5H(H+4)}{2(H+3)(H+6)}$ \\
$F_{8,0}$ & $\frac{5H}{3(H+6)}$ & $C^*$ & $\frac{5H-6}{2(H+3)}$ \\
$Y_2^*$ & $\frac{5H-6}{3(H+3)}$ & $F_{20,0}$ & $\frac{H(8H+33)}{3(H+3)(H+6)}$ \\
$2\Lambda$ & $\frac{13H^2-6H+216}{6(H+3)(H+6)}$ & $3\Lambda$ & $\frac{7H^2-12H+216}{2(H+3)(H+6)}$ \\
\hline\end{tabular}
\end{center}
\begin{center}\scriptsize\renewcommand{\arraystretch}{1.25}
\begin{tabular}{|c|c|c|c|c|c|c|c|c|c|c|}\hline
 & $LY$ & $A_1$ & $A_2$ & $G_2$ & $D_4$ & $F_4$ & $E_6$ & $E_7$ & $\Ehalf$ & $E_8$ \\ \hline
$c$ & $2/3$ & $9/5$ & $4$ & $6$ & $28/3$ & $13$ & $78/5$ & $19$ & $190/9$ & $248/11$ \\
\hline
$1$ & $0$ & $0$ & $0$ & $0$ & $0$ & $0$ & $0$ & $0$ & $0$ & $0$ \\
$\Fund$ & $1/9$ & $3/20$ & $2/9$ & $2/7$ & $7/18$ & $1/2$ & $26/45$ & $19/28$ & $20/27$ & $155/198$ \\
$\fg$ & $1/3$ & $2/5$ & $1/2$ & $4/7$ & $2/3$ & $3/4$ & $4/5$ & $6/7$ & $8/9$ & $10/11$ \\
$F_{8,0}$ & $1/3$ & $5/12$ & $5/9$ & $2/3$ & $5/6$ & $1$ & $10/9$ & $5/4$ & $4/3$ & $25/18$ \\
$Y_2^*$ & $1/9$ & $4/15$ & $1/2$ & $2/3$ & $8/9$ & $13/12$ & $6/5$ & $4/3$ & $38/27$ & $16/11$ \\
$2\Lambda$ & $7/6$ & $16/15$ & $35/36$ & $20/21$ & $1$ & $9/8$ & $56/45$ & $10/7$ & $14/9$ & $163/99$ \\
$F_{12,2}$ & $2/3$ & $3/4$ & $8/9$ & $1$ & $7/6$ & $4/3$ & $13/9$ & $19/12$ & $5/3$ & $31/18$ \\
$X_2$ & $2/3$ & $4/5$ & $1$ & $8/7$ & $4/3$ & $3/2$ & $8/5$ & $12/7$ & $16/9$ & $20/11$ \\
$F_{18,0}$ & $11/18$ & $3/4$ & $35/36$ & $8/7$ & $25/18$ & $13/8$ & $16/9$ & $55/28$ & $56/27$ & $425/198$ \\
$C^*$ & $1/6$ & $2/5$ & $3/4$ & $1$ & $4/3$ & $13/8$ & $9/5$ & $2$ & $19/9$ & $24/11$ \\
$F_{20,0}$ & $2/3$ & $49/60$ & $19/18$ & $26/21$ & $3/2$ & $7/4$ & $86/45$ & $59/28$ & $20/9$ & $455/198$ \\
$3\Lambda$ & $19/6$ & $11/4$ & $9/4$ & $2$ & $11/6$ & $15/8$ & $2$ & $9/4$ & $22/9$ & $57/22$ \\
\hline\end{tabular}\end{center}
\label{tab:l3data}\end{table}

\clearpage
\subsection{Dimensions, Casimirs and indices of the adjoint-generated pieces}
\label{app:adjoint-indices}

Write $\mathfrak n=\hv/6$. We use the absolute Dynkin index
$I(R)=\dim R\,C_2(R)/(2\dim\fg)$ of \eqref{eq:indexdef}, with
$I(\fg)=6\mathfrak n$. For the other nine pieces through degree three,
\eqref{eq:bosdims} and Table~\ref{tab:bos} give
\begingroup\setlength{\jot}{1pt}
\begin{equation}
\label{eq:adjoint-indices-low}
\begin{aligned}
 I(X_2) &= \frac{30\mathfrak n(3\mathfrak n-1)(4\mathfrak n+1)}{\mathfrak n+1},\\
 I(Y_2) &= \frac{90\mathfrak n^{2}(4\mathfrak n+1)}{\mathfrak n+2},\\
 I(Y_2^*) &= \frac{90\mathfrak n^{2}(3\mathfrak n-1)}{(\mathfrak n+1)(\mathfrak n+2)},\\
 I(A) &= \frac{216\mathfrak n(3\mathfrak n-1)(4\mathfrak n-1)(4\mathfrak n+1)(5\mathfrak n+1)}{(\mathfrak n+1)(\mathfrak n+3)(2\mathfrak n+3)},\\
 I(C) &= \frac{960\mathfrak n^{2}(3\mathfrak n-1)(3\mathfrak n+1)(5\mathfrak n+1)}{(\mathfrak n+2)(2\mathfrak n+3)},\\
 I(C^*) &= \frac{960\mathfrak n^{2}(2\mathfrak n-1)(4\mathfrak n-1)(4\mathfrak n+1)}{(\mathfrak n+1)^{2}(\mathfrak n+2)(\mathfrak n+3)},\\
 I(X_3) &= \frac{90\mathfrak n(2\mathfrak n-1)(3\mathfrak n+1)(4\mathfrak n-1)(5\mathfrak n+1)}{(\mathfrak n+1)^{2}},\\
 I(Y_3) &= \frac{30\mathfrak n^{2}(3\mathfrak n+1)(4\mathfrak n+1)(5\mathfrak n+1)(6\mathfrak n+5)}{(\mathfrak n+1)(\mathfrak n+2)(\mathfrak n+3)},\\
 I(Y_3^*) &= -\frac{30\mathfrak n^{2}(\mathfrak n-5)(2\mathfrak n-1)(3\mathfrak n-1)(4\mathfrak n-1)}{(\mathfrak n+1)^{2}(\mathfrak n+2)(2\mathfrak n+3)}.
\end{aligned}
\end{equation}
\endgroup

The fifteen pieces first occurring in $\fg^{\otimes4}$ are labelled as in
[CdM]. The signed dimensions specialize in the same
convention as Table~\ref{tab:bos}. Here $\mathsf F$ is the degree-four
adjoint piece.
\begin{table}[H]
\caption{Degree-four adjoint dimensions, indices and quadratic Casimirs.}
\label{tab:adjoint-four-1}
\centering\small
\begin{tabular}{@{}l@{\qquad}l@{}}\toprule
\multicolumn{2}{@{}l@{}}{$\displaystyle \dim X_4 = \frac{5(3\mathfrak n-2)(3\mathfrak n-1)(4\mathfrak n-1)(4\mathfrak n+1)(5\mathfrak n-1)(5\mathfrak n+1)(5\mathfrak n+2)(6\mathfrak n+1)}{(\mathfrak n+1)^{4}}$}\\[3pt]
$\displaystyle I(X_4) = \frac{60\mathfrak n(3\mathfrak n-2)(3\mathfrak n-1)(4\mathfrak n-1)(4\mathfrak n+1)(5\mathfrak n+1)(5\mathfrak n+2)}{(\mathfrak n+1)^{3}}$ & $C_2(X_4) = 48\mathfrak n$\\
\midrule
\multicolumn{2}{@{}l@{}}{$\displaystyle \dim Y_4 = \frac{5\mathfrak n^{2}(3\mathfrak n+1)(4\mathfrak n+1)(4\mathfrak n+3)(5\mathfrak n-1)(5\mathfrak n+1)(5\mathfrak n+2)(6\mathfrak n+1)(6\mathfrak n+7)}{(\mathfrak n+1)^{2}(\mathfrak n+2)(\mathfrak n+3)(\mathfrak n+4)(2\mathfrak n+3)}$}\\[3pt]
$\displaystyle I(Y_4) = \frac{30\mathfrak n^{2}(2\mathfrak n+1)(3\mathfrak n+1)(4\mathfrak n+1)(4\mathfrak n+3)(5\mathfrak n+1)(5\mathfrak n+2)(6\mathfrak n+7)}{(\mathfrak n+1)(\mathfrak n+2)(\mathfrak n+3)(\mathfrak n+4)(2\mathfrak n+3)}$ & $C_2(Y_4) = 48\mathfrak n+24$\\
\midrule
\multicolumn{2}{@{}l@{}}{$\displaystyle \dim Y_4^* = -\frac{5\mathfrak n^{2}(\mathfrak n-3)(\mathfrak n+7)(2\mathfrak n-1)(3\mathfrak n-2)(3\mathfrak n-1)(4\mathfrak n-1)(5\mathfrak n-1)(6\mathfrak n+1)}{(\mathfrak n+1)^{4}(\mathfrak n+2)(\mathfrak n+3)(2\mathfrak n+3)(3\mathfrak n+4)}$}\\[3pt]
$\displaystyle I(Y_4^*) = -\frac{30\mathfrak n^{2}(\mathfrak n-3)(\mathfrak n-1)(\mathfrak n+7)(2\mathfrak n-1)(3\mathfrak n-2)(3\mathfrak n-1)(4\mathfrak n-1)}{(\mathfrak n+1)^{3}(\mathfrak n+2)(\mathfrak n+3)(2\mathfrak n+3)(3\mathfrak n+4)}$ & $C_2(Y_4^*) = 24\mathfrak n-24$\\
\midrule
\multicolumn{2}{@{}l@{}}{$\displaystyle \dim \mathsf D = \frac{90\mathfrak n^{2}(3\mathfrak n-1)(3\mathfrak n+1)(4\mathfrak n-1)(5\mathfrak n-1)(5\mathfrak n+2)(6\mathfrak n+1)(6\mathfrak n+5)}{(\mathfrak n+1)^{3}(\mathfrak n+2)^{2}(\mathfrak n+4)}$}\\[3pt]
$\displaystyle I(\mathsf D) = \frac{90\mathfrak n^{2}(3\mathfrak n-1)(3\mathfrak n+1)(4\mathfrak n-1)(5\mathfrak n+2)(6\mathfrak n+5)(11\mathfrak n+2)}{(\mathfrak n+1)^{2}(\mathfrak n+2)^{2}(\mathfrak n+4)}$ & $C_2(\mathsf D) = 44\mathfrak n+8$\\
\midrule
\multicolumn{2}{@{}l@{}}{$\displaystyle \dim \mathsf D^* = -\frac{90\mathfrak n^{2}(\mathfrak n-5)(2\mathfrak n-1)(3\mathfrak n-2)(4\mathfrak n+1)(5\mathfrak n-1)(5\mathfrak n+1)(6\mathfrak n+1)}{(\mathfrak n+1)^{3}(\mathfrak n+2)^{2}(3\mathfrak n+4)}$}\\[3pt]
$\displaystyle I(\mathsf D^*) = -\frac{90\mathfrak n^{2}(\mathfrak n-5)(2\mathfrak n-1)(3\mathfrak n-2)(4\mathfrak n+1)(5\mathfrak n+1)(9\mathfrak n-2)}{(\mathfrak n+1)^{2}(\mathfrak n+2)^{2}(3\mathfrak n+4)}$ & $C_2(\mathsf D^*) = 36\mathfrak n-8$\\
\bottomrule\end{tabular}
\end{table}

\clearpage
\begin{table}[H]
\caption{Degree-four adjoint dimensions, indices and quadratic Casimirs, continued.}
\label{tab:adjoint-four-2}
\centering\small
\begin{tabular}{@{}l@{\qquad}l@{}}\toprule
\multicolumn{2}{@{}l@{}}{$\displaystyle \dim \mathsf E = \frac{512(2\mathfrak n-1)(3\mathfrak n-1)(3\mathfrak n+1)(4\mathfrak n-1)(4\mathfrak n+1)(5\mathfrak n-1)(5\mathfrak n+1)(6\mathfrak n+1)}{(\mathfrak n+1)^{2}(\mathfrak n+2)^{2}(\mathfrak n+4)(3\mathfrak n+4)}$}\\[3pt]
$\displaystyle I(\mathsf E) = \frac{5376\mathfrak n(2\mathfrak n-1)(3\mathfrak n-1)(3\mathfrak n+1)(4\mathfrak n-1)(4\mathfrak n+1)(5\mathfrak n+1)}{(\mathfrak n+1)(\mathfrak n+2)^{2}(\mathfrak n+4)(3\mathfrak n+4)}$ & $C_2(\mathsf E) = 42\mathfrak n$\\
\midrule
\multicolumn{2}{@{}l@{}}{$\displaystyle \dim \mathsf F = \frac{810\mathfrak n^{2}(2\mathfrak n-1)(3\mathfrak n-1)(4\mathfrak n+1)(5\mathfrak n-1)(5\mathfrak n+2)(6\mathfrak n+1)}{(\mathfrak n+1)^{2}(\mathfrak n+2)^{2}(\mathfrak n+3)}$}\\[3pt]
$\displaystyle I(\mathsf F) = \frac{810\mathfrak n^{2}(2\mathfrak n-1)(3\mathfrak n-1)(4\mathfrak n+1)(5\mathfrak n+2)(11\mathfrak n+1)}{(\mathfrak n+1)(\mathfrak n+2)^{2}(\mathfrak n+3)}$ & $C_2(\mathsf F) = 44\mathfrak n+4$\\
\midrule
\multicolumn{2}{@{}l@{}}{$\displaystyle \dim \mathsf F^* = \frac{810\mathfrak n^{2}(3\mathfrak n-2)(3\mathfrak n-1)(3\mathfrak n+1)(4\mathfrak n+1)(5\mathfrak n-1)(6\mathfrak n+1)}{(\mathfrak n+1)^{3}(\mathfrak n+2)^{2}(2\mathfrak n+3)}$}\\[3pt]
$\displaystyle I(\mathsf F^*) = \frac{810\mathfrak n^{2}(3\mathfrak n-2)(3\mathfrak n-1)(3\mathfrak n+1)(4\mathfrak n+1)(10\mathfrak n-1)}{(\mathfrak n+1)^{2}(\mathfrak n+2)^{2}(2\mathfrak n+3)}$ & $C_2(\mathsf F^*) = 40\mathfrak n-4$\\
\midrule
\multicolumn{2}{@{}l@{}}{$\displaystyle \dim \mathsf G = \frac{45\mathfrak n^{2}(3\mathfrak n-1)(4\mathfrak n+1)(4\mathfrak n+3)(5\mathfrak n-1)(5\mathfrak n+1)(5\mathfrak n+2)(6\mathfrak n+1)}{(\mathfrak n+1)^{2}(\mathfrak n+2)^{2}(\mathfrak n+3)}$}\\[3pt]
$\displaystyle I(\mathsf G) = \frac{180\mathfrak n^{2}(3\mathfrak n-1)(3\mathfrak n+1)(4\mathfrak n+1)(4\mathfrak n+3)(5\mathfrak n+1)(5\mathfrak n+2)}{(\mathfrak n+1)(\mathfrak n+2)^{2}(\mathfrak n+3)}$ & $C_2(\mathsf G) = 48\mathfrak n+16$\\
\midrule
\multicolumn{2}{@{}l@{}}{$\displaystyle \dim \mathsf G^* = -\frac{45\mathfrak n^{2}(\mathfrak n-3)(3\mathfrak n-2)(3\mathfrak n-1)(4\mathfrak n-1)(4\mathfrak n+1)(5\mathfrak n-1)(6\mathfrak n+1)}{(\mathfrak n+1)^{4}(\mathfrak n+2)^{2}(2\mathfrak n+3)}$}\\[3pt]
$\displaystyle I(\mathsf G^*) = -\frac{180\mathfrak n^{2}(\mathfrak n-3)(2\mathfrak n-1)(3\mathfrak n-2)(3\mathfrak n-1)(4\mathfrak n-1)(4\mathfrak n+1)}{(\mathfrak n+1)^{3}(\mathfrak n+2)^{2}(2\mathfrak n+3)}$ & $C_2(\mathsf G^*) = 32\mathfrak n-16$\\
\midrule
\multicolumn{2}{@{}l@{}}{$\displaystyle \dim \mathsf H = \frac{10\mathfrak n^{2}(3\mathfrak n-1)(4\mathfrak n-1)(4\mathfrak n+3)(5\mathfrak n-1)(5\mathfrak n+1)(5\mathfrak n+2)(6\mathfrak n+1)(6\mathfrak n+5)}{(\mathfrak n+1)^{3}(\mathfrak n+2)^{2}(2\mathfrak n+3)}$}\\[3pt]
$\displaystyle I(\mathsf H) = \frac{30\mathfrak n^{2}(3\mathfrak n-1)(4\mathfrak n-1)(4\mathfrak n+1)(4\mathfrak n+3)(5\mathfrak n+1)(5\mathfrak n+2)(6\mathfrak n+5)}{(\mathfrak n+1)^{2}(\mathfrak n+2)^{2}(2\mathfrak n+3)}$ & $C_2(\mathsf H) = 48\mathfrak n+12$\\
\midrule
\multicolumn{2}{@{}l@{}}{$\displaystyle \dim \mathsf H^* = \frac{10\mathfrak n^{2}(\mathfrak n-5)(\mathfrak n-3)(3\mathfrak n-2)(4\mathfrak n-1)(4\mathfrak n+1)(5\mathfrak n-1)(5\mathfrak n+1)(6\mathfrak n+1)}{(\mathfrak n+1)^{4}(\mathfrak n+2)^{2}(\mathfrak n+3)}$}\\[3pt]
$\displaystyle I(\mathsf H^*) = \frac{30\mathfrak n^{2}(\mathfrak n-5)(\mathfrak n-3)(3\mathfrak n-2)(3\mathfrak n-1)(4\mathfrak n-1)(4\mathfrak n+1)(5\mathfrak n+1)}{(\mathfrak n+1)^{3}(\mathfrak n+2)^{2}(\mathfrak n+3)}$ & $C_2(\mathsf H^*) = 36\mathfrak n-12$\\
\midrule
\multicolumn{2}{@{}l@{}}{$\displaystyle \dim \mathsf I = \frac{405\mathfrak n^{2}(2\mathfrak n-1)(4\mathfrak n-1)(4\mathfrak n+1)(5\mathfrak n-1)(5\mathfrak n+1)(5\mathfrak n+2)(6\mathfrak n+5)}{(\mathfrak n+1)^{2}(\mathfrak n+2)(2\mathfrak n+3)(3\mathfrak n+4)}$}\\[3pt]
$\displaystyle I(\mathsf I) = \frac{810\mathfrak n^{2}(2\mathfrak n-1)(4\mathfrak n-1)(4\mathfrak n+1)(5\mathfrak n+1)(5\mathfrak n+2)(6\mathfrak n+5)}{(\mathfrak n+1)(\mathfrak n+2)(2\mathfrak n+3)(3\mathfrak n+4)}$ & $C_2(\mathsf I) = 48\mathfrak n+8$\\
\midrule
\multicolumn{2}{@{}l@{}}{$\displaystyle \dim \mathsf I^* = -\frac{405\mathfrak n^{2}(\mathfrak n-5)(3\mathfrak n-2)(3\mathfrak n-1)(3\mathfrak n+1)(4\mathfrak n-1)(5\mathfrak n+1)(6\mathfrak n+1)}{(\mathfrak n+1)^{4}(\mathfrak n+2)(\mathfrak n+3)(\mathfrak n+4)}$}\\[3pt]
$\displaystyle I(\mathsf I^*) = -\frac{810\mathfrak n^{2}(\mathfrak n-5)(3\mathfrak n-2)(3\mathfrak n-1)(3\mathfrak n+1)(4\mathfrak n-1)(5\mathfrak n+1)}{(\mathfrak n+1)^{3}(\mathfrak n+2)(\mathfrak n+3)(\mathfrak n+4)}$ & $C_2(\mathsf I^*) = 40\mathfrak n-8$\\
\midrule
\multicolumn{2}{@{}l@{}}{$\displaystyle \dim \mathsf J = \frac{81(2\mathfrak n-1)(3\mathfrak n-2)(3\mathfrak n-1)(3\mathfrak n+1)(4\mathfrak n+1)(5\mathfrak n-1)(5\mathfrak n+2)(6\mathfrak n+1)}{(\mathfrak n+1)^{2}(\mathfrak n+2)^{2}(\mathfrak n+3)(2\mathfrak n+3)}$}\\[3pt]
$\displaystyle I(\mathsf J) = \frac{810\mathfrak n(2\mathfrak n-1)(3\mathfrak n-2)(3\mathfrak n-1)(3\mathfrak n+1)(4\mathfrak n+1)(5\mathfrak n+2)}{(\mathfrak n+1)(\mathfrak n+2)^{2}(\mathfrak n+3)(2\mathfrak n+3)}$ & $C_2(\mathsf J) = 40\mathfrak n$\\
\bottomrule\end{tabular}
\end{table}

\clearpage
\subsection{Degree-five adjoint quantum dimensions}\label{app:adjoint-five-quantum}
Westbury gives pair products for eighteen of the thirty degree-five
adjoint pieces and expanded rational functions for the eleven in
Table~\ref{tab:adjoint-five-quantum} [We26, We26b]. In the notation
of \eqref{eq:pair}, write
\[
 (s_1,\ldots,s_k)_r=\prod_{j=1}^k [r,s_j],
 \qquad [r,s]=\frac{Q^r q^s-Q^{-r}q^{-s}}{q-q^{-1}}.
\]
Each pair of lines gives $B_{abc}(Q,q)=\dim_q V_5(a,b,c)=\epsilon N/D$.
For example, $(0,0,1)_4=[4,0]^2[4,1]$.

If $W_{abc}(X,t)$ denotes the expanded function in Westbury's archive
(version 0.1.0), its brackets use the monomials $X^{2r}t^{2s}$.
In the variables of \eqref{eq:pair} the factorization reads
\[
 W_{abc}(X,t)=B_{abc}(X^2,t^2).
\]
For each row, clearing denominators gives equal Laurent coefficients in
$\ZZ[X^{\pm1},t^{\pm1}]$. This gives signed pair products for $18+11=29$
of the thirty pieces. The remaining $X_5=V_5(0,1,0)$ is given by an
exterior-power expression in [We26]. Its classical dimension
\eqref{eq:dimension-X5-boundary} contains an irreducible quadratic factor.

\begin{table}[H]
\caption{Signed pair products for eleven degree-five adjoint pieces.
The two lines of each entry give the numerator and denominator.}
\label{tab:adjoint-five-quantum}
\centering\small
\setlength{\tabcolsep}{3pt}
\renewcommand{\arraystretch}{1.1}
\begin{tabular}{@{}lcc@{\quad}l@{}}\toprule
$(a,b,c)$ & $\epsilon$ & & Factors in $N$ or $D$\\
\midrule
$(0,3,1)$ & $+$ & $N$ & $(-4)_{2}\,(-3,-2,-1)_{3}\,(-2,-1,0,0,1,2)_{4}\,(-1,0,1,2,3)_{5}\,(0,2,3,4,6)_{6}$\\
 &  & $D$ & $(1,1,2,3,5)_{0}\,(-2,-1,0,1,2)_{1}\,(-1,0,1,1,2,3)_{2}\,(2,3,4)_{3}\,(5)_{4}$\\
\addlinespace[3pt]
$(1,3,0)$ & $-$ & $N$ & $(6)_{0}\,(-4,-3,-2)_{2}\,(-3,-2,-1)_{3}\,(-2,-1,0,0,1)_{4}\,(0,1,2)_{5}\,(0,1,2,3,4)_{6}$\\
 &  & $D$ & $(1,2,3)_{0}\,(-2,-1,-1,0,1,1,2,3,4,5)_{1}\,(0,1,2)_{2}\,(1,2,3)_{3}\,(5)_{5}$\\
\addlinespace[3pt]
$(3,11,6)$ & $+$ & $N$ & $(-4,-2)_{2}\,(-2)_{3}\,(-2,-1,0,0,1,3)_{4}\,(-1,0,2)_{5}\,(0,1,2,4,5)_{6}$\\
 &  & $D$ & $(1,1,2)_{0}\,(-2,-1,0,1,1,1,2,3,4)_{1}\,(0,3)_{2}\,(2,3,5)_{3}$\\
\addlinespace[3pt]
$(3,9,3)$ & $-$ & $N$ & $(-5)_{1}\,(-3,-2,-1,0)_{3}\,(-2,-1,0,1)_{4}\,(-1,1,2)_{5}\,(0,1,2,3,5)_{6}$\\
 &  & $D$ & $(1,1,2)_{0}\,(-1,0,1,1,2,2,3,5)_{1}\,(0,0,1,2,3)_{2}\,(5)_{4}$\\
\addlinespace[3pt]
$(3,9,8)$ & $+$ & $N$ & $(-4,-2)_{2}\,(-1)_{3}\,(-2,-1,0,1,2,3)_{4}\,(-1,0,2)_{5}\,(0,1,2,3,6)_{6}$\\
 &  & $D$ & $(1,1,2)_{0}\,(-2,-1,0,1,1,2,2,3,5)_{1}\,(1,2)_{2}\,(1,3,5)_{3}$\\
\addlinespace[3pt]
$(6,11,3)$ & $+$ & $N$ & $(-5,-3)_{1}\,(-4)_{2}\,(-2,-1)_{3}\,(-2,0,0,2)_{4}\,(-1,0,1,2)_{5}\,(0,1,2,4)_{6}$\\
 &  & $D$ & $(1,1,1,3)_{0}\,(-2,0,1,1,2,3)_{1}\,(0,1,2,3,5)_{2}\,(2,4)_{3}$\\
\addlinespace[3pt]
$(6,12,6)$ & $+$ & $N$ & $(-4,-2)_{2}\,(-3,-1)_{3}\,(-2,-1,0,1,2)_{4}\,(-1,1)_{5}\,(0,1,2,3,4)_{6}$\\
 &  & $D$ & $(1,1)_{0}\,(-2,-1,0,0,1,1,2,2,3,4)_{1}\,(1,3)_{2}\,(2,4)_{3}$\\
\addlinespace[3pt]
$(6,15,9)$ & $+$ & $N$ & $(-4)_{2}\,(-3,-2,-1,0)_{3}\,(-1,0,2)_{4}\,(-1,0,1)_{5}\,(0,1,2,3,5)_{6}$\\
 &  & $D$ & $(1,1,2)_{0}\,(-2,-1,0,1,1,2,3)_{1}\,(0,1,2,2,4,5)_{2}$\\
\addlinespace[3pt]
$(6,8,6)$ & $-$ & $N$ & $(-5)_{1}\,(-2)_{2}\,(-2,-1)_{3}\,(-2,-1,1,2)_{4}\,(-1,0,1,2)_{5}\,(0,1,2,5)_{6}$\\
 &  & $D$ & $(1,1,2,2)_{0}\,(-1,1,1,2,2)_{1}\,(0,1,2,2,5)_{2}\,(0,5)_{3}$\\
\addlinespace[3pt]
$(8,9,3)$ & $-$ & $N$ & $(6)_{0}\,(-3)_{1}\,(-2)_{2}\,(-3,-2,-1)_{3}\,(-2,0,1,2)_{4}\,(-1,0,1)_{5}\,(0,1,2,4)_{6}$\\
 &  & $D$ & $(1,1,2,3)_{0}\,(-1,0,1,1,2,2)_{1}\,(-1,1,2,3,5)_{2}\,(2)_{3}\,(5)_{4}$\\
\addlinespace[3pt]
$(9,15,6)$ & $-$ & $N$ & $(-5)_{1}\,(-2)_{2}\,(-3,0)_{3}\,(-2,-1,0,1)_{4}\,(-1,0,1,2)_{5}\,(0,1,3,4)_{6}$\\
 &  & $D$ & $(1,1,2,2)_{0}\,(-1,0,1,1,2)_{1}\,(0,1,2,3,4)_{2}\,(2,5)_{3}$\\
\bottomrule\end{tabular}
\end{table}

\clearpage
\section{The Ramond basis and the one-wall theta functions}\label{app:ramond-span}
Sun [Su24, \S6.2] proposed the Ramond interpretation of the
intermediate characters at level three. The character result is as follows.

\begin{sproposition}\label{prop:ramond-span}
The equation $\mathcal L_{24}f=0$ of Proposition~\ref{prop:l3univ}
has a basis consisting of the unflavoured characters of twelve
irreducible positive-energy Ramond modules of
$W=\mathcal W^{\min}_{-3}(E_8)$. Their effective weights are the
intermediate column of Table~\ref{tab:l3data}, and their scalar
Wronskian index is $20$.
\end{sproposition}

Here $c_W=148/9$ and the least Ramond weight in this family is
$-7/36$, giving $c_{\rm eff}=190/9$. No assertion of rationality
or exhaustion of all modules is required.

\subsection{The twelve rows}
Let $Q$ be the root lattice of $E_8$, $\Theta$ its highest root and
$\Omega_i$ its Bourbaki fundamental weights. The finite highest
weights $\mu$ of the parent modules before reduction and spectral
flow [Jin, KWm, BKK] are listed in the same order as
Table~\ref{tab:l3data}. The last column is twice the pairing with
$\Omega_1$.

\begin{center}\small
\begin{tabular}{lrrr}\toprule
$\mu$ & $27h^{\rm eff}$ & Ramond ground dimension & $2(\mu,\Omega_1)$\\\midrule
$3\Omega_8$&0&1&12\\
$2\Omega_8$&20&57&8\\
$\Omega_7+\Omega_8$&24&190&12\\
$\Omega_2+\Omega_8$&36&1045&14\\
$\Omega_1+\Omega_8$&38&2640&12\\
$\Omega_8$&42&1520&4\\
$\Omega_7$&45&9728&8\\
$\Omega_6$&48&17765&12\\
$\Omega_3$&56&38760&14\\
$\Omega_2$&57&87040&10\\
$\Omega_1$&60&102410&8\\
$0$&66&25840&0\\\bottomrule
\end{tabular}
\end{center}

\subsection{Normalization}
For $N=24+k$, take the finite part $v$ of the shifted alcove point
with nonnegative integral affine labels satisfying
\[
 v_0+2v_1+3v_2+4v_3+6v_4+5v_5+4v_6+3v_7+2v_8=N
\]
and exactly one zero. Write $n_v$ for a root normal to that wall.
The one-wall functions used in \S\ref{sec:e7half} are given by
\[
 g_d(x)=\sum_{\alpha>0}(\alpha,x)^{d-1}\alpha,\qquad
 P=*(g_2\wedge g_8\wedge g_{12}\wedge g_{14}\wedge
          g_{18}\wedge g_{20}\wedge g_{24}),
\]
where $*$ uses a fixed Euclidean orientation, and
\begin{equation}\label{eq:arxiv-walltheta}
 f_v^{(N)}(\tau)=\frac{\epsilon_v}{C\,\eta(\tau)^{190}}
 \sum_{\gamma\in Q}(n_v,P(v+N\gamma))
    q^{\|v+N\gamma\|^2/(2N)} .
\end{equation}

Here $C$ is fixed by the leading coefficient of the level-$24$
denominator at $v_0^{\rm min}=\rho_{E_8}-\Omega_4$ and
$\epsilon_v$ chooses positive leading multiplicity. The orbit counts
at $k=3,4,5$ are $12,25,44$, respectively.

\noindent\textbf{The fundamental theta function at general level.}
For $N=24+k$, $k\ge1$, take $v=\rho_{E_8}-\Omega_5$ and $n_v=\alpha_5$
in \eqref{eq:arxiv-walltheta}. Write $P_i(y)=(\alpha_i,P(y))$.
Here $\|v\|^2=420$ and
$|P_5(v)/P_4(\rho_{E_8}-\Omega_4)|=57$.
Define $b_m^{\rm th}$ by
\[
 \frac{f_v^{(N)}(\tau)}{57q^{210/N-190/24}}
   =\sum_{m\ge0}b_m^{\rm th}q^m .
\]
Then \eqref{eq:twocorrections} gives $b_{k+2}^{\rm th},b_{k+3}^{\rm th}$
at $\mathfrak n=4$, $D=190$, with \eqref{eq:fourthroot} replaced by
\begin{equation}\label{eq:thetafourth}
 t_k^{\rm th}=2\frac{P_5(v-Nr)}{P_5(v)},\qquad
 r=\Theta-\alpha_8-\alpha_7-\alpha_6 .
\end{equation}

\noindent\textbf{The $Y_2^*$ direction on the mirrors.}
At $\mathfrak n=4$ both ratios in \eqref{eq:ystarclass} admit an
interpretation in \eqref{eq:arxiv-walltheta}. Put
$v_j=\rho_{E_8}-\Omega_{4+j}$, $j=0,1$, so $v_1=v$. Then
\begin{equation}\label{eq:ystarmirror}
 W_j^\eta(t)\big|_{\mathfrak n=4}=
 \frac{P_{4+j}(v_j+t\Omega_1)}{P_{4+j}(v_j)} .
\end{equation}

For $t\in\ZZ_{\ge0}$ with $2t+j\le k$ the corresponding leading
multiplicity and effective weight at $y=v_j+t\Omega_1$ are
\[
 57^j W_j^\eta(t)\big|_{\mathfrak n=4},\qquad
 \frac{\|y\|^2-\|v_0\|^2}{2N}
 =\frac{20j+2t(18+j+t)}{24+k}.
\]
For $j=1$, $t=1,2$ this gives $102\,410$ and $59\,991\,360$,
respectively. For the original fundamental row, $(v,\Omega_1)=38$ and
$\|\Omega_1\|^2=4$, so the translate
$-\Omega_1$ has grade $2k+10$. Its normalized numerator contribution is
\[
 \frac{P_5(v-N\Omega_1)}{P_5(v)}
 =W_1^\eta(-N)\big|_{\mathfrak n=4}
 =W_1^\eta(k+5)\big|_{\mathfrak n=4}.
\]

These formulas concern the specified theta functions. The quantum
specialization at $Q=q^4$ remains formal.

\section{Integral vacuum series on the rational line}\label{app:arithmetic}

Write $f_h=q^{1/12-h/2}\sum_{n\geq0}a_nq^n$, $a_0=1$, for the
log-free solution, when it exists, of
$(D_2D_0-\mu_h E_4)f_h=0$ with $\mu_h=h^2/4-1/144$.
Here $h$ is the signed exponent difference and $c=12h-2$.
We impose integrality only on this series and keep the normalization fixed.

\begin{stheorem}\label{thm:all-rational}
Exactly $45$ rational parameters $h$ give integral coefficients at
every grade. They comprise the $22$ values $h=(c+2)/12$ corresponding
to the central charges in Theorem~\ref{thm:integral-interval},
the limiting value $h=0$, and
\[
\begin{aligned}
 h<0:\quad &-19,-9,-5,-4,-3,-2,-\tfrac32,-1,-\tfrac23,-\tfrac12,
             -\tfrac13,-\tfrac14,-\tfrac15,\\
 h>11/6:\quad &\tfrac{11}5,\tfrac94,\tfrac73,\tfrac52,\tfrac83,
 \tfrac{17}5,\tfrac72,\tfrac{13}3,\tfrac{19}4 .
\end{aligned}
\]
Exactly $24$ of the $45$ have nonnegative coefficients.
\end{stheorem}

The thirteen negative parameters and the first eleven entries of
Theorem~\ref{thm:integral-interval} have nonnegative coefficients.

\clearpage
\section{Sharp shifts for arbitrary integrable ground weights}\label{app:uniform-shells}

The argument in Section~\ref{main:sec:transport} fixes the
dependence on level for any integrable ground weight. What remains
is to control the first coroot translation longer than a long root.
The following comparison works on the entire integrable alcove.

\noindent\textbf{Uniform shell theorem.}
At any of the eight ordinary Lie members, let $\mu$ be a dominant
integral ground weight with $s=(\mu,\theta)\le k$, where $k$ is a
positive integer. The earliest terms from coroot translations of
squared norm greater than two come precisely from the negatives of
the dominant coroots $\eta$ that maximize $(\rho+\mu,\eta)$ on the
first shell of half squared norm $d_*>1$. Every translation of
larger norm arrives strictly later.

\smallskip
\noindent\textit{Proof.}
Write $\nu=\rho+\mu$. The grade of $-\eta$ is
$(H+k)d-(\nu,\eta)$, where $d=\|\eta\|^2/2$. On each Weyl orbit
the minimum is attained at the negative of its dominant
representative. We may thus take $\eta$ dominant. Let $M_0$
be the maximum of $(\rho,\eta)$ on the first longer shell.
The normalized integrable alcove for $\mu/k$ is the simplex
with vertices $0$ and $\omega_i/c_i$, where
$\theta^\vee=\sum_i c_i\alpha_i^\vee$. Put
$R^2=\max_i\|\omega_i/c_i\|^2$. Convexity gives $\|\mu\|\le kR$.

A translation on the first longer shell has grade at most
$(H+k)d_*-M_0$ for at least one choice of coroot, because
$(\mu,\eta)\ge0$ for dominant $\mu,\eta$. By Cauchy--Schwarz,
the excess grade of a candidate of length $d>d_*$ over this
upper bound is at least
\[
 \bigl[H(d-d_*)+M_0-\sqrt{2d}\,\|\rho\|\bigr]
 +k\bigl[d-d_*-\sqrt{2d}R\bigr].
\]
Both brackets are positive for $d\ge D$, using the cutoffs of
Table~\ref{tab:uniform-shell-audit}. In each row the first bracket
has positive value and derivative at $D$, and its derivative
increases thereafter. The inequality for the second persists
since $(d-d_*)/\sqrt{2d}$ increases for $d>d_*$.

For each remaining dominant coroot $\eta$ with $d_*<d<D$,
choose a first-shell coroot $\xi$ and put $\delta=\eta-\xi$,
$g=d-d_*$. The finite checks are
\begin{equation}\label{eq:uniform-shell-vertices}
 Hg-(\rho,\delta)>0,\qquad
 g-(\omega_i/c_i,\delta)\ge0\quad\text{for every }i .
\end{equation}
Write $\delta=\sum_i b_i\alpha_i^\vee$. Since
$(\omega_i,\delta)=b_i$, the vertex inequalities in
\eqref{eq:uniform-shell-vertices} are exactly $b_i\le gc_i$.
The vacuum margin is $Hg-\sum_i b_i$.
Linearity on the alcove gives $(\mu,\delta)\le kg$, so the
grade of $-\eta$ strictly exceeds that of $-\xi$. The table gives the minima of the two margins,
with the vertex margin minimized also over the zero vertex.
For reproducibility, in the simple-root Gram matrix $G$ one
enumerates $x_i=(\alpha_i,\eta)$ from $0$ to
$\lfloor\sqrt{2(D-1)/(G^{-1})_{ii}}\rfloor$ and retains the
integral coroots with $x^{\mathsf T}G^{-1}x\le2(D-1)$.
This gives the $29$ comparisons in the table.
The same two inequalities hold for all first-shell $\eta$
compared to $\xi=\theta$, now with $g=d_*-1$. Thus those terms
occur strictly after the first null.
\hfill$\square$

\begin{table}[htbp]
\centering\small
\caption{Uniform exclusion of later shells. The margins are for
$d_*<d<D$. A dash indicates that there are no vectors in the interval.}
\label{tab:uniform-shell-audit}
\begin{tabular}{@{}lrrrrrrr@{}}
\toprule
 & $d_*$ & $M_0$ & $R^2$ & $D$ & Dominant coroots
 & Vacuum margin & Vertex margin\\
\midrule
$A_1$ &4&2&$1/2$&7&0&--&--\\
$A_2$ &3&3&$2/3$&6&1&2&0\\
$G_2$ &3&5&$2/3$&6&1&3&$1/2$\\
$D_4$ &2&6&1&6&5&3&0\\
$F_4$ &2&11&1&6&3&5&$1/3$\\
$E_6$ &2&16&$4/3$&7&8&7&$1/3$\\
$E_7$ &2&26&$3/2$&7&7&11&0\\
$E_8$ &2&46&1&6&4&19&$1/3$\\
\bottomrule
\end{tabular}
\end{table}

The translation $-\theta$ gives the first null at grade
$(H+k)-(\mu+\rho,\theta)=k+1-s$. For any two levels $k<\ell$
supporting the same finite weight $\mu$, measure the offset
$j=m-(k+1-s)$ at level $k$ and use the corresponding offset
at level $\ell$. The shift holds for $0\le j<J_{\mu,k}$, where
\begin{equation}\label{eq:uniform-all-endpoints}
 J_{\mu,k}
 =(d_*-1)k+Hd_*+s-1
   -\max_{\eta:\,d(\eta)=d_*,\ \eta\ {\rm dominant}}(\mu+\rho,\eta).
\end{equation}
Below this offset all numerator terms come from the long roots.
Their offsets stay fixed and every highest weight increases by
$(\ell-k)\theta$. At the endpoint the shifted lower-level
coefficient has extra terms from the minimizing translations.
Their finite highest weights are distinct, and none of these
translations has yet arrived at that offset at level $\ell$.
Thus the endpoint is sharp. All dominant first-shell coroots
at each member have vacuum height $M_0$. Equivalently,
\[
 J_{\mu,k}=J_{0,k}+s-\max_{\eta:\,d(\eta)=d_*,\
                          \eta\ {\rm dominant}}(\mu,\eta).
\]

The exact finite checks are in \path{anc/verify_uniform_shell.py}.
For example, at $E_8$ the endpoint for $\mu=2\omega_1$ is
$k+9$, whereas for $\mu=2\omega_8$ it is $k+13$. Both come from
$-\omega_1$. At $D_4$ with $\mu=2\omega_2$, triality gives a tie
between the three translations $-2\omega_i$ for $i=1,3,4$.
At level four the corresponding terms are
$q^{10}\sum_{i\in\{1,3,4\}}V(2\omega_2+10\omega_i)$.
For comparison, their common Casimir follows directly by taking
the squared norm of $\rho+\mu+(H+k)\gamma$. Every term of grade
$m$ has $C_2-C_2(\mu)=2(H+k)m$, even when its highest weight
differs from that of another term at the same grade.

\subsection*{Sources and data attribution}\label{sec:credits}
The earlier supplementary statements and data tables are taken from
K.~Lee, \emph{The Fundamental Representation of the Exceptional
Series: Classical and Quantum Dimensions and Modular Characters},
full working manuscript, December 2026. The additional product lists
in \S\S\ref{sec:decomp} and~\ref{sec:deg4} use its archived multiplicities
and Casimir labels. The supplied files in \path{anc/} include
the weight assignments, classical factors, level-three data and theta
coefficients. The checks in \path{anc/check_tensor.py} and
\path{anc/check_grade_four.py} reproduce the tensor and modular
comparisons of Section~\ref{sec:intro}. The adjoint data are from B.~W.~Westbury,
\emph{Exceptional series through the fifth tensor power}, version
0.1.0 [We26, We26b], \href{https://doi.org/10.5281/zenodo.21335054}{doi:10.5281/zenodo.21335054},
licensed under \href{https://creativecommons.org/licenses/by/4.0/}{CC BY 4.0}.
Table~\ref{tab:adjoint-five-quantum} gives the eleven factored
expressions in the variables of this supplement.

\section*{References}
\addcontentsline{toc}{section}{Supplementary references}
\small\raggedright
\begin{list}{}{\setlength{\leftmargin}{4.05em}\setlength{\labelwidth}{3.6em}\setlength{\itemsep}{1.5pt}\setlength{\parsep}{0pt}}
\item[{[AK]}] T.~Arakawa and K.~Kawasetsu, Quasi-lisse vertex algebras and modular linear differential equations, in: Lie Groups, Geometry, and Representation Theory, Progr.~Math. 326 (2018) 41--57, \href{https://arxiv.org/abs/1610.05865}{arXiv:1610.05865}.
\item[{[ArKo]}] S.~Ariki and K.~Koike, A Hecke algebra of $(\mathbb Z/r\mathbb Z)\wr\mathfrak S_n$ and construction of its irreducible representations, Adv.~Math. 106 (1994) 216--243, doi:10.1006/aima.1994.1057.
\item[{[AS]}] E.~Ardonne and J.~K.~Slingerland, Clebsch--Gordan and $6j$-coefficients for rank two quantum groups, J.~Phys.~A 43 (2010) 395205, \href{https://arxiv.org/abs/1004.5456}{arXiv:1004.5456}.
\item[{[BKK]}] R.~Bezrukavnikov, V.~Kac and V.~Krylov, Subregular nilpotent orbits and explicit character formulas for modules over affine Lie algebras, \href{https://arxiv.org/abs/2209.08865v3}{arXiv:2209.08865v3}.
\item[{[BS]}] A.-B.~Berger and I.~Stassen, Skein relations for link invariants coming from exceptional Lie algebras, \href{https://arxiv.org/abs/math/9901077}{arXiv:math/9901077}.
\item[{[CM]}] A.~R.~Chandra and S.~Mukhi, Towards a classification of two-character rational conformal field theories, JHEP 04 (2019) 153, \href{https://arxiv.org/abs/1810.09472}{arXiv:1810.09472}.
\item[{[CKM]}] T.~Creutzig, S.~Kanade and R.~McRae, Gluing vertex algebras, Adv.~Math. 396 (2022) 108174, \href{https://arxiv.org/abs/1906.00119}{arXiv:1906.00119}.
\item[{[CKLR]}] T.~Creutzig, S.~Kanade, T.~Liu and D.~Ridout, Cosets, characters and fusion for admissible-level $\mathfrak{osp}(1|2)$ minimal models, Nucl.~Phys.~B 938 (2019) 22--55, \href{https://arxiv.org/abs/1806.09146v2}{arXiv:1806.09146v2}.
\item[{[CdM]}] A.~M.~Cohen and R.~de~Man, Computational evidence for Deligne's conjecture regarding exceptional Lie groups, C.~R.~Acad.~Sci.~Paris 322 (1996) 427--432.
\item[{[Cv77]}] P.~Cvitanovi\'c, Classical and exceptional Lie algebras as invariance algebras, Oxford preprint 40/77 (1977).
\item[{[DB]}] A.~Davydov and T.~Booker, Commutative algebras in Fibonacci categories, \href{https://arxiv.org/abs/1103.3537}{arXiv:1103.3537}.
\item[{[De]}] P.~Deligne, La s\'erie exceptionnelle de groupes de Lie, C.~R.~Acad.~Sci.~Paris 322 (1996) 321--326.
\item[{[DG]}] P.~Deligne and B.~H.~Gross, On the exceptional series, and its descendants, C.~R.~Acad.~Sci.~Paris 335 (2002) 877--881.
\item[{[DMNO]}] A.~Davydov, M.~M\"uger, D.~Nikshych and V.~Ostrik, The Witt group of non-degenerate braided fusion categories, J.~Reine Angew.~Math. 677 (2013) 135--177, \href{https://arxiv.org/abs/1009.2117}{arXiv:1009.2117}.
\item[{[DLS]}] Z.~Duan, K.~Lee and K.~Sun, Hecke relations, cosets and the classification of 2d RCFTs, JHEP 09 (2022) 202, \href{https://arxiv.org/abs/2206.07478}{arXiv:2206.07478}.
\item[{[FS]}] B.~L.~Feigin and A.~V.~Stoyanovsky, Quasi-particles models for the representations of Lie algebras and geometry of flag manifold, \href{https://arxiv.org/abs/hep-th/9308079}{arXiv:hep-th/9308079}; A.~V.~Stoyanovsky and B.~L.~Feigin, Functional models for representations of current algebras and semi-infinite Schubert cells, Funct.~Anal.~Appl. 28 (1994) 55--72.
\item[{[FK80]}] I.~B.~Frenkel and V.~G.~Kac, Basic representations of affine Lie algebras and dual resonance models, Invent.~Math. 62 (1980) 23--66, \href{https://doi.org/10.1007/BF01391662}{doi:10.1007/BF01391662}.
\item[{[FK]}] J.~Fr\"ohlich and T.~Kerler, Quantum groups, quantum categories and quantum field theory, \href{https://doi.org/10.1007/BFb0084244}{Lecture Notes in Mathematics 1542}, Springer (1993).
\item[{[FvD]}] J.~Fuchs and P.~van Driel, WZW fusion rules, quantum groups, and the modular matrix $S$, \href{https://doi.org/10.1016/0550-3213(90)90296-P}{Nucl.~Phys.~B 346 (1990) 632--648}.
\item[{[Ga]}] T.~Gannon, The automorphisms of affine fusion rings, Adv.~Math. 165 (2002) 165--193, \href{https://arxiv.org/abs/math/0002044}{arXiv:math/0002044}.
\item[{[GLTY]}] J.~C.~Grady, C.~H.~Lam, J.~E.~Tener and H.~Yamauchi, Classification of extremal vertex operator algebras with two simple modules, J.~Math.~Phys. 61 (2020) 052302, \href{https://arxiv.org/abs/1811.02180}{arXiv:1811.02180}.
\item[{[GL]}] H.~Garland and J.~Lepowsky, Lie algebra homology and the Macdonald--Kac formulas, Invent.~Math. 34 (1976) 37--76, doi:10.1007/BF01418970.
\item[{[HKL]}] Y.-Z.~Huang, A.~Kirillov Jr.\ and J.~Lepowsky, Braided tensor categories and extensions of vertex operator algebras, Commun.~Math.~Phys. 337 (2015) 1143--1159, \href{https://arxiv.org/abs/1406.3420}{arXiv:1406.3420}.
\item[{[HW]}] J.~A.~Harvey and Y.~Wu, Hecke relations in rational conformal field theory, JHEP 09 (2018) 032, \href{https://arxiv.org/abs/1804.06860}{arXiv:1804.06860}.
\item[{[Ka]}] K.~Kawasetsu, The intermediate vertex subalgebras of the lattice vertex operator algebras, Lett.~Math.~Phys. 104 (2014) 157--178.
\item[{[Jin]}] S.~Jin, Completing the Arakawa--Moreau conjecture on maximal ideals of affine vertex algebras, \href{https://arxiv.org/abs/2607.25249v2}{arXiv:2607.25249v2}.
\item[{[Jo]}] A.~Joha, Deligne's exceptional series conjecture resolved: one presentation for all eight members, no generic category, preprint (26 November 2026), \href{https://doi.org/10.20944/preprints202611.2724.v1}{doi:10.20944/preprints202611.2724.v1}.
\item[{[Ka18]}] K.~Kawasetsu, $W$-algebras with non-admissible levels and the Deligne exceptional series, Int.~Math.~Res.~Not. 2018 (2018) 641--676.
\item[{[Kac]}] V.~G.~Kac, Infinite-Dimensional Lie Algebras, third edition, Cambridge University Press (1990), Chapters 10--13.
\item[{[Ki]}] A.~A.~Kirillov Jr., On an inner product in modular tensor categories, J.~Amer.~Math.~Soc. 9 (1996) 1135--1169.
\item[{[Kir]}] E.~B.~Kiritsis, Fuchsian differential equations for characters on the torus: a classification, Nucl.~Phys.~B 324 (1989) 475--494.
\item[{[KWm]}] V.~G.~Kac and M.~Wakimoto, On modular invariance of quantum affine $W$-algebras, \href{https://arxiv.org/abs/2409.18765v3}{arXiv:2409.18765v3}.
\item[{[KW]}] V.~G.~Kac and M.~Wakimoto, Modular and conformal invariance constraints in representation theory of affine algebras, Adv.~Math. 70 (1988) 156--236.
\item[{[KZ]}] M.~Kaneko and D.~Zagier, Supersingular $j$-invariants, hypergeometric series, and Atkin's orthogonal polynomials, AMS/IP Stud.~Adv.~Math. 7 (1998) 97--126.
\item[{[KNS]}] M.~Kaneko, K.~Nagatomo and Y.~Sakai, Modular forms and second order ordinary differential equations: applications to vertex operator algebras, Lett.~Math.~Phys. 103 (2013) 439--453, doi:10.1007/s11005-012-0602-5.
\item[{[Kos]}] B.~Kostant, Powers of the Euler product and commutative subalgebras of a complex simple Lie algebra, Invent.~Math. 158 (2004) 181--226, \href{https://arxiv.org/abs/math/0309232}{arXiv:math/0309232}.
\item[{[LKW]}] T.~Lan, L.~Kong and X.-G.~Wen, Theory of $(2+1)$-dimensional fermionic topological orders and fermionic/bosonic topological orders with symmetries, \href{https://doi.org/10.1103/PhysRevB.94.155113}{Phys.~Rev.~B 94 (2016) 155113}.
\item[{[LM3]}] J.~M.~Landsberg and L.~Manivel, A universal dimension formula for complex simple Lie algebras, Adv.~Math. 201 (2006) 379--407, doi:10.1016/j.aim.2005.02.007, arXiv:math/0401296.
\item[{[LS]}] K.~Lee and K.~Sun, 2d conformal field theories on magic triangle, \href{https://arxiv.org/abs/2601.04162}{arXiv:2601.04162}.
\item[{[LSW1]}] K.~Lee, K.~Sun and H.~Wang, On intermediate Lie algebra $E_{7+1/2}$, Lett.~Math.~Phys. 114 (2024) 13, \href{https://arxiv.org/abs/2306.09230}{arXiv:2306.09230}.
\item[{[LSW]}] K.~Lee, K.~Sun and H.~Wang, On intermediate exceptional series, Lett.~Math.~Phys. 114 (2024) 113, \href{https://arxiv.org/abs/2403.14311}{arXiv:2403.14311}.
\item[{[Mk]}] R.~L.~Mkrtchyan, Nonperturbative universal Chern--Simons theory, JHEP 09 (2013) 054, \href{https://arxiv.org/abs/1302.1507}{arXiv:1302.1507}.
\item[{[MMS]}] S.~D.~Mathur, S.~Mukhi and A.~Sen, On the classification of rational conformal field theories, Phys.~Lett.~B 213 (1988) 303--308.
\item[{[MMS2]}] S.~D.~Mathur, S.~Mukhi and A.~Sen, Differential equations for correlators and characters in arbitrary rational conformal field theories, Nucl.~Phys.~B 312 (1989) 15--57.
\item[{[MMS3]}] S.~D.~Mathur, S.~Mukhi and A.~Sen, Reconstruction of conformal field theories from modular geometry on the torus, Nucl.~Phys.~B 318 (1989) 483--540.
\item[{[MST]}] K.~Morrison, N.~Snyder and D.~P.~Thurston, Towards the quantum exceptional series, \href{https://arxiv.org/abs/2402.03637v2}{arXiv:2402.03637v2}.
\item[{[MV]}] R.~L.~Mkrtchyan and A.~P.~Veselov, Universality in Chern--Simons theory, JHEP 08 (2012) 153, \href{https://arxiv.org/abs/1203.0766}{arXiv:1203.0766}.
\item[{[Na]}] S.~G.~Naculich, Differential equations for rational conformal characters, Nucl.~Phys.~B 323 (1989) 423--440.
\item[{[NWZ]}] S.-H.~Ng, Y.~Wang and Q.~Zhang, Modular categories with transitive Galois actions, Commun.~Math.~Phys. 390 (2022) 1271--1310, \href{https://arxiv.org/abs/2007.01366}{arXiv:2007.01366}.
\item[{[PR]}] F.~K.~Popov and L.~Rastelli, Vertex operator algebras in Lean: a formal library and its companion book, \href{https://arxiv.org/abs/2611.06616v3}{arXiv:2611.06616v3} (2026).
\item[{[RJ]}] M.~Rosso and V.~Jones, On the invariants of torus knots derived from quantum groups, J.~Knot Theory Ramifications 2 (1993) 97--112, \href{https://doi.org/10.1142/S0218216593000064}{doi:10.1142/S0218216593000064}.
\item[{[RT]}] N.~Reshetikhin and V.~G.~Turaev, Invariants of 3-manifolds via link polynomials and quantum groups, Invent.~Math. 103 (1991) 547--597.
\item[{[Sl]}] L.~J.~Slater, Further identities of the Rogers--Ramanujan type, Proc.~London Math.~Soc. (2) 54 (1952) 147--167.
\item[{[Su24]}] K.~Sun, Minimal $W$-algebras with non-admissible levels and intermediate Lie algebras, \href{https://arxiv.org/abs/2406.04182v3}{arXiv:2406.04182v3}.
\item[{[Vo1]}] P.~Vogel, Algebraic structures on modules of diagrams, preprint, Universit\'e Paris VII (1995); expanded version J.~Pure Appl.~Algebra 215 (2011) 1292--1339.
\item[{[We26]}] B.~W.~Westbury, The exceptional series through the fifth tensor power, \href{https://arxiv.org/abs/2607.16353}{arXiv:2607.16353}; data archive doi:10.5281/zenodo.21335054.
\item[{[We26b]}] B.~W.~Westbury, Exceptional series through the fifth tensor power (data site), \url{https://brucewestbury.uk/projects/exceptional}.
\item[{[WZJ]}] B.~W.~Westbury and P.~Zinn--Justin, A uniform trigonometric $R$-matrix for the exceptional series, \href{https://arxiv.org/abs/2406.01348v4}{arXiv:2406.01348v4} (6 November 2026).
\end{list}
\label{supp-end}

\begin{thebibliography}{MMS2}

\bibitem[CdM]{CdM} A.~M.~Cohen and R.~de~Man, Computational evidence for Deligne's conjecture regarding exceptional Lie groups, C.~R.~Acad.~Sci.~Paris 322 (1996) 427--432.

\bibitem[Cv77]{Cv77} P.~Cvitanovi\'c, Classical and exceptional Lie algebras as invariance algebras, Oxford preprint 40/77 (1977).

\bibitem[Cv81]{Cv81} P.~Cvitanovi\'c, Negative dimensions and $E_7$ symmetry, Nucl.~Phys.~B 188 (1981) 373--396, doi:10.1016/0550-3213(81)90262-5.

\bibitem[De]{De} P.~Deligne, La s\'erie exceptionnelle de groupes de Lie, C.~R.~Acad.~Sci.~Paris 322 (1996) 321--326.

\bibitem[DdM]{DdM} P.~Deligne and R.~de~Man, La s\'erie exceptionnelle de groupes de Lie II, C.~R.~Acad.~Sci.~Paris 323 (1996) 577--582.

\bibitem[GL]{GL} H.~Garland and J.~Lepowsky, Lie algebra homology and the Macdonald--Kac formulas, Invent.~Math. 34 (1976) 37--76, doi:10.1007/BF01418970.

\bibitem[Kac]{Kac} V.~G.~Kac, Infinite-Dimensional Lie Algebras, third edition, Cambridge University Press (1990), Chapters 10--13.

\bibitem[KP]{KP} V.~G.~Kac and D.~H.~Peterson, Infinite-dimensional Lie algebras, theta functions and modular forms, Adv.~Math. 53 (1984) 125--264.

\bibitem[LM3]{LM3} J.~M.~Landsberg and L.~Manivel, A universal dimension formula for complex simple Lie algebras, Adv.~Math. 201 (2006) 379--407, doi:10.1016/j.aim.2005.02.007, arXiv:math/0401296.

\bibitem[MMS]{MMS} S.~D.~Mathur, S.~Mukhi and A.~Sen, On the classification of rational conformal field theories, Phys.~Lett.~B 213 (1988) 303--308.

\bibitem[MMS2]{MMS2} S.~D.~Mathur, S.~Mukhi and A.~Sen, Differential equations for correlators and characters in arbitrary rational conformal field theories, Nucl.~Phys.~B 312 (1989) 15--57.

\bibitem[We26]{We26} B.~W.~Westbury, The exceptional series through the fifth tensor power, \href{https://arxiv.org/abs/2607.16353}{arXiv:2607.16353}.

\end{thebibliography}
\end{document}